\documentclass[11pt,a4paper]{article}
\IfFileExists{lmodern.sty}{%
  \usepackage[T1]{fontenc}
  \usepackage{lmodern}
}{%

  \usepackage[OT1]{fontenc}
}
\IfFileExists{microtype.sty}{\usepackage{microtype}}{}
\usepackage{amsmath,amssymb,amsthm,geometry,booktabs,fancyhdr,needspace,titlesec}
\usepackage[hidelinks,unicode,bookmarksnumbered]{hyperref}
\newcommand{\paperauthors}{Jie Qi\hspace{1.4em}Lei Yu}
\author{\paperauthors}
\hypersetup{
  pdfauthor={Jie Qi, Lei Yu},
  pdftitle={Stability of Couette flow for the two-dimensional compressible Navier--Stokes equations on the whole plane},
  pdfsubject={Green's function estimates and a sufficient condition of order five sixths},
  pdfkeywords={Compressible Navier--Stokes equations, Couette flow, Green's function, lift-up effect, stability threshold}
}
\titleformat{\section}{\normalfont\Large\bfseries}{\thesection}{.8em}{}
\titleformat{\subsection}{\normalfont\large\bfseries}{\thesubsection}{.7em}{}
\titlespacing*{\section}{0pt}{15pt plus 3pt}{7pt}
\titlespacing*{\subsection}{0pt}{11pt plus 2pt}{5pt}
\allowdisplaybreaks[2]
\numberwithin{equation}{section}
\newtheoremstyle{result}{7pt}{6pt}{\itshape}{}{\normalfont\bfseries}{.}{.55em}{}
\theoremstyle{result}
\newtheorem{thm}{Theorem}[section]
\newtheorem{lem}{Lemma}[section]
\newtheorem{prop}{Proposition}[section]
\newtheorem{rem}{Remark}[section]
\newcommand{\step}[1]{\par\smallskip\Needspace{3\baselineskip}\noindent{\bfseries #1}\enspace}
\newcommand{\R}{\mathbb R}
\newcommand{\e}{\varepsilon}
\newcommand{\ii}{\mathrm i}
\newcommand{\dd}{\,\mathrm d}
\newcommand{\pa}{\partial}
\newcommand{\wh}{\widehat}
\newcommand{\wt}{\widetilde}
\newcommand{\eqdef}{\mathrel{=\mkern-1.6mu\vcenter{\hbox{$\mathord{:}$}}}}
\newcommand{\la}{\langle}
\newcommand{\ra}{\rangle}
\newcommand{\dv}{\operatorname{div}}
\newcommand{\diag}{\operatorname{diag}}
\newcommand{\Lm}{\mathcal L_\mu}
\newcommand{\bB}{\mathfrak B}
\newcommand{\bZ}{\mathfrak Z}
\newcommand{\bV}{\mathfrak V}
\newcommand{\bD}{\mathfrak D}
\newcommand{\ind}{\mathbf 1}
\newcommand{\HH}{\mathcal H}
\newcommand{\AN}{\mathfrak A}
\newcommand{\SN}{\mathfrak S}
\newcommand{\Te}{T_{\mathrm e}}
\newcommand{\Tv}{T_{\mathrm v}}

\begin{document}
\setlength{\abovedisplayskip}{6pt plus 2pt minus 2pt}
\setlength{\belowdisplayskip}{6pt plus 2pt minus 2pt}
\setlength{\abovedisplayshortskip}{3pt plus 2pt}
\setlength{\belowdisplayshortskip}{4pt plus 2pt}
\setlength{\jot}{2.3pt}
\thispagestyle{plain}
\begingroup
  \centering
  {\normalfont\LARGE
    Stability of Couette flow for the two-dimensional\\
    compressible Navier--Stokes equations on the whole plane\par}
  \vspace{18pt}
  {\normalfont\large \paperauthors\par}
  \vspace{9pt}
  {\normalfont\small
    School of Mathematical Sciences,\\[2pt]
    Key Laboratory of Intelligent Computing and Applications\\[2pt]
    (Ministry of Education), Tongji University\\[2pt]
    Siping Road 1239, Shanghai 200092, China\par}
\endgroup
\vspace{22pt}
\begingroup\small
\noindent\textbf{Abstract.}\enspace
We study the nonlinear stability threshold for Couette flow in the two-dimensional isentropic
compressible Navier--Stokes equations on the whole plane. In two dimensions, compressibility allows a
lift-up effect that is absent in the incompressible setting. The vertical velocity can drive transient
growth of the horizontal velocity. The coupling between density and velocity, the lack of direct viscous
dissipation in the density equation, and the continuum of horizontal frequencies make it difficult to
obtain Green's function bounds with integrable low-frequency singularities. We construct a two-parameter
Green's function in sheared coordinates and combine modified energy estimates with changes of variables
adapted to each frequency region. To control low-frequency amplification by the lift-up effect, we
rescale time and the horizontal velocity simultaneously and prove uniform norm equivalences at the
interfaces between frequency regions. An exact cancellation between specific nonlinear terms in the
density and velocity equations yields sharper bounds for the action of the Green's function on these
terms. Together with mixed norms, these bounds reduce the loss of inverse powers of viscosity in the
nonlinear estimates. For comparable viscosities $\mu$ and $\nu=\mu+\ell$, we prove that an initial
perturbation of size at most $c_0\mu^{5/6}$ in $H^4(\R^2)\cap L^1(\R^2)$ generates a unique global strong
solution. Our $L^p$ estimates for $2\le p\le\infty$ quantify both transient growth and large-time decay.
\par\endgroup
\section{Introduction}\label{intro}
On $\R^2$ the isentropic compressible Navier--Stokes equations take the form
\begin{equation}\label{ns}c
 \begin{cases}
 \pa_t\rho+\dv(\rho v)=0,\\
 \rho(\pa_t v+v\cdot\nabla v)+\nabla P(\rho)
      =\mu\Delta v+\ell\nabla\dv v,\\
 (\rho,v)|_{t=0}=(1+a_0,(y,0)+\psi_0).
 \end{cases}
\end{equation}
Here $\rho$ denotes the density, $v=(v_1,v_2)$ the velocity, and $P$ the pressure law. We assume that on
some open neighborhood $\mathcal I$ of $\rho=1$,
\[
 P\in C^4(\mathcal I),\qquad P'(1)=c^2>0,\qquad c>0 .
\]
The viscosity coefficients $\mu$ and $\nu=\mu+\ell$ satisfy $0<\mu\le1$ and $\mu\le\nu\le\beta\mu$ for fixed $\beta\ge1$.

Let $\rho_C=1$ and $v_C=(y,0)$. Then $(\rho_C,v_C)$ is a steady solution of~\eqref{ns}. Define
\[
 a=\rho-\rho_C=\rho-1,\qquad \psi=v-v_C=v-(y,0),\qquad Z=(a,\psi),\qquad Z_0=(a_0,\psi_0).
\]
Write $\Lm=\mu\Delta+\ell\nabla\dv$ and $e_1=(1,0)^{\mathsf T}$, and set
\begin{equation}\label{coef}
 Q(a)=\frac{P'(1+a)}{1+a}-c^2,\qquad
 L(a)=\frac1{1+a}-1,\qquad \Pi(a)=\int_0^a Q(z)\dd z .
\end{equation}
Substituting $\rho=1+a$ and $v=(y,0)+\psi$ into~\eqref{ns} gives the perturbation system
\begin{equation}\label{pert}
 \begin{cases}
 \pa_t a+y\pa_x a+\dv\psi=-\dv(a\psi),\\
 \pa_t\psi+y\pa_x\psi+\psi_2e_1+c^2\nabla a-\Lm\psi
  =-\psi\cdot\nabla\psi-\nabla\Pi(a)+L(a)\Lm\psi,\\
 Z|_{t=0}=Z_0 .
 \end{cases}
\end{equation}

We study the nonlinear stability threshold for this perturbation system as $\mu\to0^+$.

On the horizontally periodic domain $\mathbb T\times\R$, Antonelli, Dolce, and Marcati~\cite{ADM} studied
the linear stability of Couette flow for the two-dimensional isentropic compressible Navier--Stokes
equations. They identified transient growth and enhanced dissipation of the nonzero modes in the viscous
case. Under suitable assumptions on the Mach number and the initial data, Huang, Li, and Xu~\cite{HLX}
obtained a sufficient condition of order $\mu^\sigma$ for nonlinear stability, with $\sigma>11/3$. Li,
Wang, and Zhang~\cite{LWZ} proved nonlinear stability of Couette flow when $\mu\asymp\nu$ and
$\|(a_0,\psi_0)\|_{H^4(\mathbb T\times\R)}\le \varepsilon_0\mu$, where $\varepsilon_0>0$ is sufficiently
small and independent of $\mu$.

On $\R^2$, Green's function estimates have yielded stability thresholds for Couette flow in several
systems. We use $\mu$ here for the viscosity scale in each model. For the incompressible Navier--Stokes
equations, G.~Wang and W.~Wang~\cite{WW} proved nonlinear stability for initial vorticity perturbations
satisfying $\|\omega_0\|_{L^2\cap L^1}\le c_0\mu^{3/4}$. Qi~\cite{Qi} extended this result to fractional
dissipation $\mu(-\Delta)^{\gamma/2}$ with $2\le\gamma\le4$ and obtained a sufficient condition of order
$\mu^{3/(2+\gamma)}$ in the same norm. For the Boussinesq system, G.~Wang and L.~Wang~\cite{WL}
established stability when the initial vorticity and temperature perturbations in $H^1\cap L^1$ are of
orders $\mu^{3/4}$ and $\mu^{5/4}$, respectively. For the micropolar fluid equations, Qi and Yu~\cite{QY}
took the Newtonian and microrotation viscosities each equal to half the angular viscosity. By factoring
out the leading part of the Green's matrix, they obtained a threshold of order $\mu^{3/4}$ in
$L^1\cap L^\infty$ for the vorticity and microrotation perturbations. For the two-dimensional
magnetohydrodynamic (MHD) equations with a nonzero constant horizontal magnetic field, Qi, L.~Wang, and
W.~Wang~\cite{QWW} assumed equal viscosity and magnetic diffusivity. They estimated the two-parameter
Green's function componentwise and proved global existence and algebraic decay when the Fourier norm of
the initial vorticity and current perturbations, weighted at low horizontal frequencies, is at most
$c_0\mu^{7/6}/(1+|\log\mu|)$.

We study the isentropic compressible system on $\R^2$, where nonzero horizontal frequencies $k$ can
approach zero arbitrarily closely. Since the velocity field need not be divergence free, the lift-up
effect at low frequencies can cause transient growth of the horizontal velocity. In~\cite{WW,Qi} the
linear vorticity equation has a scalar Green's function. In~\cite{WL} the Green's matrix is triangular,
so one can solve the linearized temperature equation independently and then recover the vorticity.
In~\cite{QY} vorticity and microrotation are coupled, and both equations contain viscous diffusion. In
the compressible system considered here, density couples to the longitudinal velocity but has no direct
viscous diffusion. We separate the acoustic and transverse components along shear characteristics.
Rescaling time and the horizontal velocity in the low-frequency core then yields Green's function bounds
with integrable singularities. In the decomposition~\eqref{mxprimitive}, the nonlinear term $-\dv(a\psi)$
in the density equation cancels exactly with the curl of the term $(-a\psi_2,a\psi_1)$ in the velocity
equation. We also exploit a second cancellation between vorticity and density, together with
shear-induced enhanced dissipation. This gives a sufficient condition of order $\mu^{5/6}$ for stability
of $H^4\cap L^1$ perturbations without imposing any additional weight on the initial data at low
horizontal frequencies.

To control deviations of the density from its equilibrium value $1$, choose $\delta_\rho\in(0,1/8]$ so that
\[
 J_\rho=[1-4\delta_\rho,1+4\delta_\rho]\subset\mathcal I\cap[1/2,3/2].
\]
Set
\begin{equation}\label{scales}
 \Te=\mu^{-1/3},\qquad \Tv=\mu^{-1},\qquad
 \e=\|Z_0\|_{H^4(\R^2)}+\|Z_0\|_{L^1(\R^2)} .
\end{equation}

Our main result is the following.
\begin{thm}\label{pure}
Under the above assumptions, there exist sufficiently small positive constants $\mu_0,c_0$ and a positive
constant $C$ such that if
\begin{equation}\label{pureass}
           0<\mu\le\mu_0,\qquad \e\le c_0\mu^{5/6},
\end{equation}
then~\eqref{pert} admits a unique global strong solution satisfying
\[
 Z\in C([0,\infty);H^4),\quad
 \psi\in L^2_{\rm loc}([0,\infty);H^5),\quad
 \pa_t Z+y\pa_x Z\in L^2_{\rm loc}([0,\infty);H^3).
\]
For every $2\le p\le\infty$ and $t\ge0$, we have
\begin{equation}\label{puregrowth}
 \|Z(t)\|_{L^p(\R^2)}+\mu^2\|Z(t)\|_{H^4(\R^2)}
 \le C\e
 \begin{cases}
 (1+t)^{1/2}, & 0\le t\le \Te,\\
 (\mu t)^{-1/4}, & \Te<t\le \Tv,\\
 (\mu t)^{-1/3}, & t>\Tv .
 \end{cases}
\end{equation}
In particular,
\begin{equation}\label{pureres}
 \sup_{t\ge0}\|Z(t)\|_{L^p}\le C\e\mu^{-1/6},
 \qquad \sup_{t\ge0}\|a(t)\|_\infty\le Cc_0\mu^{2/3}\le\delta_\rho .
\end{equation}
The constants depend only on $\beta$, the pressure law, and the chosen density interval.
\end{thm}

\begin{rem}
Estimate~\eqref{puregrowth} allows transient growth for $t\le\Te$. By $t=\Te$ the growth factor is at
most $C\mu^{-1/6}$, and the bound decays thereafter. Condition~\eqref{pureass} is sufficient for
stability. Its optimality remains undetermined.
\end{rem}

The paper is organized as follows. Section~\ref{prelim} introduces the mixed norms and the time weight
and establishes auxiliary estimates. In Section~\ref{gsec} we introduce sheared coordinates, construct
the two-parameter Green's function in Fourier space, derive Duhamel's formula in the velocity and
momentum formulations, and estimate the Green's function in each frequency region. Section~\ref{action}
gives estimates for the linear solution over the full frequency range and for the short- and long-time
propagation of nonlinear sources. Section~\ref{nonlin} establishes the nonlinear a priori estimates and
proves Theorem~\ref{pure} by a continuity argument and a continuation criterion. Appendices~\ref{mixhigh}
and~\ref{local} give the fourth-order energy estimates and the proof of local well-posedness and
continuation, respectively. Throughout, $\|\cdot\|_p$ denotes the $L^p(\R^2)$ norm and $H^j$ denotes the
inhomogeneous Sobolev space $H^j(\R^2)$. We write $\la q\ra=(1+|q|^2)^{1/2}$. In the stability estimates,
$C$ denotes a positive constant independent of $\mu$ and time. We write $A\lesssim B$ if $A\le CB$, and
$A\asymp B$ if both $A\lesssim B$ and $B\lesssim A$. We use the Euclidean norm for vectors and the
induced operator norm $\|A\|=\sup_{|x|=1}|Ax|$ for matrices.

\section{Preliminaries}\label{prelim}
For $0\le s\le t$, write $\tau=t-s$. Given $\xi=(k,\eta)\in\R^2$, let $r_u=\sqrt{k^2+(\eta-ku)^2}$ and set
\[
 r_*=\min_{s\le u\le t}r_u,\qquad D=\max\{r_s,r_t\},\qquad
 I(t,s)=\int_s^t r_u^2\dd u .
\]
Completing the square in $I(t,s)$ gives
\begin{equation}\label{mxI}
 I(t,s)=\tau k^2+\tau\!\left(\eta-\frac{k(s+t)}2\right)^2
       +\frac{k^2\tau^3}{12}\ge\frac{\tau}{4}D^2 .
\end{equation}
To exploit the additional time decay due to the term $k^2\tau^3$ in~\eqref{mxI} and reduce the loss of
inverse powers of the viscosity $\mu$ in the nonlinear estimates, we introduce the following mixed norms.
For a function $u$ in physical space, let
\begin{align}
 \|u\|_{\AN}
  &=\|\wh u\|_1+\|\wh u\|_2+\|\wh u\|_{L_k^2L_h^1},\label{normA}\\
 \|u\|_{\SN}
  &=\|u\|_{\AN}+\|\wh u\|_\infty+
       \|\wh u\|_{L_k^\infty L_h^1}+\|\wh u\|_{L_k^\infty L_h^2}.\label{normS}
\end{align}
For a function already in Fourier space, the same notation denotes the sum of the norms on the right
applied directly to that function. For each fixed $k$, the map $\eta\mapsto\eta-kt$ is a translation.
Thus these norms are invariant under $\xi\mapsto q_t=(k,\eta-kt)$.

We first give a product estimate in these mixed norms and a decay estimate for the shear-induced
dissipation factor $e^{-d\mu I(t,s)}$.
\begin{lem}\label{mxmixprod}
\textbf{(i)} If $\|u\|_{\AN},\|v\|_{\AN}<\infty$, then
\begin{equation}\label{mixproduct}
 \|uv\|_{\SN}\le C\|u\|_{\AN}\|v\|_{\AN}.
\end{equation}
\textbf{(ii)} Let $d>0$, $0\le s\le t$, and $\tau=t-s$. If $\|f\|_{\SN}<\infty$, then
\begin{equation}\label{mxvolume}
 \|e^{-d\mu I(t,s)}\widetilde f\|_{\AN}\le C_d V_\mu(\tau)\|f\|_{\SN},
 \qquad
 V_\mu(\tau)=
 \begin{cases}
  1,&\mu\tau^3\le1,\\
  (\mu\tau^3)^{-1/4},&\mu\tau^3>1
 \end{cases},
\end{equation}
where $\widetilde f(t,\xi)=\widehat f(t,q_t)$.
\end{lem}
\begin{proof}
\textbf{(i)} Set $w_j(k)=\|\wh w(k,\cdot)\|_{L_h^j}$ for $w=u,v$ and $j=1,2$. Minkowski's and Young's inequalities give
\[
 \begin{aligned}
 \|\wh{uv}(k,\cdot)\|_{L_h^j}
 &\lesssim\int_\R\|\wh u(k-\kappa,\cdot)*_h\wh v(\kappa,\cdot)\|_{L_h^j}\dd\kappa\\
 &\le\int_\R u_1(k-\kappa)v_j(\kappa)\dd\kappa=(u_1*_k v_j)(k),\\
 \|\wh{uv}\|_{L_k^2L_h^j}
 &\lesssim\|u_1*_k v_j\|_2\le\|u_1\|_1\|v_j\|_2\le\|u\|_{\AN}\|v\|_{\AN},\\
 \|\wh{uv}\|_{L_k^\infty L_h^j}
 &\lesssim\|u_1*_k v_j\|_\infty\le\|u_1\|_2\|v_j\|_2\le\|u\|_{\AN}\|v\|_{\AN},\\
 \|\wh{uv}\|_1+\|\wh{uv}\|_\infty
 &\lesssim\|\wh u\|_1\|\wh v\|_1+\|\wh u\|_2\|\wh v\|_2\le\|u\|_{\AN}\|v\|_{\AN}.
 \end{aligned}
\]
\noindent\textbf{(ii)} $\mu\tau^3\le1\ \Longrightarrow\
 \|e^{-d\mu I}\wt f\|_{\AN}\le\|\wt f\|_{\AN}=\|f\|_{\AN}\le V_\mu(\tau)\|f\|_{\SN}$.

\noindent If $\mu\tau^3>1$, then~\eqref{mxI} gives $0<e^{-d\mu I}\le m(k):=e^{-d\mu k^2\tau^3/12}$. For $p,j\in\{1,2\}$,
\[
 \begin{aligned}
 \|m\|_{L_k^p}
 &=\left(\int_\R e^{-pd\mu k^2\tau^3/12}\dd k\right)^{1/p}
 =\left(\frac{12\pi}{pd}\right)^{1/(2p)}V_\mu(\tau)^{2/p},\\
 \|e^{-d\mu I}\wt f\|_{L_k^2L_\eta^j}
 &\le\|m\|_{L_k^2}\|\wt f\|_{L_k^\infty L_\eta^j}
 \le C_d V_\mu(\tau)\|f\|_{\SN},\\
 \|e^{-d\mu I}\wt f\|_1
 &\le\|m\|_{L_k^1}\|\wt f\|_{L_k^\infty L_\eta^1}
 \le C_d V_\mu(\tau)^2\|f\|_{\SN}.
 \end{aligned}
\]
Since $V_\mu(\tau)^2\le V_\mu(\tau)$, the definition~\eqref{normA} yields~\eqref{mxvolume}.
\end{proof}
Fourier inversion, Plancherel's theorem, and interpolation give
\begin{equation}\label{embed}
 \|u\|_p\lesssim\|u\|_{\AN}\lesssim\|u\|_{H^2},\qquad 2\le p\le\infty .
\end{equation}

We recall the following Moser-type product and composition estimates.
\begin{lem}\label{composition}\cite{DG}\enspace
Let $j$ be a nonnegative integer. If $f,g\in H^j(\R^2)$ and $\wh f,\wh g\in L^1(\R^2)$, then
\begin{equation}\label{mxtame}
 \|fg\|_{H^j}\le C_j(\|\wh f\|_1\|g\|_{H^j}+\|\wh g\|_1\|f\|_{H^j}).
\end{equation}
If $a\in H^j(\R^2)$, $1+a\in J_\rho$, $\Phi_0\in C^{\max\{2,j\}}([-4\delta_\rho,4\delta_\rho])$, and
$\Phi_0(0)=\Phi_0'(0)=0$, then
\begin{equation}\label{mxcomposition}
 \|\Phi_0(a)\|_{H^j}\le C_{j,\Phi_0}\|a\|_\infty\|a\|_{H^j}.
\end{equation}
\end{lem}

To describe the transient growth and large-time decay in~\eqref{puregrowth} with a single bound, we
introduce the time weight
\begin{equation}\label{mxB}
 B(t)=\frac{(1+t)^{1/2}}{(1+\mu t^3)^{1/4}(1+\mu t)^{1/12}} .
\end{equation}
Recalling $\Te=\mu^{-1/3}$ and $\Tv=\mu^{-1}$ and comparing the factors, we obtain
\begin{equation}\label{mxseg}
 B(t)\asymp
 \begin{cases}
 (1+t)^{1/2},&0\le t\le \Te,\\
 (\mu t)^{-1/4},&\Te\le t\le \Tv,\\
 (\mu t)^{-1/3},&t\ge \Tv.
 \end{cases}
\end{equation}
Thus $\sup B\lesssim\mu^{-1/6}$ and $B(t)\lesssim(\mu t)^{-1/4}$.\par To prove Theorem~\ref{pure}, we
establish the following a priori estimate in Section~\ref{nonlin}.
\begin{equation}\label{fullbound}
 \sup_{t\ge0}\left\{
 \frac{\|Z(t)\|_{\AN}+\mu^2\|Z(t)\|_{H^4}}{B(t)}
 +\|\Omega(t)\|_{\AN}+\mu\|\Delta Z(t)\|_{\AN}
 \right\}\le C\e.
\end{equation}
Here $\Omega=\pa_x\psi_2-\pa_y\psi_1+a$. By~\eqref{embed} and~\eqref{mxseg}, the bound on the first term
yields~\eqref{puregrowth}. The last two terms control the nonlinear source $W$
in~\eqref{mxprimitive}.\par
The next lemma reduces a weighted time convolution to an integral of the kernel alone.
\begin{lem}\label{timeconv}
Let $H\ge0$ be locally integrable and suppose that $H(\tau)\le C H(v)$ whenever
$t/4\le v\le t/2\le\tau\le t$. Then, for $j=1,2$,
\begin{equation}\label{mxcv}
 \frac1{B(t)}\int_0^t H(t-s)B(s)^j\dd s
 \lesssim B(t)^{j-1}\int_0^t H(\tau)\dd\tau .
\end{equation}
Moreover, for each fixed $\omega>0$ and all sufficiently small $\nu$, we have, for $j=1,2$,
\begin{equation}\label{mxmom}
 \int_0^t e^{-\omega(t-s)/\nu}B(s)^j\dd s\le C_\omega\nu B(t)^j,\qquad
 e^{-\omega t/(2\nu)}\le C_\omega B(t).
\end{equation}
\end{lem}

\begin{proof}
Let $0<s\le t$ and $0<\mu\le1$. By~\eqref{mxB} and the inequality $1+x^3\le(1+x)^3\le4(1+x^3)$ for $x\ge0$,
\[
 \frac{B(s)}{B(t)}
 \le\left(\frac{1+s}{1+t}\right)^{1/2}
 \left(\frac{1+t^3}{1+s^3}\right)^{1/4}
 \left(\frac{1+t}{1+s}\right)^{1/12}
 \le\sqrt2\left(\frac{1+t}{1+s}\right)^{1/3}\le\sqrt2\left(\frac ts\right)^{1/3}.
\]
\[
 0\le s\le t/2\quad\Longrightarrow\quad
 H(t-s)\le\frac{4C}{t}\int_{t/4}^{t/2}H(v)\dd v .
\]
For $j=1,2$,
\[
 \begin{aligned}
 \int_0^t H(t-s)\left(\frac{B(s)}{B(t)}\right)^j\dd s
 &\lesssim\frac1t\int_{t/4}^{t/2}H(v)\dd v\int_0^{t/2}\!\left(\frac ts\right)^{j/3}\dd s
 +2^{j/3}\int_{t/2}^t H(t-s)\dd s\\
 &\le\frac{3}{3-j}\int_{t/4}^{t/2}H(v)\dd v+2^{j/3}\int_0^{t/2}H(\tau)\dd\tau
 \lesssim\int_0^t H(\tau)\dd\tau .
 \end{aligned}
\]
Taking $H(\tau)=e^{-\omega\tau/\nu}$ and using~\eqref{mxcv}, \eqref{mxB}, and $0<\nu\le1$, we obtain
\[
 \begin{aligned}
 \int_0^t e^{-\omega(t-s)/\nu}B(s)^j\dd s
 &\lesssim B(t)^j\int_0^\infty e^{-\omega\tau/\nu}\dd\tau=\frac{\nu}{\omega}B(t)^j,\\
 \frac{e^{-\omega t/(2\nu)}}{B(t)}
 &\le(1+t)^{1/3}e^{-\omega t/2}\lesssim_\omega1 .
 \end{aligned}\qedhere
\]
\end{proof}
\section{Green's function estimates in Fourier space}\label{gsec}
Introduce the sheared coordinates $(X,Y)$ and the corresponding pullback by
\[
 X=x-ty,\qquad Y=y,\qquad u^\sharp(t,X,Y)=u(t,X+tY,Y).
\]
The chain rule gives
\[
 \pa_t u^\sharp=(\pa_t u+y\pa_x u)^\sharp,\qquad
 (\pa_x u)^\sharp=\pa_X u^\sharp,\qquad
 (\pa_y u)^\sharp=(\pa_Y-t\pa_X)u^\sharp .
\]
Write
\[
 \pa_Y^t=\pa_Y-t\pa_X,\qquad
 \nabla_t=(\pa_X,\pa_Y^t)^{\mathsf T},\qquad
 \dv_t=\nabla_t\cdot,\qquad \Delta_t=\pa_X^2+(\pa_Y^t)^2 .
\]
Then
\[
 (\nabla u)^\sharp=\nabla_t u^\sharp,\qquad
 (\dv\psi)^\sharp=\dv_t\psi^\sharp,\qquad
 (\Delta u)^\sharp=\Delta_t u^\sharp .
\]
We take the Fourier transform in $(X,Y)$. Denoting the variables dual to $(X,Y)$ by $\xi=(k,\eta)$, we define
\[
 \wh{u^\sharp}(t,\xi)=\int_{\R^2}e^{-\ii(kX+\eta Y)}u^\sharp(t,X,Y)\dd X\dd Y .
\]
For a fixed sheared frequency $\xi=(k,\eta)$, the corresponding physical frequency at time $t$ is
\[
 q_t=(k,h_t),\qquad\text{where}\quad h_t=\eta-kt .
\]
For convenience, set
\[
 \wt u(t,\xi)=\wh{u^\sharp}(t,\xi)=\wh u(t,q_t),\qquad r_t=|q_t|.
\]
We use two state vectors, $Z=(a,\psi)$ and $V=(a,(1+a)\psi)$, to estimate the nonlinear integrals over
different time intervals. For short propagation times, the velocity formulation in $Z$ reveals a
cancellation between specific nonlinear terms in the density and velocity equations. For long propagation
times, the momentum formulation in $V$ allows us to use spatial derivatives in the nonlinear source to
gain additional time decay. The two formulations have the same linear part and hence the same
two-parameter Green's function.

\step{Two formulations of the perturbation equations.} For $u=(u_1,u_2)$, write $u^\perp=(-u_2,u_1)$. Set
\begin{equation}\label{gdef}
 g=a\psi,\qquad \omega=\pa_x\psi_2-\pa_y\psi_1,\qquad \Omega=\omega+a .
\end{equation}
Using $(\psi\cdot\nabla)\psi=\nabla(|\psi|^2/2)+\omega\psi^\perp$ and
$-\omega\psi^\perp=g^\perp-\Omega\psi^\perp$, we can rewrite~\eqref{pert} as
\begin{equation}\label{mxprimitive}
 \begin{cases}
 \pa_t a+y\pa_x a+\dv\psi=-\dv g,\\
 \pa_t\psi+y\pa_x\psi+\psi_2 e_1+c^2\nabla a-\Lm\psi=f=-\nabla H+g^\perp+W,\\
 H=|\psi|^2/2+\Pi(a),\qquad W=-\Omega\psi^\perp+L(a)\Lm\psi.
 \end{cases}
\end{equation}
Here $-\dv g+\operatorname{curl}(g^\perp)=0$. For the momentum formulation, set
\begin{equation}\label{momdef}
 m=(1+a)\psi,\qquad V=(a,m),\qquad
 F=(1+a)\psi\otimes\psi+[P(1+a)-P(1)-c^2a]I_2 .
\end{equation}
The continuity equation gives
\[
 \pa_t(\rho\psi)+y\pa_x(\rho\psi)+\dv(\rho\psi\otimes\psi)
 =\rho(\pa_t\psi+y\pa_x\psi+\psi\cdot\nabla\psi).
\]
Substituting $\psi=m-g$, we obtain
\begin{equation}\label{con}
 \begin{cases}
 \pa_t a+y\pa_x a+\dv m=0,\\
 \pa_t m+y\pa_x m+m_2 e_1+c^2\nabla a-\Lm m=-\dv F-\Lm g.
 \end{cases}
\end{equation}
Here the divergence of a tensor is taken row by row. Since $V=Z+(0,g)$, switching formulations at time
$s$ introduces the correction $(0,g(s))$.

\step{Equations in sheared coordinates.} In the coordinates introduced above, system~\eqref{mxprimitive} becomes
\begin{equation}\label{sharpfull}
 \begin{cases}
  \pa_t a^\sharp+\dv_t\psi^\sharp=-\dv_t g^\sharp,\\[2pt]
  \pa_t\psi^\sharp+\psi_2^\sharp e_1+c^2\nabla_t a^\sharp
       -\mu\Delta_t\psi^\sharp-\ell\nabla_t\dv_t\psi^\sharp=f^\sharp ,
 \end{cases}
\end{equation}
where
\[
 \begin{aligned}
 g^\sharp&=a^\sharp\psi^\sharp,\qquad
 H^\sharp=\tfrac12|\psi^\sharp|^2+\Pi(a^\sharp),\\
 \omega^\sharp&=\pa_X\psi_2^\sharp-\pa_Y^t\psi_1^\sharp,\qquad
 \Omega^\sharp=\omega^\sharp+a^\sharp,\\
 W^\sharp&=-\Omega^\sharp(\psi^\sharp)^\perp
       +L(a^\sharp)(\mu\Delta_t\psi^\sharp+\ell\nabla_t\dv_t\psi^\sharp),\\
 f^\sharp&=-\nabla_t H^\sharp+(g^\sharp)^\perp+W^\sharp .
 \end{aligned}
\]

Taking the Fourier transform of~\eqref{sharpfull} in $(X,Y)$ and using $\pa_X\mapsto\ii k$ and
$\pa_Y^t\mapsto\ii h_t$, we obtain
\begin{equation}\label{fourierfull}
 \begin{cases}
  \pa_t\wh{a^\sharp}+\ii q_t\cdot\wh{\psi^\sharp}=-\ii q_t\cdot\wh{g^\sharp},\\[3pt]
  \pa_t\wh{\psi^\sharp}+\wh{\psi_2^\sharp}e_1+\ii c^2q_t\wh{a^\sharp}
   +\mu r_t^2\wh{\psi^\sharp}+\ell q_t(q_t\cdot\wh{\psi^\sharp})=\wh{f^\sharp},
 \end{cases}
\end{equation}
where
\[
 \wh{f^\sharp}=-\ii q_t\wh{H^\sharp}+(\wh{g^\sharp})^\perp+\wh{W^\sharp}.
\]
\subsection{The Green's function and Duhamel's formula in Fourier space}\label{greenformula}
Introduce the column vectors
\[
 \wh{Z^\sharp}=\binom{\wh{a^\sharp}}{\wh{\psi^\sharp}},\qquad
 \wh{\mathcal N^\sharp}=\binom{-\ii q_t\cdot\wh{g^\sharp}}{\wh{f^\sharp}} .
\]
Then~\eqref{fourierfull} takes the form
\begin{equation}\label{matrixfull}
 \pa_t\wh{Z^\sharp}(t,\xi)=
 \mathcal B(t,\xi)\wh{Z^\sharp}(t,\xi)+\wh{\mathcal N^\sharp}(t,\xi),
\end{equation}
where
\[
 \mathcal B(t,\xi)=
 \begin{pmatrix}
  0&-\ii k&-\ii h_t\\
  -\ii c^2 k&-\mu r_t^2-\ell k^2&-1-\ell k h_t\\
  -\ii c^2 h_t&-\ell k h_t&-\mu r_t^2-\ell h_t^2
 \end{pmatrix}.
\]
Since $\Pi(0)=\Pi'(0)=L(0)=0$, the source $\wh{\mathcal N^\sharp}$ contains no linear terms.
For each fixed sheared frequency $\xi=(k,\eta)$, we define the two-parameter Green's function
$\wh G(t,s;\xi)$ for the linear part of~\eqref{matrixfull} as the solution of the initial value problem
\begin{equation}\label{ode}
 \begin{cases}
  \pa_t\wh G(t,s;\xi)=\mathcal B(t,\xi)\wh G(t,s;\xi),\qquad t>s,\\[2pt]
  \wh G(s,s;\xi)=I_3 .
 \end{cases}
\end{equation}
The following lemma gives the composition law, the evolution equation in the initial time $s$, and a
frequency-independent bound for the Green's function.
\begin{lem}\label{greenbasic}
Write $\wh G(t,s)=\wh G(t,s;\xi)$ and $\mathcal B(s)=\mathcal B(s,\xi)$. For $0\le s\le u\le t$, we have
\begin{align}
 \wh G(t,u)\wh G(u,s)&=\wh G(t,s),\label{evolution}\\
 \pa_s\wh G(t,s)&=-\wh G(t,s)\mathcal B(s),\label{backward}\\
 \sup_{\xi\in\R^2}\|\wh G(t,s;\xi)\|&\le C e^{(t-s)/2}.\label{greenenergy}
\end{align}
Here $C$ depends only on $c$.
\end{lem}
\begin{proof}
Fix $s,u$ and set $Y(t)=\wh G(t,u)\wh G(u,s)-\wh G(t,s)$. By~\eqref{ode},
\[
 \pa_tY(t)=\mathcal B(t)Y(t),\qquad Y(u)=0
 \quad\Longrightarrow\quad Y(t)=0,
\]
This proves~\eqref{evolution}. Liouville's formula gives
\[
 \det\wh G(s,0)=\exp\!\left(\int_0^s\operatorname{tr}\mathcal B(\sigma)\dd\sigma\right)
 =\exp\!\left(-(2\mu+\ell)\int_0^s r_\sigma^2\dd\sigma\right)>0.
\]
By~\eqref{evolution} and~\eqref{ode},
\[
 \begin{aligned}
 \wh G(t,s)&=\wh G(t,0)\wh G(s,0)^{-1},\\
 \pa_s\wh G(t,s)
 &=-\wh G(t,0)\wh G(s,0)^{-1}\big(\pa_s\wh G(s,0)\big)\wh G(s,0)^{-1}
 =-\wh G(t,s)\mathcal B(s).
 \end{aligned}
\]
For any $U_s\in\mathbb C^3$, set $(b,v_1,v_2)^{\mathsf T}=\wh G(t,s)U_s$, $v=(v_1,v_2)^{\mathsf T}$, and
$E(t)=c^2|b|^2+|v|^2$. It follows from~\eqref{ode} that
\[
 \begin{aligned}
 &E'(t)=-2\operatorname{Re}(v_2\overline{v_1})-2\mu r_t^2|v|^2-2\ell|q_t\cdot v|^2
 \le |v_1|^2+|v_2|^2\le E(t),\\
 &\min\{1,c^2\}|\wh G(t,s)U_s|^2\le E(t)\le e^{t-s}E(s)
 \le\max\{1,c^2\}e^{t-s}|U_s|^2 .
 \end{aligned}
\]
Taking the supremum over $|U_s|=1$ and $\xi\in\R^2$ and using the equivalence of matrix norms gives~\eqref{greenenergy}.
\end{proof}

Set $f_{\rm c}=-\dv F-\Lm g$. Passing to sheared coordinates in the momentum system~\eqref{con} and
taking the Fourier transform, we obtain
\begin{equation}\label{consfreq}
 \begin{aligned}
 \pa_s\wh{V^\sharp}(s)&=\mathcal B(s)\wh{V^\sharp}(s)+\binom{0}{\wh{f_{\rm c}^\sharp}(s)},\\
 \wh{f_{\rm c}^\sharp}(s)&=-\ii\wh{F^\sharp}(s)q_s+
 (\mu r_s^2 I_2+\ell q_s q_s^{\mathsf T})\wh{g^\sharp}(s).
 \end{aligned}
\end{equation}
We decompose the nonlinear term in~\eqref{matrixfull} as $\wh{\mathcal N^\sharp}(s)=P_s+W_s^0$, where
\begin{equation}\label{paired}
 P_s=\binom{-\ii q_s\cdot\wh{g^\sharp}}{-\ii q_s\wh{H^\sharp}+(\wh{g^\sharp})^\perp},
 \qquad W_s^0=\binom{0}{\wh{W^\sharp}} .
\end{equation}
We now give Duhamel's formula in Fourier space for both $Z$ and $V$.
\begin{lem}\label{duhamelpair}
Let $Z$ be a strong solution of~\eqref{pert} on $[0,T]$, and let $V$ be defined by~\eqref{momdef}. For $0\le t_0\le t\le T$,
\begin{align}
 \wh{Z^\sharp}(t)&=\wh G(t,t_0)\wh{Z^\sharp}(t_0)
    +\int_{t_0}^t\wh G(t,s)(P_s+W_s^0)\dd s,\label{ZDfreq}\\
 \wh{V^\sharp}(t)&=\wh G(t,t_0)\wh{V^\sharp}(t_0)
    +\int_{t_0}^t\wh G(t,s)\binom{0}{\wh{f_{\rm c}^\sharp}(s)}\dd s.\label{duh}
\end{align}
When $t_0=0$, we have $\wh{Z^\sharp}(0)=\wh Z_0$ and $\wh{V^\sharp}(0)=\wh V_0$, where $V_0=(a_0,(1+a_0)\psi_0)$.
\end{lem}
\begin{proof}
Fix $t$. On $|\xi|\le R$, equations~\eqref{backward}, \eqref{matrixfull}, \eqref{consfreq}, and~\eqref{paired} give
\[
 \begin{aligned}
 \frac{\mathrm d}{\mathrm ds}\big[\wh G(t,s)\wh{Z^\sharp}(s)\big]
 &=\wh G(t,s)\big[\pa_s\wh{Z^\sharp}(s)-\mathcal B(s)\wh{Z^\sharp}(s)\big]\\
 &=\wh G(t,s)(P_s+W_s^0),\\
 \frac{\mathrm d}{\mathrm ds}\big[\wh G(t,s)\wh{V^\sharp}(s)\big]
 &=\wh G(t,s)\binom{0}{\wh{f_{\rm c}^\sharp}(s)} .
 \end{aligned}
\]
Integrate in $s$ from $t_0$ to $t$ and use $\wh G(t,t)=I_3$. Both sources belong to $C([0,T];H^2)$ in
sheared coordinates. By~\eqref{greenenergy} we can pass to the limit $R\to\infty$ to
obtain~\eqref{ZDfreq} and~\eqref{duh} in $H^2$.
\end{proof}
\subsection{Propagation estimates outside the low-frequency disk}\label{outersec}
For $0\le s\le t$ and a sheared frequency $\xi=(k,\eta)$, write $K=|k|$, $\tau=t-s$, and set
\[
 q_u=(k,\eta-ku)^{\mathsf T},\qquad r_u=|q_u|,\qquad
 r_*=\min_{s\le u\le t}r_u,\qquad D=\max\{r_s,r_t\}.
\]
Recall that $I(t,s)=\int_s^t r_u^2\dd u$ and define the dissipation integral
\[
 J(t,s)=\int_s^t\min\left\{\mu r_u^2,\frac{c^2}{\nu}\right\}\dd u .
\]
Fix sufficiently large constants $R_0,C_*\ge1$ and set $N=C_*\mu^{-1/2}$. Choose
\[
 0<\mu\le\mu_0\le
 \min\!\left\{1,\left(\frac{C_*}{8R_0}\right)^2,
 \left(\frac{c}{\beta C_*}\right)^2,\frac1{C_*^2}\right\}.
\]
Since $\mu\le\nu\le\beta\mu$,
\[
 \begin{aligned}
 N&\ge C_*\mu_0^{-1/2}\ge 8R_0,\qquad
 \mu N=C_*\sqrt\mu\le C_*\sqrt{\mu_0}\le1,\\
 \nu N&\le\beta C_*\sqrt\mu\le c
 \quad\Longrightarrow\quad N\le c/\nu,\qquad
 C_*^2=\mu N^2\le\mu c^2/\nu^2\le c^2/\nu .
 \end{aligned}
\]
At each time $u\in[s,t]$, we call $r_u\le R_0$ the low-frequency disk, $R_0\le r_u\le N$ the oscillatory
region, and $r_u\ge N$ the strongly dissipative region. In what follows, we may decrease the constant
$d>0$ a finite number of times.

We first estimate the frequency along a shear characteristic and bound the dissipation integral $J(t,s)$
in terms of the endpoint frequencies.
\begin{lem}\label{pathbounds}
For all $0\le s\le t$, $\xi\in\R^2$, and $u\in[s,t]$,
\begin{equation}\label{end}
 \begin{gathered}
 K\le r_*\le r_u\le D,\qquad D\le r_*+K\tau\le(1+\tau)r_*,\\
 J(t,s)\ge\frac{\tau}{4}\min\!\left\{\mu D^2,\frac{c^2}{\nu}\right\}.
 \end{gathered}
\end{equation}
In particular,
\[
 \begin{aligned}
 D\le N&\quad\Longrightarrow\quad J(t,s)=\mu I(t,s)\ge\frac{\mu\tau D^2}{4},\\
 D>N&\quad\Longrightarrow\quad J(t,s)\ge\frac{C_*^2\tau}{4}.
 \end{aligned}
\]
\end{lem}
\begin{proof}
Write $u=(1-\theta)s+\theta t$, where $0\le\theta\le1$, and choose $u_*\in[s,t]$ such that $r_{u_*}=r_*$. Then
\[
 \begin{aligned}
 K\le r_*\le r_u&=|(1-\theta)q_s+\theta q_t|\le(1-\theta)r_s+\theta r_t\le D,\\
 |r_u-r_*|&\le|q_u-q_{u_*}|=K|u-u_*|\le K\tau,\\
 D&\le r_*+K\tau\le(1+\tau)r_* .
 \end{aligned}
\]
If $D=0$, then $I=J=0$. If $D>0$, the bound $r_u\le D$ and~\eqref{mxI} yield
\[
 \begin{aligned}
 \min\!\left\{\mu r_u^2,\frac{c^2}{\nu}\right\}
 &\ge r_u^2\min\!\left\{\mu,\frac{c^2}{\nu D^2}\right\},\\
 J(t,s)&\ge I(t,s)\min\!\left\{\mu,\frac{c^2}{\nu D^2}\right\}
 \ge\frac{\tau}{4}\min\!\left\{\mu D^2,\frac{c^2}{\nu}\right\}.
 \end{aligned}
\]
By $\mu N^2=C_*^2\le c^2/\nu$, \eqref{mxI}, and~\eqref{end},
\[
 \begin{aligned}
 D\le N&\ \Longrightarrow\ \mu r_u^2\le\mu N^2\le c^2/\nu
 \ \Longrightarrow\ J=\mu I\ge\mu\tau D^2/4,\\
 D>N&\ \Longrightarrow\ J\ge\tfrac{\tau}{4}\min\{\mu N^2,c^2/\nu\}=C_*^2\tau/4 .
 \end{aligned}\qedhere
\]
\end{proof}
The density couples directly only to the velocity component parallel to $q_t$. We therefore decompose the
velocity into longitudinal and transverse components. This allows us to recover density dissipation
through a modified energy in the strongly dissipative region and to separate the two acoustic modes by
diagonalization in the oscillatory region. Both steps enter the Green's function estimates in
Lemma~\ref{outside}.
\step{Longitudinal and transverse velocity components.}
Fix $s,\xi$ and $U_s\in\mathbb C^3$, and write $(b,v_1,v_2)^{\mathsf T}=\wh G(t,s;\xi)U_s$ and
$v=(v_1,v_2)^{\mathsf T}$. A prime denotes differentiation with respect to $t$ at fixed $s,\xi$. We
abbreviate $q=q_t$, $h=h_t$, and $r=r_t$.
Equation~\eqref{ode} gives
\[
 b'(t)=-\ii q_t\cdot v(t),\qquad
 v'(t)=-\ii c^2q_t b(t)-\mu r_t^2v(t)-\ell q_t(q_t\cdot v(t))-v_2(t)e_1 .
\]
For $r_t>0$, define
\[
 n(t)=\frac{q_t}{r_t}=\frac{(k,h_t)^{\mathsf T}}{r_t},\qquad
 n^\perp(t)=\frac{(-h_t,k)^{\mathsf T}}{r_t},\qquad
 \sigma(t)=\frac{r_t'}{r_t}=-\frac{kh_t}{r_t^2},\qquad d_1(t)=\frac{2k^2}{r_t^2}.
\]
Since $q_t'=(0,-k)^{\mathsf T}$ and $r_t'=q_t\cdot q_t'/r_t$, we have
\[
 n'(t)=\frac{q_t'}{r_t}-\frac{r_t'}{r_t}n(t)=-\frac{k^2}{r_t^2}n^\perp(t),\qquad
 (n^\perp)'(t)=\frac{k^2}{r_t^2}n(t),\qquad |\sigma(t)|\le\tfrac12 .
\]
Define the longitudinal velocity $l(t)=n(t)\cdot v(t)$ and the transverse velocity
$w(t)=n^\perp(t)\cdot v(t)$. In this section we write
\[
 W(t)=\big(cb(t),l(t),w(t)\big)^{\mathsf T},\qquad
 v(t)=l(t)n(t)+w(t)n^\perp(t),\qquad v_2(t)=\frac{h_t l(t)+kw(t)}{r_t}.
\]
We suppress the time argument $t$. Using $q_t\cdot v=r_t l$ and $\nu=\mu+\ell$, we find
\[
 \begin{aligned}
 (cb)'&=-\ii cr_t l,\\
 l'&=n'\cdot v+n\cdot v'
 =-\frac{k^2}{r_t^2}w-\ii c^2r_t b-\nu r_t^2 l-\frac{k}{r_t}v_2\\
 &=-\ii c^2r_t b+(\sigma-\nu r_t^2)l-d_1w,\\
 w'&=(n^\perp)'\cdot v+n^\perp\cdot v'
 =\frac{k^2}{r_t^2}l-\mu r_t^2 w+\frac{h_t}{r_t}v_2
 =l-(\sigma+\mu r_t^2)w .
 \end{aligned}
\]
Hence $W(t)$ satisfies
\[
 W'(t)=\big(\mathsf M(t)+\mathcal E(t)\big)W(t),\quad
 \mathsf M(t)=\begin{pmatrix}0&-\ii cr_t&0\\-\ii cr_t&-\nu r_t^2&0\\0&0&-\mu r_t^2\end{pmatrix},\quad
 \mathcal E(t)=\begin{pmatrix}0&0&0\\0&\sigma(t)&-d_1(t)\\0&1&-\sigma(t)\end{pmatrix}.
\]
We first estimate the Green's function in the strongly dissipative and oscillatory regions separately,
then combine the estimates to obtain a uniform bound outside the low-frequency disk.
\begin{lem}\label{outside}
Let $0\le s\le t$ and $\tau=t-s$. There exist constants $C,d>0$ such that
\begin{align}
 r_*\ge N
 &\quad\Longrightarrow\quad \|\wh G(t,s)\|\le C e^{-dJ(t,s)},\label{strongpath}\\
 R_0\le r_*\le D\le N
 &\quad\Longrightarrow\quad \|\wh G(t,s)\|\le C\frac{r_s}{r_*}
 \left(\frac{r_t}{r_*}\right)^{1/2}e^{-\mu I(t,s)/2},\label{osc}\\
 r_*\ge R_0
 &\quad\Longrightarrow\quad \|\wh G(t,s)\|\le C(1+\tau)^{3/2}e^{-dJ(t,s)}.\label{cross}
\end{align}
\end{lem}
\begin{proof}
Since $|W(t)|^2=c^2|b(t)|^2+|v(t)|^2$, it suffices to bound $|W(t)|/|W(s)|$ for every $U_s\neq 0$.
\step{Step 1. The strongly dissipative estimate~\eqref{strongpath}.}
Write $A^*=\overline A^{\mathsf T}$ for the conjugate transpose. In particular,
\[
 W^*=(c\overline b,\overline l,\overline w),\qquad W^*W=c^2|b|^2+|l|^2+|w|^2.
\]
To recover dissipation for the density component, set
\[
 z=\frac{\nu r}{c},\qquad p=\frac{z}{4(1+z^2)},\qquad
 H=\begin{pmatrix}1&-\ii p\\ \ii p&1\end{pmatrix},\qquad
 \HH=\diag(H,1).
\]
\[
 F(t)=W^*\HH W=|W|^2+2p\operatorname{Im}\big(\overline{cb}\,l\big).
\]
Since $2z\le 1+z^2$ and $z'=\sigma z$,
\[
 \begin{aligned}
 &0<p\le\tfrac18,\qquad \operatorname{spec}\HH=\{1-p,1,1+p\},
 \qquad \tfrac78|W|^2\le F\le\tfrac98|W|^2,\\
 &\|\HH'\|=|p'|=\frac{|1-z^2|\,z|\sigma|}{4(1+z^2)^2}
 \le p|\sigma|\le\tfrac1{16},\qquad
 \|\mathcal E\|\le (2\sigma^2+d_1^2+1)^{1/2}\le 3 .
 \end{aligned}
\]
Substitution of $W'=(\mathsf M+\mathcal E)W$ gives
\[
 \begin{aligned}
 F'&=(W')^*\HH W+W^*\HH'W+W^*\HH W'\\
 &= W^*(\mathsf M^*\HH+\HH\mathsf M)W+
 W^*(\HH'+\mathcal E^*\HH+\HH\mathcal E)W,\\
 \|\HH'+\mathcal E^*\HH+\HH\mathcal E\|
 &\le \|\HH'\|+2\|\HH\|\,\|\mathcal E\|\le\tfrac1{16}+2\cdot\tfrac98\cdot3\le7 .
 \end{aligned}
\]
For the principal part, write
\[
 \mathsf M=\diag\!\left(\frac{c^2}{\nu}Q_z,-\mu r^2\right),\quad
 Q_z=\begin{pmatrix}0&-\ii z\\-\ii z&-z^2\end{pmatrix},\quad
 Q_z^*H+HQ_z=\begin{pmatrix}-2pz&\ii pz^2\\-\ii pz^2&2pz-2z^2\end{pmatrix}.
\]
For any $X=(x,y)^{\mathsf T}\in\mathbb C^2$, the inequality $2pz+pz^3=z^2(2+z^2)/[4(1+z^2)]\le z^2/2$ gives
\[
 \begin{aligned}
 X^*(Q_z^*H+HQ_z)X
 &=-2pz|x|^2+(2pz-2z^2)|y|^2+2\operatorname{Re}(\ii pz^2\overline{x}y)\\
 &\le-2pz|x|^2+(2pz-2z^2)|y|^2+pz|x|^2+pz^3|y|^2\\
 &\le-pz|x|^2-z^2|y|^2 .
 \end{aligned}
\]
Set $j(t)=\pa_t J(t,s)=\min\{\mu r_t^2,c^2/\nu\}$. Since $\nu\ge\mu$,
\[
 \begin{aligned}
 \frac{c^2}{\nu}pz&=\frac{c^2}{4\nu}\frac{z^2}{1+z^2}
 \ge\frac18\min\{\nu r^2,c^2/\nu\}\ge\frac18j(t),\qquad
 \frac{c^2}{\nu}z^2=\nu r^2,\\
 W^*(\mathsf M^*\HH+\HH\mathsf M)W
 &=\frac{c^2}{\nu}X^*(Q_z^*H+HQ_z)X-2\mu r^2|w|^2,\quad X=(cb,l)^{\mathsf T},\\
 F'&\le-\tfrac18 j(t)|cb|^2-\nu r^2|l|^2-2\mu r^2|w|^2+7|W|^2
 \le\big(7-\tfrac18j(t)\big)|W|^2 .
 \end{aligned}
\]
For $r\ge N$, choosing $C_*^2\ge112$ gives
\[
 j(t)\ge\min\{\mu N^2,c^2/\nu\}=C_*^2\ge112
 \quad\Longrightarrow\quad 7\le\frac{j(t)}{16}.
\]
Thus
\[
 F'\le-\frac{j(t)}{16}|W|^2\le-\frac{j(t)}{18}F,\qquad
 \frac{\mathrm d}{\mathrm dt}\big(e^{J(t,s)/18}F(t)\big)
 =e^{J(t,s)/18}\Big(F'(t)+\frac{j(t)}{18}F(t)\Big)\le0 .
\]
Since $J(t,s)=\int_s^t j(a)\dd a$ and $J(s,s)=0$,
\[
 \begin{aligned}
 e^{J(t,s)/18}F(t)-F(s)
 &=\int_s^t\frac{\mathrm d}{\mathrm da}\big(e^{J(a,s)/18}F(a)\big)\dd a\le0,\\
 \tfrac78|W(t)|^2&\le F(t)\le e^{-J(t,s)/18}F(s)\le\tfrac98e^{-J(t,s)/18}|W(s)|^2 .
 \end{aligned}
\]
Consequently,
\[
 |W(t)|\le \frac3{\sqrt7}e^{-J(t,s)/36}|W(s)|,\qquad
 \|\wh G(t,s)\|\le\frac{3\max\{1,c\}}{\sqrt7\min\{1,c\}}e^{-J(t,s)/36}.
\]
\step{Step 2. Diagonalization in the oscillatory region \(\boldsymbol{R_0\le r_u\le N}\).}
In this region,
\[
 0<z=\frac{\nu r}{c}\le\frac{\nu N}{c}\le1,\qquad
 \omega_z=\sqrt{1-z^2/4}\in[\sqrt3/2,1],\qquad
 \omega_z'=-\frac{\sigma z^2}{4\omega_z}.
\]
The characteristic polynomial $\det(\lambda I_3-\mathsf M)=(\lambda+\mu r^2)(\lambda^2+\nu r^2\lambda+c^2r^2)$ gives
\[
 \lambda_\pm=-\frac{\nu r^2}{2}\pm\ii cr\omega_z,\qquad
 \lambda_0=-\mu r^2,\qquad \mathcal A=\diag(\lambda_+,\lambda_-,\lambda_0).
\]
Set $a_\pm=\ii\lambda_\pm/(cr)=\mp\omega_z-\ii z/2$. Then
\[
 T_z=\begin{pmatrix}1&1&0\\a_+&a_-&0\\0&0&1\end{pmatrix},\qquad
 T_z^{-1}=\frac1{2\omega_z}\begin{pmatrix}a_-&-1&0\\-a_+&1&0\\0&0&2\omega_z\end{pmatrix},
 \qquad \mathsf M T_z=T_z\mathcal A .
\]
Since $|a_\pm|=1$, we have $\|T_z\|+\|T_z^{-1}\|\le C$. Substituting $W=T_z\wt W$ gives
\[
 \begin{aligned}
 T_z\wt W'&=T_z\mathcal A\wt W+(\mathcal E T_z-T_z')\wt W,\qquad
 \wt W'=(\mathcal A+E)\wt W,\\
 \sigma a_\pm-a_\pm'&=\mp(\sigma\omega_z-\omega_z')=\mp\frac{\sigma}{\omega_z},\\
 E&=T_z^{-1}\begin{pmatrix}0&0&0\\-\sigma/\omega_z&\sigma/\omega_z&-d_1\\a_+&a_-&-\sigma\end{pmatrix}
 =\begin{pmatrix}u&-u&d_1/(2\omega_z)\\-u&u&-d_1/(2\omega_z)\\a_+&a_-&-\sigma\end{pmatrix},
 \quad u=\frac{\sigma}{2\omega_z^2}.
 \end{aligned}
\]
Write $D_e=\diag(u,u,-\sigma)$ and $B_e=E-D_e$. For $i,j\in\{+,-,0\}$ with $i\ne j$,
\[
 \begin{aligned}
 |\lambda_+-\lambda_-|&=2cr\omega_z,\quad |\lambda_\pm-\lambda_0|\ge cr\omega_z\ge\tfrac{\sqrt3}2cr,\\
 \lambda_\pm'&=-\nu r^2\sigma\pm\ii cr(\sigma\omega_z+\omega_z'),\qquad
 \lambda_0'=-2\mu r^2\sigma,\qquad
 |\lambda_i'-\lambda_j'|\le Cr|\sigma| .
 \end{aligned}
\]
Using $\sigma=-kh/r^2$ and $d_1=2k^2/r^2$, we obtain
\[
 \begin{aligned}
 &|\sigma'|=\frac{k^2|k^2-h^2|}{r^4}\le\frac{d_1}{2},\qquad
 d_1'=-2\sigma d_1,\qquad
 u'=\frac{\sigma'}{2\omega_z^2}-\frac{\sigma\omega_z'}{\omega_z^3},\\
 &\|D_e\|\lesssim|\sigma|,\qquad \|B_e\|\lesssim1,\qquad
 \|B_e'\|\lesssim|\sigma|+d_1 .
 \end{aligned}
\]
Set $Q_{ii}=0$. For $i\ne j$, define
\[
 Q_{ij}=-\frac{(B_e)_{ij}}{\lambda_i-\lambda_j},\qquad
 Q_{ij}'=-\frac{(B_e')_{ij}}{\lambda_i-\lambda_j}
 +\frac{(B_e)_{ij}(\lambda_i'-\lambda_j')}{(\lambda_i-\lambda_j)^2}.
\]
Choosing $R_0$ sufficiently large, we obtain
\[
 \|Q\|\le\frac Cr\le\frac C{R_0}\le\tfrac12,\qquad
 \|(I_3+Q)^{-1}\|\le2,\qquad \|Q'\|\lesssim\frac{|\sigma|+d_1}{r}.
\]
Set $\wt W=(I_3+Q)Y$. With the convention $[A,B]=AB-BA$, we have
\[
 \begin{gathered}
 {}[\mathcal A,Q]_{ij}=(\lambda_i-\lambda_j)Q_{ij}=-(B_e)_{ij},\qquad
 [\mathcal A,Q]+B_e=0,\\[2pt]
 \begin{aligned}
 (I_3+Q)Y'&=\big[(\mathcal A+D_e+B_e)(I_3+Q)-Q'\big]Y\\
 &=(I_3+Q)(\mathcal A+D_e)Y+\big([D_e,Q]+B_eQ-Q'\big)Y,\\
 Y'&=(\mathcal A+D_e+\mathcal R_e)Y,\qquad
 \mathcal R_e=(I_3+Q)^{-1}\big([D_e,Q]+B_eQ-Q'\big).
 \end{aligned}
 \end{gathered}
\]
Set
\[
 B_0=\begin{pmatrix}
 0&0&0\\0&0&0\\a_+&a_-&0
 \end{pmatrix},\qquad
 Q_0=\begin{pmatrix}
 0&0&0\\0&0&0\\[2pt]
 \dfrac{a_+}{\lambda_+-\lambda_0}&\dfrac{a_-}{\lambda_--\lambda_0}&0
 \end{pmatrix},\qquad B_0Q_0=0 .
\]
\[
 \begin{aligned}
 &\|B_e-B_0\|\lesssim|\sigma|+d_1,\qquad
 \|Q-Q_0\|\lesssim (|\sigma|+d_1)/r,\\
 &\|B_eQ\|=\|(B_e-B_0)Q+B_0(Q-Q_0)\|\lesssim (|\sigma|+d_1)/r,\\
 &\|\mathcal R_e\|\le2\big(2\|D_e\|\,\|Q\|+\|B_eQ\|+\|Q'\|\big)
 \lesssim\frac{|\sigma|+d_1}{r}.
 \end{aligned}
\]
\step{Step 3. The oscillatory estimate~\eqref{osc}.}
Choose $t_*\in[s,t]$ such that $r_{t_*}=r_*$. Since $r_a^2=k^2+(\eta-ka)^2$,
\[
 \sigma(a)\le0\ \ (s\le a<t_*),\quad \sigma(a)\ge0\ \ (t_*<a\le t),\quad
 \int_s^t\frac{|\sigma(a)|}{r_a}\dd a
 =\frac2{r_*}-\frac1{r_s}-\frac1{r_t}\le\frac2{R_0}.
\]
For $k\ne0$,
\[
 \frac{\mathrm d}{\mathrm da}\arctan\frac{h_a}{k}
 =-\frac{k^2}{k^2+h_a^2}=-\frac{d_1(a)}2,\qquad
 \int_s^t\frac{d_1(a)}{r_a}\dd a
 \le\frac2{R_0}\left(\arctan\frac{h_s}{k}-\arctan\frac{h_t}{k}\right)\le\frac{2\pi}{R_0}.
\]
When $k=0$, we have $\sigma=d_1=0$. In either case, $\int_s^t\|\mathcal R_e(a)\|\dd a\le C/R_0$. By Step~2,
\[
 \begin{aligned}
 \tfrac12(|Y|^2)'&=\operatorname{Re}\,Y^*(\mathcal A+D_e+\mathcal R_e)Y\\
 &=\big(-\tfrac12\nu r^2+u\big)(|Y_+|^2+|Y_-|^2)
  +(-\mu r^2-\sigma)|Y_0|^2+\operatorname{Re}\,Y^*\mathcal R_eY\\
 &\le\big(-\tfrac12\mu r^2+\max\{u,-\sigma\}+\|\mathcal R_e\|\big)|Y|^2 .
 \end{aligned}
\]
Write $\omega(a)=\omega_{z(a)}$. Then
\[
 \begin{aligned}
 &\tfrac12\left(\log\frac r{\omega_z}\right)'
 =\tfrac12\left(\sigma+\frac{\sigma z^2}{4\omega_z^2}\right)
 =\frac{\sigma}{2\omega_z^2}=u,\qquad
 \max\{u,-\sigma\}=\begin{cases}-\sigma,&\sigma\le0,\\ u,&\sigma>0,\end{cases}\\
 &\int_s^t\max\{u,-\sigma\}\dd a
 =-\int_s^{t_*}\sigma\dd a+\int_{t_*}^t u\dd a
 =\log\frac{r_s}{r_*}+\frac12\log\frac{r_t\,\omega(t_*)}{r_*\,\omega(t)} .
 \end{aligned}
\]
Since $\sqrt3/2\le\omega(a)\le1$,
\[
 \begin{aligned}
 |Y(t)|&\le |Y(s)|\exp\!\left(-\frac{\mu}{2}I(t,s)+\int_s^t
 \big(\max\{u(a),-\sigma(a)\}+\|\mathcal R_e(a)\|\big)\dd a\right)\\
 &\le C e^{-\mu I(t,s)/2}\frac{r_s}{r_*}\left(\frac{r_t}{r_*}\right)^{1/2}|Y(s)|.
 \end{aligned}
\]
The equivalence $|W|=|T_z(I_3+Q)Y|\asymp|Y|$ now yields~\eqref{osc}.
\step{Step 4. The uniform estimate~\eqref{cross} outside the low-frequency disk.}
If $r_*\ge N$, the result follows from~\eqref{strongpath}. Suppose that $R_0\le r_*<N$. By convexity of
$r_u^2$, we have $\{u\in[s,t]:r_u\le N\}=[a,b]$. By~\eqref{evolution},
\[
 r_*=\min_{a\le u\le b}r_u,\qquad
 \wh G(t,s)=\wh G(t,b)\wh G(b,a)\wh G(a,s).
\]
Lemma~\ref{pathbounds} gives $J(t,s)=J(t,b)+\mu I(b,a)+J(a,s)$ and $D\le(1+\tau)r_*$.
Applying~\eqref{osc} on $[a,b]$ and~\eqref{strongpath} on the strongly dissipative segments on either
side, we obtain, for $0<d\le1/2$,
\[
 \begin{aligned}
 \|\wh G(t,s)\|&\lesssim e^{-dJ(t,b)}\frac{r_a}{r_*}
 \left(\frac{r_b}{r_*}\right)^{1/2}e^{-\mu I(b,a)/2}e^{-dJ(a,s)}\\
 &\le (D/r_*)^{3/2} e^{-dJ(t,s)}
 \le (1+\tau)^{3/2}e^{-dJ(t,s)} .
 \end{aligned}\qedhere
\]
\end{proof}

\subsection{Propagation estimates inside the low-frequency disk}
When $K=|k|$ is small, $h_u=\eta-ku$ varies slowly and the frequency path may remain inside the
low-frequency disk for a long time. We estimate the Green's function for $r_t\le R_0$, allowing the
initial frequency to lie inside or outside the disk.
\begin{lem}\label{low}
Set $\rho_u^\sharp=\max\{r_u,\sqrt K\}$. If $0<K\le R_0$ and $r_t\le R_0$, then
\begin{equation}\label{lowest}
 \|\wh G(t,s)\|\le C K^{-1/4}(\rho_t^\sharp)^{-1/2}
                     \la r_s\ra e^{-dJ(t,s)} .
\end{equation}
\end{lem}
\begin{proof}
Since $r_t\le R_0$ and $r_u^2=k^2+(\eta-ku)^2$ is convex, for $A\in\{R_0,N\}$ we have
\[
 \{u\in[s,t]:r_u\le A\}=[s_A,t],\qquad
 \begin{cases}
 s_A=s,&r_s\le A,\\
 s_A>s,\quad r_{s_A}=A,\quad r_u\downarrow A\ (s\le u\le s_A),&r_s>A .
 \end{cases}
\]
Hence $s\le s_N\le s_{R_0}\le t$. Lemma~\ref{pathbounds} and estimates~\eqref{strongpath} and~\eqref{osc} give
\[
 \|\wh G(s_N,s)\|\lesssim e^{-dJ(s_N,s)},\quad
 \|\wh G(s_{R_0},s_N)\|\lesssim\frac{r_{s_N}}{r_{s_{R_0}}} e^{-dJ(s_{R_0},s_N)}.
\]
Choose $M_c\gg1$ and $0<\kappa_0<1$ such that $M_c\kappa_0+\kappa_0^2<R_0$. When $K\ge\kappa_0^2$, we
obtain from~\eqref{greenenergy} that
\[
 t-s_{R_0}\le 2R_0/K,\quad J(t,s_{R_0})\le 2\mu R_0^3/\kappa_0^2,\quad
 e^{dJ(t,s)}\|\wh G(t,s)\|\lesssim\la r_s\ra\lesssim K^{-1/4}(\rho_t^\sharp)^{-1/2}\la r_s\ra .
\]
Henceforth assume $0<K<\kappa_0^2$. For $u\in[s_N,t]$, Lemma~\ref{pathbounds} gives $J(u,s_N)=\mu I(u,s_N)$.
\step{Step 1. Change of variables in the outer region \(\boldsymbol{|h|\ge M_c\sqrt K}\).}
Write $U_u=\wh G(u,s)U_s=(b,v_1,v_2)^{\mathsf T}$ and define
\[
 \delta=\ii q\cdot v=\ii r l,\qquad
 \zeta=b+\ii q^\perp\cdot v=b+\ii r w,\qquad
 \sigma=r'/r,\qquad d_1=2k^2/r^2 .
\]
By~\eqref{ode} and the equations for $l,w$ in Section~\ref{outersec},
\[
 \begin{aligned}
 b'&=-\delta,\qquad
 \delta'=\ii r(l'+\sigma l)=(c^2r^2+d_1)b+(2\sigma-\nu r^2)\delta-d_1\zeta,\\
 \zeta'&=-\delta+\ii r(w'+\sigma w)=-\ii\mu r^3w=\mu r^2(b-\zeta).
 \end{aligned}
\]
Set
\[
 \chi_v=\frac{2k^2}{c^2r^4+2k^2},\qquad b_v=\frac{\mu}{c^2}(1-\chi_v),\qquad
 x=\binom{cr^{-1/2}(b-\chi_v\zeta)}{r^{-3/2}\delta},\qquad
 \mathfrak z=\zeta-b_v\delta .
\]
Using $\chi_v(c^2r^2+d_1)=d_1$, $b_v(c^2r^2+d_1)=\mu r^2$, and $\chi_v'=-4\sigma\chi_v(1-\chi_v)$ gives
\[
 \begin{aligned}
 \delta'&=(c^2r^2+d_1)(b-\chi_v\zeta)+(2\sigma-\nu r^2)\delta,\\
 (b-\chi_v\zeta)'&=-\delta-\mu r^2\chi_v(b-\chi_v\zeta)+R_v\zeta,\\
 (\zeta-b_v\delta)'&=-\mu r^2(1-\chi_v)(\zeta-b_v\delta)+C_v\delta,\\
 R_v&=\chi_v(1-\chi_v)(\mu r^2+4\sigma),\qquad
 C_v=b_v[(\ell+\mu\chi_v)r^2-2\sigma]-b_v'.
 \end{aligned}
\]
Substituting $\delta=r^{3/2}x_2$ and $\zeta=\mathfrak z+b_vr^{3/2}x_2$, we obtain
\begin{equation}\label{two}
 \begin{aligned}
 x'&=\mathsf A x+f\mathfrak z e_1,\qquad
 \mathfrak z'=-\mu r^2(1-\chi_v)\mathfrak z+j x_2,\\
 \mathsf A&=\begin{pmatrix}
 -\sigma/2-\mu r^2\chi_v&-cr+cb_vrR_v\\
 cr+2k^2/(cr^3)&\sigma/2-\nu r^2
 \end{pmatrix},\quad f=cr^{-1/2}R_v,\quad j=r^{3/2}C_v .
 \end{aligned}
\end{equation}
Since $|\sigma|\le K/r$, $\chi_v\lesssim K^2/r^4$, and $|b_v'|\lesssim\mu\chi_v K/r$,
\begin{equation}\label{fj}
 |f|\lesssim\mu K^2r^{-5/2}+K^3r^{-11/2},\qquad
 |j|\lesssim\mu^2r^{7/2}+\mu Kr^{1/2}.
\end{equation}
\step{Propagation for the homogeneous acoustic system.}
Set
\[
 a_1=-\frac{\sigma}{2cr}+\frac{(\nu-\mu\chi_v)r}{2c},\qquad
 a_2=1-b_vR_v,\qquad a_3=\frac1{1-\chi_v}.
\]
In view of $K/r^2\le M_c^{-2}$ and $\nu N\le\beta C_*\sqrt{\mu_0}$, choosing $M_c$ sufficiently large and
$\mu_0$ sufficiently small gives
\[
 \chi_v\le\tfrac14,\quad |a_1|+|a_2-1|\le C(M_c^{-2}+\nu N)\le\tfrac12,\quad
 \varpi=\sqrt{a_2a_3-a_1^2}\ge\tfrac12 .
\]
\[
 \mathsf A=-\tfrac12(\nu+\mu\chi_v)r^2 I_2+cr
 \begin{pmatrix}a_1&-a_2\\a_3&-a_1\end{pmatrix},\quad
 T=\begin{pmatrix}1&1\\(a_1-\ii\varpi)/a_2&(a_1+\ii\varpi)/a_2\end{pmatrix}.
\]
Using $\det T=2\ii\varpi/a_2$, $|\sigma'|\le K^2/r^2$, $|r'|\le K$, and $|R_v'|\lesssim\chi_v(\mu Kr+K^2/r^2)$, we obtain
\[
 \begin{aligned}
 |a_1'|&\lesssim K^2r^{-3}+\nu K,\quad
 |a_2'|\lesssim\mu^2K^3r^{-3}+\mu K^4r^{-6},\quad |a_3'|\lesssim K^3r^{-5},\\
 \|T^{\pm1}\|&\lesssim1,\qquad
 \|T^{-1}T'\|\lesssim |a_1'|+|a_2'|+|a_3'|\lesssim K^2r^{-3}+\nu K .
 \end{aligned}
\]
On every segment $[a,b_*]\subset[s_N,t]$ in the outer region, we have $K/\sqrt2\le|r'|\le K$. Thus
\[
 \int_a^{b_*}\|T^{-1}T'\|\dd u\lesssim
 \int_{M_c\sqrt K}^{N}(Kr^{-3}+\nu)\dd r\lesssim M_c^{-2}+\nu N .
\]
For $x'=\mathsf A x$, put $y=T^{-1}x$. Then
\[
 \begin{aligned}
 y'&=\big[-\tfrac12(\nu+\mu\chi_v)r^2 I_2+\ii cr\varpi\diag(1,-1)-T^{-1}T'\big]y,\\
 \tfrac12(|y|^2)'&\le(-\tfrac12\mu r^2+\|T^{-1}T'\|)|y|^2,\\
 |x_p|&\lesssim |x_a|\exp\!\left(-\tfrac{\mu}2 I(p,a)+\int_a^p\|T^{-1}T'\|\dd u\right)
 \lesssim e^{-\mu I(p,a)/2}|x_a|,\quad a\le p\le b_* .
 \end{aligned}
\]
\step{Step 2. Coupling estimates in the outer region.}
By~\eqref{two}, the preceding bound, and $1-\chi_v\ge3/4$, we have, for $a\le p\le b_*$,
\[
 \begin{aligned}
 |x_p|&\lesssim e^{-\mu I(p,a)/2}|x_a|+
 \int_a^p e^{-\mu I(p,u)/2}|f(u)|\,|\mathfrak z_u|\dd u,\\
 |\mathfrak z_p|&\le e^{-3\mu I(p,a)/4}|\mathfrak z_a|+
 \int_a^p e^{-3\mu I(p,u)/4}|j(u)|\,|x_u|\dd u .
 \end{aligned}
\]
Set
\[
 X=\sup_{a\le p\le b_*} e^{\mu I(p,a)/8}|x_p|,\qquad
 J_f(p)=C\int_a^p e^{-\mu I(p,u)/2}
 (\mu^2 r_u^{7/2}+\mu Kr_u^{1/2})\dd u .
\]
By~\eqref{fj} and the identity $I(p,a)=I(p,u)+I(u,a)$,
\begin{equation}\label{Vol}
 \begin{aligned}
 e^{\mu I(p,a)/8}|\mathfrak z_p|&\le |\mathfrak z_a|+J_f(p)X,\\
 X&\le C|x_a|+C|\mathfrak z_a|\int_a^{b_*}|f(u)|\dd u
 +CX\int_a^{b_*}|f(u)|J_f(u)\dd u .
 \end{aligned}
\end{equation}
\step{Decreasing segment.}
Since $-r'\le K$,
\[
 I(p,u)\ge K^{-1}\int_{r_p}^{r_u}z^2\dd z
 =\frac{r_u^3-r_p^3}{3K}.
\]
Set $y=z^3-r_p^3$. Using $\sqrt{y+r_p^3}\le\sqrt y+r_p^{3/2}$ and $(y+r_p^3)^{-1/2}\le y^{-1/2}$, we obtain
\[
 \begin{aligned}
 J_f(p)&\lesssim\int_{r_p}^\infty
 \left(\frac{\mu^2}{K}z^{7/2}+\mu z^{1/2}\right)e^{-\mu(z^3-r_p^3)/(6K)}\dd z\\
 &\lesssim\int_0^\infty
 \left[\frac{\mu^2}{K}(y^{1/2}+r_p^{3/2})+\mu y^{-1/2}\right]e^{-\mu y/(6K)}\dd y\\
 &\lesssim \frac{\mu^2}{K}\left[\left(\frac K\mu\right)^{3/2}
 +r_p^{3/2}\frac K\mu\right]+\mu\left(\frac K\mu\right)^{1/2}
 \lesssim \mu r_p^{3/2}+\sqrt{\mu K}.
 \end{aligned}
\]
\step{Increasing segment.}
Since $r_u\le r_p$ and $\partial_u e^{-\mu I(p,u)/2}=\tfrac{\mu}2r_u^2 e^{-\mu I(p,u)/2}$,
\[
 \begin{aligned}
 J_f(p)&\lesssim\mu^2r_p^{3/2}\int_a^p r_u^2 e^{-\mu I(p,u)/2}\dd u
 +\mu\int_{r_a}^{r_p}z^{1/2}\dd z\\
 &\lesssim\mu r_p^{3/2}\big(1-e^{-\mu I(p,a)/2}\big)
 +\mu(r_p^{3/2}-r_a^{3/2})\lesssim\mu r_p^{3/2}.
 \end{aligned}
\]
\step{Absorption of the coupling terms.}
Set $r_m=\min\{r_a,r_{b_*}\}\ge M_c\sqrt K$. By~\eqref{fj},
\[
 \begin{aligned}
 \int_a^{b_*}|f(u)|\dd u
 &\lesssim\int_{r_m}^N(\mu Kr^{-5/2}+K^2r^{-11/2})\dd r\\
 &\lesssim\mu Kr_m^{-3/2}+K^2r_m^{-9/2}\lesssim K^{-1/4},\\
 \int_a^{b_*}|f(u)|J_f(u)\dd u
 &\lesssim\int_{r_m}^N(\mu Kr^{-5/2}+K^2r^{-11/2})(\mu r^{3/2}+\sqrt{\mu K})\dd r\\
 &\lesssim\mu^2K\log(N/r_m)+\mu^{3/2}K^{3/2}r_m^{-3/2}
 +\mu K^2r_m^{-3}+\sqrt\mu K^{5/2}r_m^{-9/2}\\
 &\lesssim\mu^2(1+|\log\mu|)+\mu^{3/2}K^{3/4}
 +\mu K^{1/2}+\sqrt\mu K^{1/4}\lesssim\sqrt\mu .
 \end{aligned}
\]
Here we used $K\log(N/r_m)\le K\log N+\tfrac12K|\log K|\lesssim 1+|\log\mu|$.
\par Set $\mathfrak h_u=|x_u|+K^{-1/4}|\mathfrak z_u|$ and choose $C\sqrt{\mu_0}\le1/2$. Then~\eqref{Vol} gives
\[
 X\le C\mathfrak h_a+C\sqrt\mu X\le C\mathfrak h_a+\tfrac12X,\qquad X\le2C\mathfrak h_a .
\]
It follows that
\begin{equation}\label{outer}
 |x_p|\lesssim e^{-\mu I(p,a)/8}\mathfrak h_a,\qquad
 |\mathfrak z_p|\lesssim e^{-\mu I(p,a)/8}\big(|\mathfrak z_a|+J_f(p)\mathfrak h_a\big).
\end{equation}
\step{Step 3. Rescaling and matching in the core \(\boldsymbol{|h|\le M_c\sqrt K}\).}
Set
\[
 \kappa_1=\sqrt K,\quad e=\operatorname{sgn} k,\quad
 \theta=\kappa_1(u-\eta/k),\quad h=-e\kappa_1\theta,\quad
 \Phi=(b,\kappa_1 v_1,v_2)^{\mathsf T}.
\]
Equation~\eqref{ode} and the identity $\mathrm d\theta/\mathrm du=\kappa_1$ yield
\[
 \frac{\mathrm d\Phi}{\mathrm d\theta}=\mathsf C(\theta)\Phi,\quad
 \mathsf C(\theta)=\begin{pmatrix}
 0&-\ii e&\ii e\theta\\
 -\ii c^2e\kappa_1^2&-\kappa_1(\nu\kappa_1^2+\mu\theta^2)&-1+\ell\kappa_1^3\theta\\
 \ii c^2e\theta&\ell\kappa_1\theta&-\kappa_1(\mu\kappa_1^2+\nu\theta^2)
 \end{pmatrix}.
\]
On any subinterval $[a,p]$ in the core, the identity $r^2=\kappa_1^2(\kappa_1^2+\theta^2)$ gives
\[
 \begin{aligned}
 \mu I(p,a)&=\mu\kappa_1\int_{\theta(a)}^{\theta(p)}
 (\kappa_1^2+\theta^2)\dd\theta\le 2M_c(1+M_c^2)\mu\kappa_1,\\
 e^{\mu I(p,a)/8}|\Phi_p|
 &\le|\Phi_a|\exp\!\left(\tfrac{\mu}8 I(p,a)+
 \int_{\theta(a)}^{\theta(p)}\|\mathsf C(\theta)\|\dd\theta\right)\lesssim|\Phi_a|.
 \end{aligned}
\]
At $h=\pm M_c\kappa_1$, set $L_c=(M_c^2+\kappa_1^2)^{1/2}$. Then $r=\kappa_1L_c$ and
\[
 \begin{aligned}
 \begin{pmatrix}b\\\delta/\kappa_1\\\zeta\end{pmatrix}
 &=\begin{pmatrix}
 1&0&0\\0&\ii e&\pm\ii M_c\\1&\mp\ii M_c&\ii e\kappa_1^2
 \end{pmatrix}\Phi\\
 &\eqdef T_1\Phi,\qquad \det T_1=-L_c^2,\\[2pt]
 \begin{pmatrix}K^{1/4}x_1\\K^{1/4}x_2\\\mathfrak z\end{pmatrix}
 &=\begin{pmatrix}
 cL_c^{-1/2}&0&-c\chi_v L_c^{-1/2}\\
 0&L_c^{-3/2}&0\\
 0&-b_v\kappa_1&1
 \end{pmatrix}
 \begin{pmatrix}b\\\delta/\kappa_1\\\zeta\end{pmatrix}\\
 &\eqdef T_2\bigl(b,\delta/\kappa_1,\zeta\bigr)^{\mathsf T},\qquad \det T_2=cL_c^{-2}.
 \end{aligned}
\]
Since $\|T_i^{\pm1}\|\lesssim1$ for $i=1,2$,
\[
 |\Phi_u|\asymp K^{1/4}|x_u|+|\mathfrak z_u|=K^{1/4}\mathfrak h_u
 \qquad (|h_u|=M_c\sqrt K).
\]
If $\{u\in[s_N,t]:|h_u|\le M_c\sqrt K\}=[p_-,p_+]\ne\varnothing$, then~\eqref{outer} and the preceding equivalence give
\[
 \begin{aligned}
 p_->s_N\quad&\Longrightarrow\quad
 J_f(p_-)\lesssim\mu K^{3/4}+\sqrt{\mu K}\lesssim K^{1/4},\\
 &\hphantom{\Longrightarrow\quad}
 |\Phi_{p_-}|\lesssim e^{-\mu I(p_-,s_N)/8}
 \big[(K^{1/4}+J_f(p_-))\mathfrak h_{s_N}+|\mathfrak z_{s_N}|\big]\\
 &\hphantom{\Longrightarrow\quad|\Phi_{p_-}|}\lesssim K^{1/4}e^{-\mu I(p_-,s_N)/8}\mathfrak h_{s_N},\\
 p_+<t\quad&\Longrightarrow\quad
 \mathfrak h_{p_+}\lesssim K^{-1/4}|\Phi_{p_+}|
 \lesssim K^{-1/4}e^{-\mu I(p_+,p_-)/8}|\Phi_{p_-}|.
 \end{aligned}
\]
\step{Recovery of the original variables.}
In the outer region, $|\delta|\le r|v|$, $|\zeta|\le|b|+r|v|$, and $r\ge M_c\sqrt K$. Thus
\[
 \mathfrak h_a\lesssim(r_a^{-1/2}+K^{-1/4})\la r_a\ra|U_a|
 \lesssim K^{-1/4}\la r_a\ra|U_a|,\qquad
 K^{-1/4}|\Phi_a|\le K^{-1/4}|U_a|\quad\text{(core)}.
\]
If $|h_t|>M_c\sqrt K$, let $[a,t]$ be the last segment in the outer region, with $a=s_N$ or $p_+$. Using
\[
 v=\frac{\delta q+(\zeta-b)q^\perp}{\ii r^2},\qquad
 \zeta=\mathfrak z+b_vr^{3/2}x_2,\qquad b=c^{-1}r^{1/2}x_1+\chi_v\zeta
\]
together with $K^{1/4}+J_f(t)\lesssim\sqrt{r_t}$, $r_t\le R_0$, and~\eqref{outer}, we obtain
\[
 |U_t|\lesssim r_t^{-1/2}|x_t|+r_t^{-1}|\mathfrak z_t|
 \lesssim r_t^{-1/2}e^{-\mu I(t,a)/8}\mathfrak h_a,\qquad \rho_t^\sharp=r_t .
\]
If $|h_t|\le M_c\sqrt K$, then $p_+=t$, $\rho_t^\sharp\asymp\sqrt K$, and
\[
 |U_t|\le K^{-1/2}|\Phi_t|\asymp(\rho_t^\sharp)^{-1/2}K^{-1/4}|\Phi_t|.
\]
Lemma~\ref{pathbounds} gives $J(t,s)=\mu I(t,s_N)+J(s_N,s)$. Combining this identity
with~\eqref{evolution} and $r_{s_N}\le r_s$, we find
\[
 \begin{aligned}
 |\wh G(t,s)U_s|&\lesssim (\rho_t^\sharp)^{-1/2}K^{-1/4}
 e^{-\mu I(t,s_N)/8}\la r_{s_N}\ra|\wh G(s_N,s)U_s|\\
 &\lesssim K^{-1/4}(\rho_t^\sharp)^{-1/2}\la r_s\ra e^{-dJ(t,s)}|U_s| .
 \end{aligned}
\]
Taking the supremum over $|U_s|=1$ proves~\eqref{lowest}. On the null set $\{k=0\}$, the Green's function
$\wh G$ remains defined by~\eqref{ode}.\qedhere
\end{proof}

\step{Estimate after exit from the low-frequency disk.}
Suppose that $r_*\le R_0<r_t$ and define the exit time $b_o=\max\{u\in[s,t]:r_u\le R_0\}$. Then
$r_{b_o}=R_0$, and $r_u$ increases thereafter. Apply Lemma~\ref{low} on $[s,b_o]$ and
Lemmas~\ref{pathbounds} and~\ref{outside} on $[b_o,t]$. The composition law~\eqref{evolution} gives
\begin{equation}\label{exit}
 \|\wh G(t,s)\|=\|\wh G(t,b_o)\wh G(b_o,s)\|
 \le CK^{-1/4}\la r_s\ra\left(\frac{r_t}{R_0}\right)^{1/2} e^{-dJ(t,s)} .
\end{equation}

\subsection{Sharper Green's function bounds via cancellation in the nonlinear source}
Lemmas~\ref{outside} and~\ref{low} give pointwise Green's function bounds in the various frequency
regions. Applying them directly to the nonlinear terms in Duhamel's formula~\eqref{ZDfreq} can incur a
large loss of frequency weights. To obtain a sharper bound for a particular class of sources, we exploit
the cancellation between the term $-\dv g$ in the continuity equation and the contribution of $g^\perp$
in the velocity equation.

For a state $(b,v)$, write $\zeta_s(b,v)=b+\ii q_s^\perp\cdot v$. By~\eqref{paired},
$q_s^\perp\cdot q_s=0$, and $q_s^\perp\cdot\wt g^\perp=q_s\cdot\wt g$,
\begin{equation}\label{mxzero}
 \boxed{\zeta_s(P_s)=-\ii q_s\cdot\wt g+\ii q_s^\perp\cdot\wt g^\perp=0.}
\end{equation}
The factor $r_s/r_*$ in~\eqref{osc} can be large on the incoming segment. We use~\eqref{mxzero} to
improve the bound for $\wh G(t,s)P_s$.
\begin{lem}\label{mxacoustic}
Suppose that $R_0\le r_*\le D\le N$. If $\zeta_s(U_s)=0$, then
\[
 |\wh G(t,s)U_s|\le C\sqrt{r_t/r_s}\,e^{-d\mu I}|U_s|.
\]
\end{lem}
\begin{proof}
The identity $\zeta_s(U_s)=b_s+\ii r_sw_s=0$ gives $w_s=\ii b_s/r_s$. Introduce the auxiliary solution
\[
 \begin{cases}
 (b^0)'=-\ii r l^0,\\
 (l^0)'=-\ii c^2rb^0+(\sigma-\nu r^2)l^0-d_1w^0,
 \end{cases}
 \quad w^0=\dfrac{\ii b^0}{r}+\dfrac{\mu}{c^2}l^0,\quad
 (b^0_s,l^0_s)=(b_s,l_s).
\]
With $a_\pm,\lambda_\pm,u$ as in Lemma~\ref{outside}, set
\[
 S=\begin{pmatrix}1&1\\a_+&a_-\end{pmatrix},\qquad
 X=S^{-1}\binom{cb^0}{l^0},\quad
 \Lambda=\diag(\lambda_+,\lambda_-),\quad B_2=\begin{pmatrix}0&-u\\-u&0\end{pmatrix}.
\]
Since $\mu r\le1$ and $\|S^{\pm1}\|\lesssim1$,
\[
 X'=(\Lambda+uI_2+B_2+P)X,\quad
 P=-d_1S^{-1}\begin{pmatrix}0&0\\\ii/(cr)&\mu/c^2\end{pmatrix}S,\quad
 \|P\|\lesssim d_1/r .
\]
Set $X=(I_2+Q)Y$. By Steps~2 and~3 of the proof of Lemma~\ref{outside},
\[
 \begin{aligned}
 Q&=\frac{u}{2\ii cr\omega_z}\begin{pmatrix}0&1\\-1&0\end{pmatrix},
 &[\Lambda,Q]+B_2&=0,\quad \|Q\|\lesssim|\sigma|/r,\quad \|Q\|\le\tfrac12,\\
 Y'&=(\Lambda+uI_2+\mathcal R)Y,
 &\mathcal R&=(I_2+Q)^{-1}\big[B_2Q+P(I_2+Q)-Q'\big].
 \end{aligned}
\]
\[
 \|Q'\|+\|\mathcal R\|\lesssim\frac{d_1+|\sigma|}{r},\qquad
 \int_s^t\|\mathcal R(a)\|\dd a\lesssim\int_s^t\frac{d_1(a)+|\sigma(a)|}{r_a}\dd a\lesssim R_0^{-1}.
\]
For $s\le v\le t$, write $\omega(v)=\omega_{z(v)}$. Since $\operatorname{Re}\lambda_\pm=-\nu r^2/2$,
\[
 \begin{aligned}
 \tfrac12(|Y|^2)'&\le\big(-\tfrac12\nu r^2+u+\|\mathcal R\|\big)|Y|^2,\qquad
 \int_s^v u(a)\dd a=\tfrac12\log\frac{r_v\omega(s)}{r_s\omega(v)},\\
 |Y(v)|&\le |Y(s)|\sqrt{\frac{r_v\omega(s)}{r_s\omega(v)}}
 \exp\!\left(-\tfrac{\nu}{2}I(v,s)+\int_s^v\|\mathcal R(a)\|\dd a\right).
 \end{aligned}
\]
Using $\sqrt3/2\le\omega\le1$, $\nu\ge\mu$, and $|Y(s)|\lesssim|U_s|$, we obtain
\begin{equation}\label{mxaux}
 |b^0_v|+|l^0_v|+|w^0_v|\lesssim |Y(v)|
 \lesssim \sqrt{r_v/r_s}\,e^{-\mu I(v,s)/2}|U_s|.
\end{equation}
Define the residual $R=(w^0)'+(\sigma+\mu r^2)w^0-l^0$. Since $r'=\sigma r$ and $\nu N^2\le\beta C_*^2$,
\[
 \begin{aligned}
 R&=\ii\mu rb^0+\frac{\mu}{c^2}\big[(l^0)'+(\sigma+\mu r^2)l^0\big]
 =\frac{\mu}{c^2}\big[(2\sigma-(\nu-\mu)r^2)l^0-d_1w^0\big],\\
 |R(v)|&\lesssim\mu\sqrt{r_v/r_s}\,e^{-\mu I(v,s)/2}|U_s|,\qquad
 |w_s-w_s^0|=\mu |l_s|/c^2 .
 \end{aligned}
\]
Set $W^{\rm a}=(cb^0,l^0,w^0)^{\mathsf T}$ and $E=W-W^{\rm a}$. The equation
$E'=(\mathsf M+\mathcal E)E-(0,0,R)^{\mathsf T}$ and estimate~\eqref{osc} yield
\[
 \begin{aligned}
 |E(t)|
 &\lesssim \mu\|\wh G(t,s)\|\,|U_s|+\int_s^t\|\wh G(t,v)\|\,|R(v)|\dd v\\
 &\lesssim\sqrt{\frac{r_t}{r_s}}e^{-\mu I(t,s)/2}|U_s|
 \left[\mu\Big(\frac{r_s}{r_*}\Big)^{3/2}+
 \mu\int_s^t\Big(\frac{r_v}{r_*}\Big)^{3/2}\dd v\right].
 \end{aligned}
\]
By Lemma~\ref{pathbounds}, $1\le r_*\le r_v\le D\le N$. Hence
\[
 \mu\Big(\frac{r_s}{r_*}\Big)^{3/2}\le\mu N^{3/2}=C_*^{3/2}\mu^{1/4},\qquad
 \mu\int_s^t\Big(\frac{r_v}{r_*}\Big)^{3/2}\dd v
 \le\mu\int_s^t r_v^2\dd v=\mu I(t,s).
\]
Combining this with~\eqref{mxaux}, we obtain
\[
 \begin{aligned}
 |\wh G(t,s)U_s|&\lesssim|W^{\rm a}(t)|+|E(t)|\\
 &\lesssim\sqrt{r_t/r_s}\,(1+\mu I)e^{-\mu I/2}|U_s|
 \lesssim\sqrt{r_t/r_s}\,e^{-\mu I/4}|U_s| .
 \end{aligned}\qedhere
\]
\end{proof}
Suppose that $R_0\le r_*\le D\le N$. Since $r_s\ge r_*\ge R_0\ge1$, equations~\eqref{paired}
and~\eqref{mxzero} and Lemma~\ref{mxacoustic} yield
\begin{align}
 |P_s|&\le(1+r_s)|\wt g(s)|+r_s|\wt H(s)|
 \le 2r_s\big(|\wt g(s)|+|\wt H(s)|\big),\notag\\
 |\wh G(t,s)P_s|
 &\lesssim\sqrt{\frac{r_t}{r_s}}\,e^{-d\mu I(t,s)}|P_s|
 \lesssim\sqrt{r_s r_t}\,e^{-d\mu I(t,s)}
       \big(|\wt g(s)|+|\wt H(s)|\big).\label{pairgain}
\end{align}
\subsection{Estimates for paths with a high-frequency endpoint}
Fix $\Lambda\ge1$, set $R=\Lambda/\nu$, and choose $\mu_0$ sufficiently small that $N<R$.
We now combine Lemmas~\ref{outside} and~\ref{low} to estimate paths with a high-frequency endpoint and
derive the time integral bound needed in Proposition~\ref{nearprop} and Appendix~\ref{mixhigh}.
\begin{lem}\label{bandlemma}
Let $0\le s\le t$ and $\tau=t-s$. If $D=\max\{r_s,r_t\}>N$, then
$\|\wh G(t,s)\|\lesssim e^{-d\tau}$. If $N<r_t\le2R$, we also have
\begin{equation}\label{mxband}
 \|\wh G(t,s)\|\lesssim_\Lambda e^{-d_\Lambda\mu\tau r_t^2}.
\end{equation}
For every fixed $d'>0$, the corresponding time integral satisfies
\begin{equation}\label{mxlogmass}
 \int_0^\infty\sup_{N<r\le2R}r^2e^{-d'\mu\tau r^2}\dd\tau
 \lesssim_{\Lambda,d'}\mu^{-1}\mathcal L,\qquad \mathcal L=1+|\log\mu| .
\end{equation}
\end{lem}
\begin{proof}
By Lemma~\ref{pathbounds}, $J=J(t,s)\ge C_*^2\tau/4$. If $r_*<R_0$, then $0<K\le r_*<R_0$ and
\[
 K\tau\ge D-r_*>N-R_0\ge7R_0,\qquad
 K^{-1}\le\frac{\tau}{7R_0},\qquad D\le(1+\tau)r_*<R_0(1+\tau).
\]
Combining~\eqref{cross} of Lemma~\ref{outside} with~\eqref{lowest}, \eqref{exit}, and
$\rho_t^\sharp\ge\sqrt K$, we obtain, for a common decay constant $d_0>0$,
\[
 e^{d_0J}\|\wh G(t,s)\|\lesssim
 \begin{cases}
 (1+\tau)^{3/2},&r_*\ge R_0,\\
 K^{-1/4}(\rho_t^\sharp)^{-1/2}\la r_s\ra\lesssim (1+\tau)^{3/2},& r_t\le R_0,\ r_*<R_0,\\
 K^{-1/4}\la r_s\ra (r_t/R_0)^{1/2}\lesssim(1+\tau)^{7/4},&r_*<R_0<r_t .
 \end{cases}
\]
Consequently,
\[
 \|\wh G(t,s)\|\lesssim
 (1+\tau)^{7/4}e^{-d_0J}
 \lesssim e^{-d_0J/2}\le e^{-d_0C_*^2\tau/8}.
\]
If $N<r_t\le 2R$, then Lemma~\ref{pathbounds}, $\mu\le\nu$, and $D\ge r_t$ yield
\[
 \begin{aligned}
 \mu r_t^2&\le4\Lambda^2\mu/\nu^2\le4\Lambda^2/\nu,\qquad
 J\ge\frac{\mu\tau r_t^2}{4}\min\{1,c^2/(4\Lambda^2)\},\\
 \|\wh G(t,s)\|&\lesssim e^{-d_0J/2}\le e^{-d_\Lambda\mu\tau r_t^2},\qquad
 d_\Lambda=\frac{d_0}{8}\min\{1,c^2/(4\Lambda^2)\}.
 \end{aligned}
\]
Finally, for $N<r\le2R$ we have $C_*^2<\mu r^2\le4\Lambda^2/\mu$. Using $xe^{-x}\le1$ for $x\ge0$, we obtain
\[
 \begin{aligned}
 \int_0^\infty\sup_{N<r\le2R} r^2 e^{-d'\mu\tau r^2}\dd\tau
 &\lesssim_{\Lambda,d'} \int_0^\mu\frac{\dd\tau}{\mu^2}
 +\int_\mu^1\frac{\dd\tau}{\mu\tau}
 +\int_1^\infty\frac{e^{-d'C_*^2\tau/2}}{\mu}\dd\tau\\
 &\lesssim_{\Lambda,d'}\mu^{-1}\mathcal L .
 \end{aligned}\qedhere
\]
\end{proof}

\section{Estimates for the action of the Green's function}\label{action}
We convert the pointwise frequency bounds for the Green's function into mixed-norm estimates for the
contributions of the initial data and the nonlinear sources.

\subsection{The linear solution}
Recall that $\e=\|Z_0\|_{H^4(\R^2)}+\|Z_0\|_{L^1(\R^2)}$. We first estimate the linear terms in Duhamel's
formulas~\eqref{ZDfreq} and~\eqref{duh},
\[
 \wt U_L(t,\xi)=\wh{U_L^\sharp}(t,\xi)=\wh G(t,0;\xi)\wh U_0(\xi),
 \qquad (U_L,U_0)\in\{(Z_L,Z_0),(V_L,V_0)\},
\]
where $U_0=U_L(0)$ denotes the corresponding initial state, with $Z_0=(a_0,\psi_0)$ and $V_0=(a_0,(1+a_0)\psi_0)$.
\par By~\eqref{normA}, \eqref{normS}, and the identity $\wt U_L(t,k,\eta)=\wh U_L(t,k,\eta-kt)$,
\[
 \|U_L(t)\|_{\mathcal X}=\|\wh U_L(t)\|_{\mathcal X}
 =\|\wt U_L(t)\|_{\mathcal X},\qquad \mathcal X\in\{\AN,\SN\}.
\]
\begin{prop}[Linear estimates]\label{mxlinear}
Let $0<\mu\le\mu_0$ and $\e\le1$, and let $B(t)$ be defined by~\eqref{mxB}. Then for every $T\ge0$,
\begin{equation}\label{linest}
 \sup_{0\le t\le T}\left\{
 \frac{\|U_L(t)\|_{\AN}}{B(t)}
 +\mu\|\Delta U_L(t)\|_{\AN}
 \right\}\le C\e ,
\end{equation}
where the constant $C>0$ is independent of $\mu$ and $T$.
\end{prop}
\begin{proof}
Set $f=|\wh U_0|$. The identity $V_0-Z_0=(0,a_0\psi_0)$ and estimates~\eqref{embed} and~\eqref{mxtame} give
\[
 \begin{aligned}
 \|f\|_\infty+\|\la\xi\ra^4 f\|_2
 &\lesssim \|U_0\|_1+\|U_0\|_{H^4}\\
 &\lesssim \e+\|a_0\|_2\|\psi_0\|_2+\|a_0\|_{H^4}\|\psi_0\|_{H^4}
 \lesssim \e+\e^2\lesssim\e .
 \end{aligned}
\]
Choose $0<2\delta<\min\{d,1/2\}$, where $d$ is a common decay constant in~\eqref{cross}, \eqref{lowest},
and~\eqref{exit}. Write
\[
 J=J(t,0),\qquad \mathcal U=e^{\delta J}|\wt U_L|,\qquad D=\max\{r_0,r_t\}.
\]
Lemma~\ref{pathbounds} with $s=0$ gives
\[
 D>N\ \Longrightarrow\ J\ge C_*^2t/4,\qquad
 D\le N\ \Longrightarrow\ J=\mu I(t,0)\ge\mu tD^2/4 .
\]
\step{Pointwise estimates outside the disk.}
In what follows, take $K>0$. When $r_t>R_0$,
\[
 \begin{cases}
 r_0/r_*\le\la r_0\ra,\quad r_t/r_*\le\min\{1+t,r_t\}, &r_*\ge R_0,\\
 0<K<R_0,\quad r_t\le R_0+K(t-b_o)\le R_0(1+t), &r_*<R_0.
 \end{cases}
\]
Estimates~\eqref{osc} and~\eqref{cross} of Lemma~\ref{outside} and the exit estimate~\eqref{exit} give
\[
 \frac{e^{\delta J}\|\wh G(t,0)\|}{\la r_0\ra(1+\ind_{\{0<K<R_0\}}K^{-1/4})}
 \lesssim
 \begin{cases}
 (1+t)^{3/2}e^{-dt},&D>N,\\
 \min\{\sqrt{1+t},\sqrt{r_t}\}\,e^{-d\mu t r_t^2},&D\le N .
 \end{cases}
\]
Since $\sup_{y>0}y^{1/4}e^{-dy/2}<\infty$, it follows from~\eqref{mxseg} that, for $t>0$,
\[
 (1+t)^{3/2}e^{-dt}+e^{-d\mu t/2}\min\{\sqrt{1+t},(\mu t)^{-1/4}\}\lesssim B(t).
\]
Combining this with $\wh G(0,0)=I_3$ and $B(0)=1$, we obtain
\begin{equation}\label{mxouterlin}
 \ind_{\{r_t>R_0\}}\mathcal U
 \lesssim B(t)\la\xi\ra f\big(1+\ind_{\{0<K<1\}}K^{-1/4}\big).
\end{equation}
\step{The three norms outside the disk.}
By~\eqref{embed}, $\|\la\xi\ra f\|_{\AN}\lesssim\|\la\xi\ra^3 f\|_2\lesssim\e$. Set
\[
 \Phi=\ind_{\{0<K<1\}}K^{-1/4}\la\xi\ra f,\qquad
 M(k)=\int_\R\la\xi\ra^8f^2\dd\eta,\qquad L=K^{-1/9}\quad(0<K<1).
\]
Using $\int_{|\eta|>L}\la\xi\ra^{-6}\dd\eta\lesssim L^{-5}$ and the Cauchy--Schwarz inequality, we obtain
\[
 \begin{aligned}
 K^{1/2}\int_\R \Phi^2\dd\eta
 &\le \|f\|_\infty^2\int_{|\eta|\le L}\la\xi\ra^2\dd\eta
 +\int_{|\eta|>L}\la\xi\ra^{-6}\la\xi\ra^8f^2\dd\eta\\
 &\lesssim \e^2 L^3+L^{-6}M(k),\\
 K^{1/2}\left(\int_\R \Phi\dd\eta\right)^2
 &\lesssim\|f\|_\infty^2\left(\int_{|\eta|\le L}\la\xi\ra\dd\eta\right)^2+
 M(k)\int_{|\eta|>L}\la\xi\ra^{-6}\dd\eta\\
 &\lesssim\e^2 L^4+L^{-5}M(k).
 \end{aligned}
\]
Since $\|\Phi\|_1\le\sqrt2\|\Phi\|_{L_k^2L_\eta^1}$, $K^{-1/2}L^4=K^{-17/18}$, and
$K^{-1/2}L^{-5}=K^{1/18}$, we deduce from~\eqref{mxouterlin} that
\[
 \begin{aligned}
 \|\Phi\|_{\AN}^2&\lesssim\e^2\int_0^1 K^{-17/18}\dd K+
 \int_{0<K<1}K^{1/18} M(k)\dd k\lesssim\e^2,\\
 \|\ind_{\{r_t>R_0\}}\mathcal U\|_{\AN}&\lesssim B(t)(\|\la\xi\ra f\|_{\AN}+\|\Phi\|_{\AN})\lesssim\e B(t).
 \end{aligned}
\]
\step{Uniform estimate inside the disk.}
Set $h=\eta-kt$ and $\mathcal U_{\le}=\ind_{\{r_t\le R_0\}}\mathcal U$. Since $r_t^2=k^2+h^2$,
\[
 \|\mathcal U_{\le}\|_1\le\sqrt\pi R_0\|\mathcal U_{\le}\|_2,\qquad
 \|\mathcal U_{\le}\|_{L_k^2L_\eta^1}\le\sqrt{2R_0}\|\mathcal U_{\le}\|_2 .
\]
By~\eqref{lowest}, $\rho_t^\sharp\ge\max\{\sqrt K,|h|\}$, and $\|f\|_\infty\lesssim\e$,
\[
 e^{2\delta J}\mathcal U_{\le}^2\lesssim
 \frac{\la\xi\ra^2 f^2}{\sqrt K\,\rho_t^\sharp}\ind_{\{r_t\le R_0\}}
 \lesssim\begin{cases}
 \la\xi\ra^2 f^2,&K\ge1,\\
 \e^2K^{-5/6}(K+h^2)^{-1/2},&0<K<1,\ \la\eta\ra\le K^{-1/6},\\
 K^{-1}\la\eta\ra^2 f^2\le\la\eta\ra^8 f^2,&0<K<1,\ \la\eta\ra>K^{-1/6}.
 \end{cases}
\]
Using $\int_{-R_0}^{R_0}(K+h^2)^{-1/2}\dd h=2\operatorname{arsinh}(R_0/\sqrt K)$ and $\dd\eta=\dd h$, we obtain
\[
 \begin{aligned}
 \|e^{\delta J}\mathcal U_{\le}\|_2^2
 &\lesssim\|\la\xi\ra^4 f\|_2^2+\e^2\int_0^1 K^{-5/6}\int_{-R_0}^{R_0}
 \frac{\dd h\dd K}{\sqrt{K+h^2}}\\
 &\lesssim\e^2\left[1+\int_0^1 K^{-5/6}(1+|\log K|)\dd K\right]\lesssim\e^2 .
 \end{aligned}
\]
Thus $\|\mathcal U_{\le}\|_{\AN}\lesssim\e$ and $\|\ind_{\{r_0>N\}}\mathcal U_{\le}\|_{\AN}\lesssim\e e^{-dt}$.
\step{Large-time decay inside the disk.}
Suppose that $t\ge\Tv$ and $r_0\le N$. Set
\[
 A=(\mu t^3)^{-1/2},\quad D_1=(\mu t)^{-1/2},\quad K=Au,\quad h=D_1v,\quad
 \lambda=A/D_1^2=\sqrt{\mu/t}\le1 .
\]
On $r_t\le R_0$, Lemma~\ref{pathbounds} and~\eqref{mxI} give
\[
 J=\mu I(t,0)\gtrsim u^2+v^2,\quad r_0\le K+|h|+Kt\le 2D_1(u+|v|),\quad
 \frac{\dd K\dd h}{\sqrt{K(K+h^2)}}=\frac{A^{1/2}\dd u\dd v}{\sqrt{u(v^2+\lambda u)}} .
\]
Since $\int_0^1(v^2+\lambda u)^{-1/2}\dd v
 =\operatorname{arsinh}((\lambda u)^{-1/2})\lesssim1+|\log\lambda|+|\log u|$, we have, for every integer $m\ge0$,
\begin{equation}\label{mxgauss}
 \begin{aligned}
 &\int_0^\infty\!\int_\R
 \frac{u^{-1/2}(1+u+|v|)^m e^{-d(u^2+v^2)}}{\sqrt{v^2+\lambda u}}\dd v\dd u\\
 &\qquad\lesssim_m\int_0^\infty\! u^{-1/2}e^{-du^2/2}(1+|\log\lambda|+|\log u|)\dd u
 \lesssim_m1+|\log\lambda| .
 \end{aligned}
\end{equation}
By~\eqref{lowest}, \eqref{mxgauss}, and $\rho_t^\sharp\gtrsim\sqrt{K+h^2}$,
\[
 \begin{aligned}
 \|\ind_{\{r_0\le N\}}\mathcal U_{\le}\|_2^2
 &\lesssim\e^2 A^{1/2}\int_0^\infty\!\int_\R
 \frac{u^{-1/2}(1+u+|v|)^2e^{-d(u^2+v^2)}}{\sqrt{v^2+\lambda u}}\dd v\dd u\\
 &\lesssim\e^2 A^{1/2}(1+|\log\lambda|).
 \end{aligned}
\]
Set $x=\mu t\ge1$. Since $A=\mu x^{-3/2}$ and $\lambda=\mu x^{-1/2}$,
\[
 \frac{A^{1/4}\sqrt{1+|\log\lambda|}}{(\mu t)^{-1/3}}
 =\mu^{1/4}x^{-1/24}\sqrt{1+|\log\mu|+\tfrac12\log x}\lesssim1 .
\]
Combining this with~\eqref{mxseg}, we obtain
\[
 \|\mathcal U_{\le}\|_{\AN}\lesssim\e
 \begin{cases}
 1,&0\le t\le\Tv,\\
 e^{-dt}+(\mu t)^{-1/3},&t>\Tv,
 \end{cases}
 \quad
 \|\wt U_L\|_{\AN}\le\|\mathcal U\|_{\AN}\lesssim\e B(t).
\]
\step{Second derivatives.}
If $r_t\le N$, then Lemma~\ref{pathbounds} and $\mu r_t^2\le C_*^2$ yield
\[
 (1+t)\mu r_t^2 e^{-\delta J}\le
 \begin{cases}
 (C_*^2+4J)e^{-\delta J},& r_0\le N,\\
 C_*^2(1+t)e^{-\delta C_*^2t/4},&r_0>N
 \end{cases}
 \ \lesssim 1 ,
\]
\[
 \|\ind_{\{r_t\le N\}}\mu r_t^2\wt U_L(t)\|_{\AN}
 \lesssim (1+t)^{-1}\|\mathcal U\|_{\AN}
 \lesssim \e(1+t)^{-1}B(t)\lesssim\e .
\]
If $r_t>N$, then $r_t\le D\le(1+t)r_0$. By Lemma~\ref{bandlemma} and~\eqref{embed},
\[
 \begin{aligned}
 \|\ind_{\{r_t>N\}}\mu r_t^2\wt U_L(t)\|_{\AN}
 &=\|\ind_{\{r_t>N\}}\mu r_t^2\wh G(t,0)\wh U_0\|_{\AN}\\
 &\lesssim\mu(1+t)^2e^{-dt}\|r_0^2\wh U_0\|_{\AN}\\
 &=\mu(1+t)^2e^{-dt}\|\Delta U_0\|_{\AN}\lesssim\|\Delta U_0\|_{H^2}\lesssim\|U_0\|_{H^4}\lesssim\e .
 \end{aligned}
\]
Hence $\mu\|\Delta U_L(t)\|_{\AN}=\|\mu r_t^2\wt U_L(t)\|_{\AN}\lesssim\e$. Together with
$\|U_L(t)\|_{\AN}\lesssim\e B(t)$, this proves~\eqref{linest}.
\end{proof}

\subsection{Short-time propagation of sources at low and intermediate frequencies (\texorpdfstring{$D\le N$}{D <= N})}\label{timeneardef}
Set $\sigma_t=\max\{0,t-\Tv\}$. In the Duhamel integral, $s\in[\sigma_t,t)$ corresponds to short-time
propagation. When $t\ge\Tv$, the interval $s\in[0,\sigma_t]$ corresponds to long-time propagation.
Following~\eqref{paired}, for vector fields $\mathbf f,\mathbf w$ and a scalar function $\phi$ we set
\[
 \mathcal P_s=\binom{-\ii q_s\cdot\wt{\mathbf f}(s)}
 {-\ii q_s\wt\phi(s)+(\wt{\mathbf f}(s))^\perp},\qquad
 \mathcal W_s=\binom{0}{\wt{\mathbf w}(s)} .
\]
We estimate the short-time propagation of the two sources $\mathcal P_s$ and $\mathcal W_s$ and bound the
integrals of their respective time kernels.
\begin{lem}\label{nearlemma}
Let $t>0$ and $s\in[\sigma_t,t)$. There exist nonnegative kernels $H_{\mathcal P},H_{\mathcal W}$
satisfying the hypotheses of Lemma~\ref{timeconv}. They are independent of $t,s,\mathbf f,\phi,\mathbf w$
and vanish on $(\Tv,\infty)$. If
$\|\mathbf f(s)\|_{\SN}+\|\phi(s)\|_{\SN}+\|\mathbf w(s)\|_{\SN}<\infty$, then
\begin{align}
 \|\ind_{\{D\le N\}}\wh G(t,s)\mathcal P_s\|_{\AN}
 &\lesssim H_{\mathcal P}(t-s)(\|\mathbf f(s)\|_{\SN}+\|\phi(s)\|_{\SN}),\label{Hpair}\\
 \|\ind_{\{D\le N\}}\wh G(t,s)\mathcal W_s\|_{\AN}
 &\lesssim H_{\mathcal W}(t-s)\|\mathbf w(s)\|_{\SN}.\label{Hrest}
\end{align}
The kernels satisfy
\begin{equation}\label{mxtwoH}
 \sup_{t>0}\left[B(t)\int_0^t H_{\mathcal P}(u)\dd u\right]
 +\int_0^\infty H_{\mathcal W}(u)\dd u\lesssim\mu^{-5/6}.
\end{equation}
Set $m(u)=\min\{1,u^{-1}\}$. Estimates~\eqref{Hpair} and~\eqref{Hrest} remain valid if we insert the
multiplier $\mu r_t^2$ inside the norms on the left and multiply the right-hand sides by $m(t-s)$.
Moreover,
\begin{equation}\label{Hvis}
 \int_0^\infty m(u)\big(H_{\mathcal P}(u)+H_{\mathcal W}(u)\big)\dd u\lesssim\mu^{-1/2}.
\end{equation}
\end{lem}
\begin{proof}
Set $\tau=t-s$, so that $0<\tau\le\min\{t,\Tv\}$. When $D\le N$ and $K>0$, Lemma~\ref{pathbounds} gives
$J=\mu I$ and $\mu r_t^2\le\min\{C_*^2,4\mu I/\tau\}$. Hence for every $d>0$,
\begin{equation}\label{mxextra}
 \mu r_t^2 e^{-d\mu I}
 \le\min\{C_*^2,8/(d\tau)\}\,e^{-d\mu I/2}
 \lesssim_d m(\tau)e^{-d\mu I/2}.
\end{equation}
The arguments below remain valid with $d$ replaced by $d/2$, which gives the estimates with the multiplier $\mu r_t^2$.
\step{Step 1. Propagation outside the disk and bounds at entry.}
For $\gamma\in\{\tfrac12,1\}$, definition~\eqref{normS} gives
\[
 (\mathcal Q_s,F_s):=
 \begin{cases}
 (\mathcal P_s,|\wt{\mathbf f}(s)|+|\wt\phi(s)|),&\gamma=\tfrac12,\\
 (\mathcal W_s,|\wt{\mathbf w}(s)|),&\gamma=1 ,
 \end{cases}
 \quad
 \|F_s\|_{\SN}\le
 \begin{cases}
 \|\mathbf f(s)\|_{\SN}+\|\phi(s)\|_{\SN},&\gamma=\tfrac12,\\
 \|\mathbf w(s)\|_{\SN},&\gamma=1 .
 \end{cases}
\]
Since $q_s^\perp\cdot q_s=0$ and $q_s^\perp\cdot(\wt{\mathbf f})^\perp=q_s\cdot\wt{\mathbf f}$,
\[
 \zeta_s(\mathcal P_s)=-\ii q_s\cdot\wt{\mathbf f}
 +\ii q_s^\perp\cdot(\wt{\mathbf f})^\perp=0,\qquad
 |\mathcal P_s|\le(1+r_s)(|\wt{\mathbf f}|+|\wt\phi|).
\]
When $r_*\ge R_0$, take $(g,H)=(\mathbf f,\phi)$ in~\eqref{pairgain}. Combining this with
Lemma~\ref{pathbounds} and~\eqref{osc} gives
\[
 |\wh G(t,s)\mathcal Q_s|\lesssim F_s e^{-d\mu I}
 \begin{cases}
 \sqrt{r_s r_t}\le D,&\gamma=\tfrac12,\\
 (D/r_*)^{3/2}\le\min\{1+\tau,D\}^{3/2},&\gamma=1 .
 \end{cases}
\]
Using $D^p e^{-d\mu I/2}\lesssim_p(\mu\tau)^{-p/2}$ for $p>0$ and applying~\eqref{mxvolume}, we obtain
\[
 \|\ind_{\{D\le N,\,r_*\ge R_0\}}\wh G(t,s)\mathcal Q_s\|_{\AN}
 \lesssim V_\mu(\tau)\|F_s\|_{\SN}
 \begin{cases}
 (\mu\tau)^{-1/2},&\gamma=\tfrac12,\\
 \min\{(1+\tau)^{3/2},(\mu\tau)^{-3/4}\},&\gamma=1 .
 \end{cases}
\]
When $r_*<R_0$, let $b_i=\min\{u\in[s,t]:r_u\le R_0\}$. By Lemma~\ref{pathbounds} and continuity of $r_u$,
\[
 K<R_0,\qquad D\le R_0+K\tau,\qquad
 \begin{cases}
 b_i=s,&r_s\le R_0,\\
 r_{b_i}=R_0=\min_{s\le u\le b_i}r_u,&r_s>R_0 .
 \end{cases}
\]
If $r_s\le R_0$, then $\wh G(b_i,s)=I_3$. If $r_s>R_0$, apply~\eqref{pairgain} and~\eqref{osc} on $[s,b_i]$. Thus
\[
 \begin{aligned}
 e^{d\mu I(b_i,s)}|\wh G(b_i,s)\mathcal Q_s|
 &\lesssim F_s
 \begin{cases}
 1,&r_s\le R_0,\\
 \sqrt{R_0r_s},&r_s>R_0,\ \gamma=\tfrac12,\\
 r_s/R_0,&r_s>R_0,\ \gamma=1
 \end{cases}\\
 &\lesssim(1+K\tau)^\gamma F_s .
 \end{aligned}
\]
\step{Step 2. Output inside the disk \(\boldsymbol{r_t\le R_0}\).}
Let $h=h_t$ and write
\[
 Y=\ind_{\{D\le N,\,r_*<R_0,\,r_t\le R_0\}}\wh G(t,s)\mathcal Q_s.
\]
By~\eqref{evolution}, \eqref{lowest}, and $\rho_t^\sharp\gtrsim\sqrt{K+h^2}$,
\[
 |Y|\lesssim\ind_{\{r_t\le R_0\}}
 \frac{(1+K\tau)^\gamma}{K^{1/4}(K+h^2)^{1/4}}
 e^{-d\mu I}F_s,\qquad
 \|Y\|_{\AN}\le(1+\sqrt\pi R_0+\sqrt{2R_0})\|Y\|_2 .
\]
Using~\eqref{mxI}, $\dd h=\dd\eta$, and
$\int_{-R_0}^{R_0}(K+h^2)^{-1/2}\dd h=2\operatorname{arsinh}(R_0/\sqrt K)$, we obtain
\[
 \begin{aligned}
 \|Y\|_{\AN}^2
 &\lesssim\|F_s\|_\infty^2\int_0^{R_0}\!\!\int_{-R_0}^{R_0}
 \frac{(1+K\tau)^{2\gamma} e^{-d\mu K^2\tau^3}}{\sqrt K\sqrt{K+h^2}}\dd h\dd K\\
 &\lesssim\|F_s\|_\infty^2\int_0^{R_0} K^{-1/2}(1+K\tau)^{2\gamma}
 (1+|\log K|)e^{-d\mu K^2\tau^3}\dd K .
 \end{aligned}
\]
When $\tau\le\Te$,
\[
 \|Y\|_{\AN}\lesssim(1+\tau)^\gamma\|F_s\|_\infty
 \left(\int_0^{R_0}K^{-1/2}(1+|\log K|)\dd K\right)^{1/2}
 \lesssim (1+\tau)^\gamma\|F_s\|_{\SN}.
\]
When $\Te<\tau\le\Tv$, put $A=(\mu\tau^3)^{-1/2}$ and $K=Au$. Then
\[
 A\le1,\quad A\tau=(\mu\tau)^{-1/2}\ge1,\quad
 1+K\tau\le A\tau(1+u),\quad
 L_\tau=\sqrt{1+|\log A|}=\sqrt{1+\tfrac32\log(\tau/\Te)} .
\]
\[
 \begin{aligned}
 \|Y\|_{\AN}^2&\lesssim
 \|F_s\|_\infty^2 A^{1/2}(A\tau)^{2\gamma}
 \int_0^\infty u^{-1/2}(1+u)^{2\gamma}
 (1+|\log A|+|\log u|)e^{-du^2}\dd u\\
 &\lesssim \|F_s\|_{\SN}^2 A^{1/2}(A\tau)^{2\gamma}L_\tau^2,\\
 \|Y\|_{\AN}&\lesssim L_\tau\|F_s\|_{\SN}
 \begin{cases}
 \mu^{-3/8}\tau^{-5/8},&\gamma=\tfrac12,\\
 \mu^{-5/8}\tau^{-7/8},&\gamma=1 .
 \end{cases}
 \end{aligned}
\]
\step{Step 3. Exit from the disk \(\boldsymbol{r_*<R_0<r_t}\).}
Set $Y_o=\ind_{\{D\le N,\,r_*<R_0<r_t\}}\wh G(t,s)\mathcal Q_s$.
By Step~1 and~\eqref{exit},
\begin{equation}\label{mxexnew}
 \begin{aligned}
 |Y_o|&\le\ind_{\{D\le N,\,r_*<R_0<r_t\}}
 \|\wh G(t,b_i)\|\,|\wh G(b_i,s)\mathcal Q_s|\\
 &\lesssim K^{-1/4}(r_t/R_0)^{1/2}(1+K\tau)^\gamma e^{-d\mu I}F_s\\
 &\lesssim K^{-1/4}(1+K\tau)^{\gamma+1/2}e^{-d\mu I}F_s .
 \end{aligned}
\end{equation}
If $K\le(1+\tau)^{-1}$, then $r_t\le R_0+K\tau\le R_0+1$. As in Step~2,
\[
 \begin{aligned}
 \|\ind_{\{K\le(1+\tau)^{-1}\}}Y_o\|_{\AN}
 &\lesssim \|F_s\|_\infty
 \left(\int_0^{(1+\tau)^{-1}}\!\!\int_{|h|\le R_0+1}K^{-1/2}\dd h\dd K\right)^{1/2}\\
 &\lesssim(1+\tau)^{-1/4}\|F_s\|_{\SN}.
 \end{aligned}
\]
If $K>(1+\tau)^{-1}$, then $1+K\tau\le2K(1+\tau)$. Since $K<R_0$, we obtain from~\eqref{mxI} that
\[
 K^{\gamma+1/4} e^{-d\mu I/2}
 \lesssim\min\{1,(\mu\tau^3)^{-(\gamma+1/4)/2}\}.
\]
By~\eqref{mxvolume},
\begin{equation}\label{mxexitpair}
 \begin{aligned}
 \|\ind_{\{K>(1+\tau)^{-1}\}}Y_o\|_{\AN}
 &\lesssim (1+\tau)^{\gamma+1/2}
 \min\{1,(\mu\tau^3)^{-(\gamma+1/4)/2}\}V_\mu(\tau)\|F_s\|_{\SN}\\
 &\lesssim \|F_s\|_{\SN}
 \begin{cases}
 (1+\tau)^{\gamma+1/2},&0<\tau\le\Te,\\
 \mu^{-5/8}\tau^{-7/8},&\Te<\tau\le\Tv,\ \gamma=\tfrac12,\\
 \mu^{-7/8}\tau^{-9/8},&\Te<\tau\le\Tv,\ \gamma=1 .
 \end{cases}
 \end{aligned}
\end{equation}
\step{Step 4. Choice of the time kernels.}
If $\tau\le\Te$, then $1+\tau\lesssim(\mu\tau)^{-1/2}$. When $\Te<\tau\le\Tv$,
\[
 \begin{aligned}
 (\mu\tau)^{-1/2}V_\mu&=(\mu\tau^3)^{-1/8}\mu^{-5/8}\tau^{-7/8}\le\mu^{-5/8}\tau^{-7/8},\\
 (\mu\tau)^{-3/4}V_\mu&=(\mu\tau^3)^{-1/8}\mu^{-7/8}\tau^{-9/8}\le\mu^{-7/8}\tau^{-9/8},\\
 (1+\tau)^{-1/4}&\le \tau^{-1/4}\le\min\{\mu^{-5/8}\tau^{-7/8},\mu^{-7/8}\tau^{-9/8}\}.
 \end{aligned}
\]
Thus in~\eqref{Hpair} and~\eqref{Hrest} we may take
\[
 \renewcommand{\arraystretch}{1.32}\begin{array}{c|cc}
  &0<\tau\le\Te & \Te<\tau\le\Tv\\ \hline
 H_{\mathcal P}(\tau)&(\mu\tau)^{-1/2}&\mu^{-5/8}\tau^{-7/8}+L_\tau\mu^{-3/8}\tau^{-5/8}\\
 H_{\mathcal W}(\tau)&(1+\tau)^{3/2}&\mu^{-7/8}\tau^{-9/8}+L_\tau\mu^{-5/8}\tau^{-7/8}
 \end{array}
\]
Set both kernels to zero for $\tau>\Tv$. For $H\in\{H_{\mathcal P},H_{\mathcal W}\}$, we have
\[
 \begin{aligned}
 &H_{\mathcal P}(\Te^-)\asymp H_{\mathcal P}(\Te^+)\asymp\mu^{-1/3},\qquad
 H_{\mathcal W}(\Te^-)\asymp H_{\mathcal W}(\Te^+)\asymp\mu^{-1/2},\\
 &\Te\le v\le\tau\le4v\quad\Longrightarrow\quad
 L_\tau^2=L_v^2+\tfrac32\log(\tau/v)\le(1+\tfrac32\log 4)L_v^2 .
 \end{aligned}
\]
Thus $H\in L^1_{\rm loc}([0,\infty))$ and $H(\tau)\lesssim H(v)$ whenever $t/4\le v\le t/2\le\tau\le t$.
These are the hypotheses of Lemma~\ref{timeconv}.
\step{Step 5. Time integrals.}
Write $T=\min\{t,\Tv\}$ and $\mathcal L=1+|\log\mu|$. By~\eqref{mxseg},
\[
 L_\tau\le\sqrt{\mathcal L}\quad(\Te<\tau\le\Tv),\qquad
 \mu^{1/12}\sqrt{\mathcal L}\lesssim1,\qquad
 B(t)\lesssim\min\{\sqrt{1+t},(\mu T)^{-1/4}\}.
\]
If $0<t\le\Te$, then
\[
 B(t)\int_0^t H_{\mathcal P}(\tau)\dd\tau
 =2B(t)\mu^{-1/2}t^{1/2}\lesssim\mu^{-1/2}\Te=\mu^{-5/6}.
\]
If $t>\Te$, the identity $\mu^{-1/2}\Te^{1/2}=\mu^{-5/8}\Te^{1/8}$ yields
\begin{equation}\label{mxpint}
 \begin{aligned}
 B(t)\int_0^t H_{\mathcal P}(\tau)\dd\tau
 &\lesssim(\mu T)^{-1/4}\left[\mu^{-1/2}\Te^{1/2}
 +\int_{\Te}^{T}\big(\mu^{-5/8}\tau^{-7/8}
 +\sqrt{\mathcal L}\mu^{-3/8}\tau^{-5/8}\big)\dd\tau\right]\\
 &\lesssim\mu^{-7/8}T^{-1/8}+\sqrt{\mathcal L}\mu^{-5/8}T^{1/8}\\
 &\le\mu^{-7/8}\Te^{-1/8}+\sqrt{\mathcal L}\mu^{-5/8}\Tv^{1/8}
 \lesssim\mu^{-5/6}.
 \end{aligned}
\end{equation}
On the other hand,
\begin{equation}\label{mxwint}
 \begin{aligned}
 \int_0^\infty H_{\mathcal W}(\tau)\dd\tau
 &\le\int_0^{\Te}(1+\tau)^{3/2}\dd\tau+
 \int_{\Te}^{\Tv}\big(\mu^{-7/8}\tau^{-9/8}
 +\sqrt{\mathcal L}\mu^{-5/8}\tau^{-7/8}\big)\dd\tau\\
 &\lesssim\Te^{5/2}+\mu^{-7/8}\Te^{-1/8}+
 \sqrt{\mathcal L}\mu^{-5/8}\Tv^{1/8}\\
 &\lesssim\mu^{-5/6}+\sqrt{\mathcal L}\mu^{-3/4}\lesssim\mu^{-5/6}.
 \end{aligned}
\end{equation}
This proves~\eqref{mxtwoH}. To prove~\eqref{Hvis}, use $B(\Tv)\asymp1$, \eqref{mxextra}, and the bound
$m(\tau)\le\Te^{-1}$ for $\tau\ge\Te$ to obtain
\[
 \begin{aligned}
 \int_0^{\Te}m(\tau)H_{\mathcal P}(\tau)\dd\tau
 &\le\mu^{-1/2}\left(\int_0^1\tau^{-1/2}\dd\tau+\int_1^\infty\tau^{-3/2}\dd\tau\right)
 =4\mu^{-1/2},\\
 \int_0^{\Te}m(\tau)H_{\mathcal W}(\tau)\dd\tau
 &\lesssim1+\int_1^{\Te}\tau^{1/2}\dd\tau\lesssim\Te^{3/2}=\mu^{-1/2},\\
 \int_{\Te}^{\infty}m(\tau)(H_{\mathcal P}+H_{\mathcal W})(\tau)\dd\tau
 &\le\Te^{-1}\int_0^{\Tv}(H_{\mathcal P}+H_{\mathcal W})(\tau)\dd\tau
 \lesssim\mu^{1/3}\mu^{-5/6}=\mu^{-1/2}.
 \end{aligned}\qedhere
\]
\end{proof}

\subsection{Long-time propagation of sources at low and intermediate frequencies (\texorpdfstring{$D\le N$}{D <= N})}
For long propagation times, the momentum source carries a factor $r_s$. The correction introduced when
recovering the velocity from the momentum has no such factor. We therefore estimate the mixed norms of
$r_s\wh G(t,s)$ and $\wh G(t,s)$ separately.
\begin{lem}\label{remotelemma}
Let $t\ge\Tv$ and $s\in[0,\sigma_t]$. For $j=0,1$,
\begin{equation}\label{mxremote}
 \|\ind_{\{D\le N\}}\wh G(t,s)r_s^j\|_{\AN}
 \lesssim [\mu(t-s)^3]^{-1/8}[\mu(t-s)]^{-j/2}\sqrt{\log\big(2+(t-s)/\mu\big)} .
\end{equation}
\end{lem}
\begin{proof}
Set $\tau=t-s$, so that $\tau\ge\Tv$. Write
\[
 A=(\mu\tau^3)^{-1/2},\qquad D_1=(\mu\tau)^{-1/2},\qquad
 \lambda=A/D_1^2=\sqrt{\mu/\tau}.
\]
Put $K=Au$ and $h_t=D_1v$. By $h_s=h_t+k\tau$ and~\eqref{mxI},
\[
 \begin{aligned}
 &0<A\le D_1=A\tau\le1,\qquad 0<\lambda\le1,\qquad
 r_s+r_t\le 2K+2|h_t|+K\tau\le3D_1(u+|v|),\\
 &\mu I\ge\frac{\mu\tau r_t^2}{8}+\frac{\mu K^2\tau^3}{24}
 \ge \frac{v^2}{8}+\frac{u^2}{24},\qquad
 \frac{\dd K\dd h_t}{\sqrt K\sqrt{K+h_t^2}}
 =\frac{A^{1/2}u^{-1/2}\dd u\dd v}{\sqrt{v^2+\lambda u}}.
 \end{aligned}
\]
Set $M_j=\ind_{\{D\le N\}}\|\wh G(t,s)\|r_s^j$. By Lemma~\ref{pathbounds}, we have $J=\mu I$ on $D\le N$.
\step{Step 1. Output inside the disk.}
Let $M_{j,1}=\ind_{\{r_t\le R_0\}}M_j$. By~\eqref{lowest},
\[
 \begin{aligned}
 \|M_{j,1}\|_{\AN}&\le(1+\sqrt\pi R_0+\sqrt{2R_0})\|M_{j,1}\|_2,\\
 M_{j,1}^2&\lesssim
 \frac{\la r_s\ra^2 r_s^{2j}}{\sqrt K\sqrt{K+h_t^2}}e^{-2d\mu I}.
 \end{aligned}
\]
Changing variables separately for $k>0$ and $k<0$ and using~\eqref{mxgauss} with $m=2j+2$, we obtain
\[
 \begin{aligned}
 \|M_{j,1}\|_{\AN}^2
 &\lesssim A^{1/2} D_1^{2j}\int_0^\infty\!\int_\R
 \frac{u^{-1/2}(1+u+|v|)^{2j+2}e^{-d(u^2+v^2)}}{\sqrt{v^2+\lambda u}}\dd v\dd u\\
 &\lesssim A^{1/2}D_1^{2j}(1+|\log\lambda|)
 \lesssim A^{1/2}D_1^{2j}\log(2+\tau/\mu).
 \end{aligned}
\]
\step{Step 2. Paths that exit the disk or stay outside it.}
Set $M_{j,2}=\ind_{\{r_*<R_0<r_t\}}M_j$ and $M_{j,3}=\ind_{\{r_*\ge R_0,\,r_t>R_0\}}M_j$. For $m\ge0$,
\[
 (1+u+|v|)^m e^{-d\mu I}
 \le (1+u+|v|)^m e^{-d(u^2+v^2)/24}\lesssim_{m,d}e^{-d'(u^2+v^2)},\quad 0<d'\le d/48 .
\]
By~\eqref{exit}, \eqref{osc}, and $r_s+r_t\le 3D_1(u+|v|)$,
\[
 \begin{aligned}
 M_{j,2}&\lesssim K^{-1/4}\la r_s\ra\,(r_t/R_0)^{1/2}r_s^j e^{-d\mu I}
 \lesssim K^{-1/4}D_1^j e^{-d'(u^2+v^2)},\\
 M_{j,3}&\lesssim (r_s/r_*)(r_t/r_*)^{1/2}r_s^j e^{-\mu I/2}
 \lesssim D_1^j e^{-d'(u^2+v^2)} .
 \end{aligned}
\]
\step{Step 3. The three frequency norms.}
Let $\alpha\in\{0,1/4\}$ and $p,q\in\{1,2\}$. Since $\alpha p<1$ and $\dd\eta=\dd h_t$,
\[
 \begin{aligned}
 \|K^{-\alpha}e^{-d'(u^2+v^2)}\|_{L_k^pL_\eta^q}
 &=A^{1/p-\alpha}D_1^{1/q}
 \left(2\int_0^\infty u^{-\alpha p}e^{-pd'u^2}\dd u\right)^{1/p}
 \left(\int_\R e^{-qd'v^2}\dd v\right)^{1/q}\\
 &\lesssim A^{1/p-\alpha}D_1^{1/q}.
 \end{aligned}
\]
Take $(p,q)=(1,1),(2,2),(2,1)$ successively. By~\eqref{normA} and $0<A\le D_1\le 1$,
\[
 \begin{aligned}
 \|M_{j,2}\|_{\AN}&\lesssim D_1^j\big(A^{3/4}D_1+A^{1/4}D_1^{1/2}+A^{1/4}D_1\big)
 \lesssim A^{1/4}D_1^j,\\
 \|M_{j,3}\|_{\AN}&\lesssim D_1^j\big(AD_1+A^{1/2}D_1^{1/2}+A^{1/2}D_1\big)
 \lesssim A^{1/2}D_1^j .
 \end{aligned}
\]
Combining Step~1 with $\mu r_t^2\le\mu N^2=C_*^2$, we obtain
\[
 \|(1+\mu r_t^2)M_j\|_{\AN}
 \le(1+C_*^2)\sum_{i=1}^3\|M_{j,i}\|_{\AN}
 \lesssim A^{1/4}D_1^j\sqrt{\log(2+\tau/\mu)} .\qedhere
\]
\end{proof}

\section{Nonlinear stability}\label{nonlin}
To prove Theorem~\ref{pure}, we derive a priori estimates on any interval $[0,T]$ on which a local strong
solution exists. The estimates are uniform in $T$, so the continuation criterion gives global existence.

\subsection{Local existence and the bootstrap assumption}
By the choice of $\delta_\rho$ in Section~\ref{intro}, we have $P\in C^4(J_\rho)$ and
\[
 \|a\|_{L^\infty}\le4\delta_\rho\quad\Longrightarrow\quad 1+a\in J_\rho,\qquad 1+a\ge1-4\delta_\rho\ge\tfrac12.
\]
\begin{thm}[Local existence and continuation criterion]\label{restart}
Let $\mu>0$ and $0\le\ell\le(\beta-1)\mu$. Fix $K_0>0$ and a starting time $t_0\ge0$. If the data
$Z(t_0)=(a(t_0),\psi(t_0))$ satisfy
\[
 \|Z(t_0)\|_{H^4}\le K_0,\qquad
 \|a(t_0)\|_{L^\infty}\le\delta_\rho,
\]
then there exists a time $T_0>0$, independent of $t_0$, such that the perturbation system~\eqref{pert}
has a unique strong solution on $[t_0,t_0+T_0]$ satisfying
\[
 \begin{aligned}
 &Z\in C([t_0,t_0+T_0];H^4(\R^2)),\\
 &\psi\in L^2(t_0,t_0+T_0;H^5(\R^2)),\\
 &\sup_{t_0\le t\le t_0+T_0}\|a(t)\|_{L^\infty}\le4\delta_\rho .
 \end{aligned}
\]
Here $T_0$ depends only on $K_0,\mu,\ell,\delta_\rho$ and the pressure law $P$.

Moreover, if $T_{\max}$ is the maximal existence time of the strong solution starting at $t=0$, then
\[
 \sup_{0\le t<T_{\max}}\|Z(t)\|_{H^4}<\infty,\qquad
 \sup_{0\le t<T_{\max}}\|a(t)\|_{L^\infty}\le\delta_\rho
 \quad\Longrightarrow\quad T_{\max}=+\infty .
\]
\end{thm}

We prove Theorem~\ref{restart} in Appendix~\ref{local}. On any closed interval $[0,T]$ of existence of
the local solution, define
\begin{equation}\label{normsboot}
 \begin{aligned}
 X_T&=\sup_{t\le T}\frac{\|Z(t)\|_{\AN}}{B(t)},&
 Y_T&=\sup_{t\le T}\frac{\|Z(t)\|_{H^4}}{B(t)},\\
 O_T&=\sup_{t\le T}\|\Omega(t)\|_{\AN},&
 U_T&=\sup_{t\le T}\mu\|\Delta Z(t)\|_{\AN}.
 \end{aligned}
\end{equation}
Here $\Omega=\omega+a$ is as in~\eqref{gdef}. By~\eqref{embed}, all four quantities are continuous in $T$.\par
Set $\alpha=M\e$, where $M\ge1$ is a large constant to be fixed.
Choose $0<c_0\le M^{-1}$. By~\eqref{pureass},
\[
 0\le\e\le\alpha=M\e\le Mc_0\mu^{5/6}\le\mu^{5/6}.
\]
On $[0,T]$ we make the bootstrap assumption
\begin{equation}\label{boot}
 X_T+O_T+U_T\le\alpha.
\end{equation}
It follows from~\eqref{boot} that $X_T\le\alpha$. Combining~\eqref{embed}, \eqref{normsboot},
\eqref{mxseg}, and~\eqref{pureass} gives
\begin{equation*}\tag{5.2$'$}\label{densfromX}
 \begin{aligned}
 \sup_{0\le t\le T}\|a(t)\|_{L^\infty}
 &\le C\sup_{0\le t\le T}\|Z(t)\|_{\AN}
 \le C X_T\sup_{0\le t\le T}B(t)\\
 &\le C_4 X_T\mu^{-1/6}\le C_4 M\e\mu^{-1/6}\\
 &\le C_4 Mc_0\mu^{2/3}\le\frac{\delta_\rho}{2}<\delta_\rho .
 \end{aligned}
\end{equation*}
Here we take $c_0\le\delta_\rho/(2C_4M)$. Proposition~\ref{high} bounds $Y_T$ using only $X_T\le\alpha$,
so no additional bootstrap assumption is needed.
\par
Write $E_s=\alpha B(s)$ and $E_*=\sup_{0\le s\le T}E_s\lesssim\alpha\mu^{-1/6}$. The quantities $O_T,U_T$
are defined without division by $B(t)$. Thus the estimates of $\Omega\psi^\perp$ and $L(a)\Lm\psi$
involve only one factor of $B(t)$, which allows us to use the second integral bound in~\eqref{mxtwoH}.

\subsection{Estimates for fourth-order derivatives and nonlinear sources}
Choose a smooth cutoff $\chi\in C^\infty([0,\infty))$ with $0\le\chi\le1$ and set
\[
 \chi(r)=
 \begin{cases}
 0,&0\le r\le1,\\
 1,&r\ge2,
 \end{cases}
 \qquad R=\frac{\Lambda}{\nu},\quad \Lambda\ge1,\qquad
 \widehat{P_R Z}(t,q)=\chi\!\left(\frac{|q|}{R}\right)\widehat Z(t,q),\quad q=(k,h).
\]
In sheared coordinates, with $\xi=(k,\eta)$, $q_t=(k,\eta-kt)$, and $r_t=|q_t|$, the high-frequency
projection $P_R$ satisfies
\[
 \widetilde{P_R Z}(t,\xi)=\widehat{P_R Z}(t,q_t)
 =\chi\!\left(\frac{r_t}{R}\right)\widetilde Z(t,\xi)
 =\begin{cases}
 0,&r_t\le R,\\
 \chi(r_t/R)\widetilde Z(t,\xi),&R<r_t<2R,\\
 \widetilde Z(t,\xi),&r_t\ge 2R .
 \end{cases}
\]
\begin{prop}\label{high}
Assume $X_T\le\alpha$. We can fix $\Lambda$ sufficiently large so that for $0\le t\le T$,
\begin{equation}\label{mxrefined}
 Y_T\lesssim\alpha\mu^{-2},\qquad
 \|P_R Z(t)\|_{H^4}\lesssim B(t)\{\e+(\mu+E_*\mu^{-1/6})\alpha\mu^{-2}\}.
\end{equation}
\end{prop}
The proof of Proposition~\ref{high} is given in Appendix~\ref{mixhigh}. The first estimate provides the
regularity needed for continuation. The second retains an additional small factor on $r_t>2R$, which we
use below to control $U_T$. Neither estimate requires prior bounds on $O_T$ or $U_T$.

To estimate the nonlinear Duhamel integrals, recall the source terms in~\eqref{gdef}--\eqref{momdef},
\[
 \begin{gathered}
 g=a\psi,\qquad H=\tfrac12|\psi|^2+\Pi(a),\qquad
 W=-\Omega\psi^\perp+L(a)\Lm\psi,\\
 F=(1+a)\psi\otimes\psi+\big[P(1+a)-P(1)-c^2a\big]I_2 .
 \end{gathered}
\]
\begin{lem}\label{sourceterms}
Assume~\eqref{boot}. In what follows, commas inside a norm indicate the sum of the component norms. For $0\le s\le T$,
\begin{equation}\label{mxAone}
 \|\nabla Z(s)\|_{\AN}\lesssim
 \|Z(s)\|_{\AN}^{1/2}\|\Delta Z(s)\|_{\AN}^{1/2}
 \lesssim \mu^{-1/2}\alpha B(s)^{1/2}.
\end{equation}
\begin{align}
 \|g,H,F\|_{\SN}&\lesssim E_s^2,\qquad
 \|\nabla(g,H)\|_{\SN}\lesssim\mu^{-1/2}\alpha^2 B(s)^{3/2},\label{mxN1}\\
 \|W\|_{\SN}+\|\psi\Omega\|_{\SN}+\|L(a)\Lm\psi\|_{\SN}
 &\lesssim \alpha E_s .\label{mxN2}
\end{align}
\end{lem}
\begin{proof}
Fix $s\in[0,T]$ and suppress the time argument $s$. By~\eqref{normsboot}, \eqref{boot}, and $E_s=\alpha B(s)$,
\[
 \|Z\|_{\AN}\le E_s,\qquad
 \|\Omega\|_{\AN}+\mu\|\Delta Z\|_{\AN}\le\alpha,\qquad
 E_s\le E_*\lesssim\alpha\mu^{-1/6}\le\mu^{2/3}.
\]
\step{Step 1. Interpolation in mixed norms.}
Write $q=(k,h)$. For $p=1,2$, the Cauchy--Schwarz inequality gives
\[
 \begin{aligned}
 \big\||q|\wh Z\big\|_{L_q^p}^{2p}
 &=\left(\int_{\R^2}|\wh Z|^{p/2}\big(|q|^2|\wh Z|\big)^{p/2}\dd q\right)^2
 \le \|\wh Z\|_{L_q^p}^{p}\big\||q|^2\wh Z\big\|_{L_q^p}^{p},
 \end{aligned}
\]
\[
 \begin{aligned}
 \big\||q|\wh Z\big\|_{L_k^2L_h^1}^2
 &=\int_\R\left(\int_\R |q|\,|\wh Z|\dd h\right)^2\dd k\\
 &\le\int_\R\left(\int_\R|\wh Z|\dd h\right)
             \left(\int_\R |q|^2|\wh Z|\dd h\right)\dd k\\
 &\le\|\wh Z\|_{L_k^2L_h^1}\big\||q|^2\wh Z\big\|_{L_k^2L_h^1}.
 \end{aligned}
\]
By~\eqref{normA},
\[
 \|\nabla Z\|_{\AN}\lesssim \|Z\|_{\AN}^{1/2}\|\Delta Z\|_{\AN}^{1/2}
 \le E_s^{1/2}(\alpha/\mu)^{1/2}
 =\mu^{-1/2}\alpha B(s)^{1/2}.
\]
\step{Step 2. Composition estimates.}
By~\eqref{embed}, \eqref{mxrefined}, and Sobolev interpolation,
\[
 \|a\|_\infty+\|a\|_2\lesssim E_s,\qquad
 \|a\|_{H^2}\lesssim\|a\|_2^{1/2}\|a\|_{H^4}^{1/2}
 \lesssim E_s^{1/2}(E_s\mu^{-2})^{1/2}=E_s\mu^{-1}.
\]
By~\eqref{densfromX}, $|a|\le\delta_\rho$. Let $\Phi\in C^3([-\delta_\rho,\delta_\rho])$ satisfy
$\Phi(0)=0$. Taylor's formula gives
\[
 \begin{aligned}
 \Phi(z)&=\Phi'(0)z+\tfrac12\Phi''(0)z^2+R_3(z),\\
 R_3^{(j)}(z)&=\frac{1}{(2-j)!}\int_0^z(z-y)^{2-j}\Phi'''(y)\dd y,\qquad
 |R_3^{(j)}(z)|\lesssim_\Phi |z|^{3-j},\quad j=0,1,2 .
 \end{aligned}
\]
Using
$\nabla^2 R_3(a)=R_3''(a)\nabla a\otimes\nabla a+R_3'(a)\nabla^2 a$
and $\|\nabla a\|_4^2\lesssim\|a\|_\infty\|\nabla^2 a\|_2$, we obtain
\[
 \begin{aligned}
 \|R_3(a)\|_2+\|\nabla R_3(a)\|_2
 &\lesssim_\Phi\|a\|_\infty^2\|a\|_{H^1},\\
 \|\nabla^2R_3(a)\|_2
 &\le\|R_3''(a)\|_\infty\|\nabla a\|_4^2
     +\|R_3'(a)\|_\infty\|\nabla^2a\|_2\\
 &\lesssim_\Phi\|a\|_\infty^2\|\nabla^2a\|_2 .
 \end{aligned}
\]
By~\eqref{mixproduct}, \eqref{embed}, and $E_*^2\mu^{-1}\lesssim\alpha^2\mu^{-4/3}\le\mu^{1/3}$,
\[
 \begin{aligned}
 \|R_3(a)\|_{\AN}
 &\lesssim\|R_3(a)\|_{H^2}\lesssim_\Phi\|a\|_\infty^2\|a\|_{H^2}
 \lesssim_\Phi E_s^3\mu^{-1},\\
 \|\Phi(a)\|_{\AN}
 &\lesssim_\Phi\|a\|_{\AN}+\|a^2\|_{\SN}+\|R_3(a)\|_{\AN}\\
 &\lesssim_\Phi E_s(1+E_*+E_*^2\mu^{-1})\lesssim_\Phi E_s .
 \end{aligned}
\]
\step{Step 3. Mass flux, pressure, and momentum flux.}
Since $P\in C^4(J_\rho)$, we use~\eqref{coef} and apply Step~2 to $\theta a$ to obtain
\[
 \begin{aligned}
 &Q,L\in C^3([-\delta_\rho,\delta_\rho]),\qquad Q(0)=L(0)=P'(1)-c^2=0,\\
 &\|L(a)\|_{\AN}+\sup_{0\le\theta\le1}
 \big(\|Q(\theta a)\|_{\AN}+\|P'(1+\theta a)-c^2\|_{\AN}\big)\lesssim E_s .
 \end{aligned}
\]

\[
 \Pi(a)=a\int_0^1 Q(\theta a)\dd\theta,\qquad
 P(1+a)-P(1)-c^2a=a\int_0^1[P'(1+\theta a)-c^2]\dd\theta .
\]
By~\eqref{mixproduct}, the identity $(1+a)\psi=\psi+g$, and $E_s\le E_*\lesssim1$,
\[
 \begin{aligned}
 \|\Pi(a)\|_{\SN}+\|P(1+a)-P(1)-c^2a\|_{\SN}
 &\lesssim\|a\|_{\AN} E_s\lesssim E_s^2,\\
 \|g\|_{\SN}+\|H\|_{\SN}
 &\lesssim\|a\|_{\AN}\|\psi\|_{\AN}+\|\psi\|_{\AN}^2+E_s^2\lesssim E_s^2,\\
 \|F\|_{\SN}
 &\lesssim(\|\psi\|_{\AN}+\|g\|_{\AN})\|\psi\|_{\AN}+E_s^2
 \lesssim E_s^2 .
 \end{aligned}
\]
For $j=1,2$,
\[
 \pa_jg=(\pa_j a)\psi+a\,\pa_j\psi,\qquad
 \pa_j H=\psi\cdot\pa_j\psi+Q(a)\pa_j a .
\]
By~\eqref{mixproduct} and~\eqref{mxAone},
\[
 \begin{aligned}
 \|\nabla g\|_{\SN}
 &\lesssim\|\nabla a\|_{\AN}\|\psi\|_{\AN}+\|a\|_{\AN}\|\nabla\psi\|_{\AN},\\
 \|\nabla H\|_{\SN}
 &\lesssim\|\psi\|_{\AN}\|\nabla\psi\|_{\AN}+\|Q(a)\|_{\AN}\|\nabla a\|_{\AN},\\
 \|\nabla(g,H)\|_{\SN}
 &\lesssim E_s\|\nabla Z\|_{\AN}
 \lesssim(\alpha B(s))\mu^{-1/2}\alpha B(s)^{1/2}
 =\mu^{-1/2}\alpha^2 B(s)^{3/2}.
 \end{aligned}
\]
\step{Step 4. Vorticity and viscous terms.}
Since $\nu=\mu+\ell\le\beta\mu$,
\[
 \begin{aligned}
 |\widehat{\Lm\psi}(q)|&=|(\mu|q|^2 I_2+\ell q q^{\mathsf T})\wh\psi(q)|
 \le\nu |q|^2|\wh\psi(q)|,\\
 \|\Lm\psi\|_{\AN}&\lesssim\nu\|\Delta\psi\|_{\AN}\lesssim\mu\|\Delta Z\|_{\AN}\le U_T .
 \end{aligned}
\]
By~\eqref{mixproduct},
\[
 \begin{aligned}
 &\|W\|_{\SN}+\|\psi\Omega\|_{\SN}+\|L(a)\Lm\psi\|_{\SN}\\
 &\qquad\lesssim\|\psi\|_{\AN}\|\Omega\|_{\AN}+
 \|L(a)\|_{\AN}\|\Lm\psi\|_{\AN}
 \lesssim E_s(O_T+U_T)\le\alpha E_s .
 \end{aligned}\qedhere
\]
\end{proof}

\subsection{Estimate for the sum of the vorticity and density perturbations}
We next estimate $O_T$ to control the term $-\Omega\psi^\perp$ in $W$ and close the bootstrap argument.
To eliminate $-\mu\Delta a$ from the equation for $\Omega$, write $D_\psi=\dv\psi$ and introduce the
modified quantity $\Gamma=\Omega-\mu D_\psi/c^2$.
\begin{prop}\label{omegabound}
Under assumption~\eqref{boot},
\begin{equation}\label{mxO}
 O_T\lesssim\e+\alpha\mu^{1/3}+\alpha^2\mu^{-5/6}.
\end{equation}
\end{prop}
\begin{proof}
\textbf{Step 1. Equation for the modified quantity.}\quad By~\eqref{mxprimitive} and the identities
$\operatorname{curl}(v^\perp)=\dv v$ and $\operatorname{curl}v=-\dv(v^\perp)$,
\[
 \begin{aligned}
 \operatorname{curl}(y\pa_x\psi+\psi_2e_1)
 &=y\pa_x\omega-\pa_x\psi_1-\pa_y\psi_2=y\pa_x\omega-D_\psi,\\
 \dv(y\pa_x\psi+\psi_2e_1)
 &=y\pa_xD_\psi+\pa_x\psi_2+\pa_x\psi_2=y\pa_xD_\psi+2\pa_x\psi_2,\\
 \operatorname{curl}f
 &=\dv g-\dv(\psi\Omega)+\operatorname{curl}(L(a)\Lm\psi).
 \end{aligned}
\]
\[
 \begin{aligned}
 (\pa_t+y\pa_x-\mu\Delta)\Omega
 &=(D_\psi+\operatorname{curl}f)+(-D_\psi-\dv g-\mu\Delta a)\\
 &=-\mu\Delta a-\dv(\psi\Omega)+\operatorname{curl}(L(a)\Lm\psi),\\
 (\pa_t+y\pa_x-\nu\Delta)D_\psi
 &=-c^2\Delta a-2\pa_x\psi_2+\dv f .
 \end{aligned}
\]
Since $\Gamma=\Omega-\mu D_\psi/c^2$ and $-\mu\Delta a-(\mu/c^2)(-c^2\Delta a)=0$,
\begin{equation}\label{mxgam}
 \begin{aligned}
 \pa_t\Gamma+y\pa_x\Gamma-\mu\Delta\Gamma
 &=-\dv(\psi\Omega)+\operatorname{curl}(L(a)\Lm\psi)\\
 &\quad+\frac{\mu}{c^2}\{2\pa_x\psi_2-\dv f-(\nu-\mu)\Delta D_\psi\}.
 \end{aligned}
\end{equation}
\step{Step 2. Nonlinear terms.}
Set $\mathcal F_\Gamma=\psi\Omega+(L(a)\Lm\psi)^\perp+\mu f/c^2$. Integrating~\eqref{mxgam} along $q_s=(k,\eta-ks)$ gives
\[
 \begin{aligned}
 \wt\Gamma(t)&=e^{-\mu I(t,0)}\wh\Gamma_0+
 \int_0^t e^{-\mu I(t,s)}\!\left[-\ii q_s\cdot\wt{\mathcal F}_\Gamma(s)
 +\frac{\mu}{c^2}\big(2\ii k\wt\psi_2(s)+(\nu-\mu)r_s^2\wt D_\psi(s)\big)\right]\dd s .
 \end{aligned}
\]
By $f=-\nabla H+g^\perp+W$, \eqref{mxseg}, and~\eqref{mxN1}--\eqref{mxN2},
\[
 \begin{aligned}
 \|\mathcal F_\Gamma(s)\|_{\SN}
 &\lesssim\alpha E_s+\mu\big(\mu^{-1/2}\alpha^2B(s)^{3/2}+E_s^2+\alpha E_s\big)\\
 &\lesssim\alpha^2 B(s)\big(1+\sqrt{\mu B(s)}+\mu B(s)\big)\lesssim\alpha^2B(s).
 \end{aligned}
\]
Write $\tau=t-s>0$ and $I=I(t,s)$. By~\eqref{mxI}, $r_s e^{-\mu I/2}\lesssim(\mu\tau)^{-1/2}$. Combining
this with~\eqref{mxvolume} and~\eqref{mxseg}, we obtain
\[
 \begin{aligned}
 &\|e^{-\mu I}q_s\cdot\wt{\mathcal F}_\Gamma(s)\|_{\AN}
 \lesssim(\mu\tau)^{-1/2}\|e^{-\mu I/2}\wt{\mathcal F}_\Gamma(s)\|_{\AN}
 \lesssim\alpha^2 B(s)(\mu\tau)^{-1/2}V_\mu(\tau),\\
 &\int_0^t\|e^{-\mu I}q_s\cdot\wt{\mathcal F}_\Gamma(s)\|_{\AN}\dd s
 \lesssim\alpha^2\mu^{-1/6}\int_0^\infty(\mu\tau)^{-1/2}V_\mu(\tau)\dd\tau\\
 &\qquad=\alpha^2\mu^{-1/6}\left(\mu^{-1/2}\int_0^{\Te}\tau^{-1/2}\dd\tau
 +\mu^{-3/4}\int_{\Te}^{\infty}\tau^{-5/4}\dd\tau\right)=6\alpha^2\mu^{-5/6}.
 \end{aligned}
\]
\step{Step 3. Linear terms.}
By~\eqref{mxI}, we have $I\ge\tau r_s^2/4$ and $I\ge K^2(\tau+\tau^3/12)$. Hence
\[
 \begin{aligned}
 \mu K e^{-\mu I}&\lesssim\sqrt\mu\min\{\tau^{-1/2},\tau^{-3/2}\},\qquad \wt D_\psi(s)=\ii q_s\cdot\wt\psi(s),\\
 \mu|\nu-\mu|r_s^2|\wt D_\psi|e^{-\mu I}
 &\lesssim\mu^2r_s^3e^{-\mu I}|\wt\psi|
 \lesssim\sqrt\mu\begin{cases}
  \tau^{-1/2}\mu r_s^2|\wt\psi|,&0<\tau\le1,\\
  \tau^{-3/2}|\wt\psi|,&\tau>1.
 \end{cases}
 \end{aligned}
\]
By~\eqref{normsboot}--\eqref{boot}, $\mu\|r_s^2\wt\psi(s)\|_{\AN}\le U_T\le\alpha$ and
$\|\wt\psi(s)\|_{\AN}\le E_*\lesssim\alpha\mu^{-1/6}$, so
\[
 \begin{aligned}
 &\int_0^t\mu\big\|e^{-\mu I}\big(2\ii k\wt\psi_2(s)+(\nu-\mu)r_s^2\wt D_\psi(s)\big)\big\|_{\AN}\dd s\\
 &\qquad\lesssim\sqrt\mu\,(E_*+U_T)\left(\int_0^1\tau^{-1/2}\dd\tau+
 \int_1^\infty\tau^{-3/2}\dd\tau\right)
 \lesssim\alpha\mu^{1/2-1/6}=\alpha\mu^{1/3}.
 \end{aligned}
\]
\step{Step 4. Combining the estimates.}
By~\eqref{embed} and~\eqref{mxAone},
\begin{align*}
 \|\Gamma_0\|_{\AN}&\lesssim\|a_0\|_{H^2}+(1+\mu)\|\psi_0\|_{H^3}\lesssim\e,\\
 \sup_{0\le t\le T}\|\Gamma(t)\|_{\AN}
 &\lesssim\|\Gamma_0\|_{\AN}+\alpha^2\mu^{-5/6}+\alpha\mu^{1/3},\\
 \|\Omega(t)-\Gamma(t)\|_{\AN}
 &\lesssim\mu\|\nabla Z(t)\|_{\AN}\lesssim\alpha\mu^{1/2} B(t)^{1/2}\lesssim\alpha\mu^{5/12},\\
 O_T&\le\sup_{0\le t\le T}\|\Gamma(t)\|_{\AN}+C\alpha\mu^{5/12}
 \lesssim\e+\alpha\mu^{1/3}+\alpha^2\mu^{-5/6}.\qedhere
\end{align*}
\end{proof}
\subsection{Short-time propagation estimates for the nonlinear terms}
Using the time decomposition in Section~\ref{timeneardef}, set
\[
 \sigma_t=\max\{0,t-\Tv\},\qquad
 \wt{\mathcal N}_{\rm near}(t)=
 \int_{\sigma_t}^t\wh G(t,s)(P_s+W_s^0)\dd s,\qquad J_g=(0,g).
\]
For $t<\Tv$, formula~\eqref{ZDfreq} gives $\wt Z(t)=\wh G(t,0)\wh Z_0+\wt{\mathcal N}_{\rm near}(t)$.
For $t\ge\Tv$, we use~\eqref{duh}, \eqref{ZDfreq}, and $Z=V-J_g$ to obtain
\begin{equation}\label{mxswitch}
 \begin{aligned}
 \wt Z(t)={}&\wh G(t,0)\wh V_0
 +\int_0^{\sigma_t}\wh G(t,s)\binom{0}{-\ii\wt F q_s+
 (\mu r_s^2 I_2+\ell q_s q_s^{\mathsf T})\wt g}\dd s\\
 &-\wh G(t,\sigma_t)\wt J_g(\sigma_t)+\wt{\mathcal N}_{\rm near}(t).
 \end{aligned}
\end{equation}
Let $\wt{\mathcal N}_{\rm far}(t)$ denote the sum of the integral term in~\eqref{mxswitch} and the
correction $-\wh G(t,\sigma_t)\wt J_g(\sigma_t)$ at the switching time. Set this sum equal to zero for
$t<\Tv$. At $t=\Tv$ we have $\wh V_0-\wt J_g(0)=\wh Z_0$.

We now estimate the short-time contributions to $X_T$ and $U_T$. For the high-frequency part of $U_T$, we
estimate the full solution $Z$ directly.
\begin{prop}\label{nearprop}
Under assumption~\eqref{boot}, the short-time integral satisfies
\begin{equation}\label{mxnearX}
 \sup_{t\le T}\|\mathcal N_{\rm near}(t)\|_{\AN}/B(t)\lesssim\alpha^2\mu^{-5/6}.
\end{equation}
\begin{equation}\label{mxnearU}
 \sup_{t\le T}\|\ind_{\{r_t\le N\}}\mu r_t^2\wt{\mathcal N}_{\rm near}(t)\|_{\AN}
 \lesssim \alpha^2\mu^{-5/6}.
\end{equation}
At high output frequencies the full solution satisfies
\begin{equation}\label{mxhighU}
 \sup_{t\le T}\|\ind_{\{r_t>N\}}\mu r_t^2\wt Z(t)\|_{\AN}
 \lesssim \e+\mu^{5/6}\alpha+\alpha^2\mu^{-5/6}.
\end{equation}
\end{prop}
\begin{proof}
Set $\tau=t-s$ and $D=\max\{r_s,r_t\}$. We split the integral according to the frequencies at the two endpoints of the path,
\[
 \begin{aligned}
 \wt{\mathcal N}_{\rm near}(t)
 &=\int_{\sigma_t}^{t}\ind_{\{D\le N\}}\wh G(t,s)(P_s+W_s^0)\dd s
 +\int_{\sigma_t}^{t}\ind_{\{D>N\}}\wh G(t,s)(P_s+W_s^0)\dd s\\
 &\eqdef I_1(t)+I_2(t).
 \end{aligned}
\]
\step{Step 1. The case $D\le N$.}
Take $(\mathbf f,\phi,\mathbf w)=(g,H,W)$ in Lemma~\ref{nearlemma}. By~\eqref{mxN1}, \eqref{mxN2},
\eqref{mxcv}, and~\eqref{mxtwoH},
\[
 \begin{aligned}
 \frac{\|I_1(t)\|_{\AN}}{B(t)}
 &\lesssim\frac{\alpha^2}{B(t)}
 \int_{\sigma_t}^t\!\big[H_{\mathcal P}(\tau) B(s)^2+H_{\mathcal W}(\tau)B(s)\big]\dd s\\
 &\lesssim\alpha^2\left[B(t)\int_0^t H_{\mathcal P}(u)\dd u+
 \int_0^t H_{\mathcal W}(u)\dd u\right]\lesssim\alpha^2\mu^{-5/6}.
 \end{aligned}
\]
By~\eqref{mxseg}, \eqref{Hvis}, and the definition $m(u)=\min\{1,u^{-1}\}$,
\[
 \begin{aligned}
 \|\mu r_t^2 I_1(t)\|_{\AN}
 &\lesssim\alpha^2\int_{\sigma_t}^t m(\tau)\big[H_{\mathcal P}(\tau) B(s)^2+
 H_{\mathcal W}(\tau)B(s)\big]\dd s\\
 &\lesssim\alpha^2\mu^{-1/3}\int_0^\infty m(u)(H_{\mathcal P}+H_{\mathcal W})(u)\dd u
 \lesssim\alpha^2\mu^{-5/6}.
 \end{aligned}
\]
\step{Step 2. The case $D>N$.}
By~\eqref{paired}, \eqref{mxN1}, \eqref{mxN2}, and $\sup B\lesssim\mu^{-1/6}$,
\[
 \begin{aligned}
 \|P_s,W_s^0\|_{\AN}
 &\lesssim \|\nabla(g,H),g,W\|_{\SN}\\
 &\lesssim \alpha^2\big[\mu^{-1/2}B(s)^{3/2}+B(s)^2+B(s)\big]
 \lesssim\alpha^2\mu^{-7/12}B(s).
 \end{aligned}
\]
Lemma~\ref{bandlemma} and~\eqref{mxcv} with $j=1$ give
\[
 \begin{aligned}
 \frac{\|I_2(t)\|_{\AN}}{B(t)}
 &\lesssim\frac{\alpha^2\mu^{-7/12}}{B(t)}
 \int_0^t e^{-d(t-s)} B(s)\dd s\lesssim\alpha^2\mu^{-7/12},\\
 \|\ind_{\{r_t\le N\}}\mu r_t^2 I_2(t)\|_{\AN}
 &\le C_*^2\|I_2(t)\|_{\AN}\lesssim\alpha^2\mu^{-7/12-1/6}
 =\alpha^2\mu^{-3/4}.
 \end{aligned}
\]
Combining the bounds for $I_1$ and $I_2$ proves~\eqref{mxnearX} and~\eqref{mxnearU}.
\step{Step 3. The finite frequency band $N<r_t\le2R$.}
Take $t_0=0$ in~\eqref{ZDfreq}. By~\eqref{linest}, \eqref{mxband}, and Step~2,
\[
 \begin{aligned}
 \wt Z(t)&=\wh G(t,0)\wh Z_0+\int_0^t\wh G(t,s)(P_s+W_s^0)\dd s,\\
 \sup_{0\le s\le T}\|P_s,W_s^0\|_{\AN}
 &\lesssim\alpha^2\mu^{-7/12}\sup_{s\le T}B(s)\lesssim\alpha^2\mu^{-3/4}.
 \end{aligned}
\]
By~\eqref{mxlogmass} and the bound $\mu^{1/12}\mathcal L=\mu^{1/12}(1+|\log\mu|)\lesssim1$,
\[
 \begin{aligned}
 &\|\ind_{\{N<r_t\le2R\}}\mu r_t^2\wt Z(t)\|_{\AN}\\
 &\quad\lesssim_\Lambda \mu\|\Delta Z_L(t)\|_{\AN}
 +\int_0^t\sup_{N<r\le2R}\!\left(\mu r^2e^{-d_\Lambda\mu(t-s)r^2}\right)
 \|P_s,W_s^0\|_{\AN}\dd s\\
 &\quad\lesssim_\Lambda \e+\alpha^2\mu^{-3/4}\mu
 \int_0^\infty\sup_{N<r\le2R}r^2e^{-d_\Lambda\mu\tau r^2}\dd\tau\\
 &\quad\lesssim_\Lambda \e+\alpha^2\mu^{-3/4}\mathcal L
 \lesssim_\Lambda \e+\alpha^2\mu^{-5/6}.
 \end{aligned}
\]
\step{Step 4. Very high frequencies $r_t>2R$.}
Set $h=\eta-kt$ and $q=(k,h)$. On $|q|>2R$, we have $\wt Z=\wt{P_RZ}$. Using
\[
 \int_{|q|>2R}|q|^{-4}\dd q=\frac{\pi}{4R^2},\qquad
 \sup_k\int_{k^2+h^2>4R^2}\frac{\dd h}{(k^2+h^2)^2}
 \lesssim\int_\R\frac{\dd h}{(R^2+h^2)^2}\lesssim R^{-3},
\]
together with the Cauchy--Schwarz inequality and $|q|^{-2}\le(2R)^{-2}$, and then
applying~\eqref{mxrefined} with $R=\Lambda/\nu$, we obtain
\[
 \begin{aligned}
 \|\ind_{\{r_t>2R\}}\mu r_t^2\wt Z(t)\|_{\AN}
 &\lesssim\mu(R^{-1}+R^{-2}+R^{-3/2})\|P_R Z(t)\|_{H^4}\\
 &\lesssim\mu^2 B(t)\{\e+(\mu+E_*\mu^{-1/6})\alpha\mu^{-2}\}\\
 &\lesssim\mu^{11/6}\e+\mu^{5/6}\alpha+\alpha^2\mu^{-1/2}.
 \end{aligned}
\]
The identity $\ind_{\{r_t>N\}}=\ind_{\{N<r_t\le2R\}}+\ind_{\{r_t>2R\}}$ gives~\eqref{mxhighU}.
\end{proof}

\subsection{Long-time propagation of the nonlinear terms and the switching correction}\label{mixfar}
We estimate the long-time integral and the switching correction in~\eqref{mxswitch} to complete the bound
for $X_T$ at all frequencies and the bound for $U_T$ at low and intermediate frequencies.
\begin{prop}\label{farprop}
Under assumption~\eqref{boot}, the sum of the long-time integral and the switching correction satisfies
\begin{equation}\label{farest}
 \sup_{t\le T}\left(
 \frac{\|\mathcal N_{\rm far}(t)\|_{\AN}}{B(t)}
 +\|\ind_{\{r_t\le N\}}\mu r_t^2\wt{\mathcal N}_{\rm far}(t)\|_{\AN}\right)
 \lesssim\alpha^2\mu^{-5/6}.
\end{equation}
\end{prop}
\begin{proof}
For $t<\Tv$, $\wt{\mathcal N}_{\rm far}(t)=0$. Suppose that $t\ge\Tv$, $0\le s\le\sigma_t$, and $\tau=t-s\ge\Tv$. Write
\[
 \begin{aligned}
 \wt{\mathcal N}_{\rm far}(t)
 &=\int_0^{\sigma_t}\wh G(t,s)\binom{0}{\wt f_{\rm c}(s)}\dd s
 -\wh G(t,\sigma_t)\wt J_g(\sigma_t)\\
 &\eqdef I_{\rm far}(t)-S_{\rm far}(t).
 \end{aligned}
\]
\step{Step 1. Action of the Green's function on the sources.}
For $j=0,1$, denote the time kernel on the right of~\eqref{mxremote} by
\[
 \mathcal K_j(\tau)=(\mu\tau^3)^{-1/8}(\mu\tau)^{-j/2}
 \sqrt{\log(2+\tau/\mu)} .
\]
If $D\le N$, then $\mu r_s\le1$. Equations~\eqref{consfreq} and~\eqref{mxN1} and Lemma~\ref{remotelemma} give
\[
 \begin{aligned}
 |\wt f_{\rm c}(s)|&\lesssim r_s|\wt F(s)|+\mu r_s^2|\wt g(s)|
 \lesssim r_s(|\wt F(s)|+|\wt g(s)|),\\
 \left\|\ind_{\{D\le N\}}\wh G(t,s)\binom{0}{\wt f_{\rm c}(s)}\right\|_{\AN}
 &\lesssim \mathcal K_1(\tau)\|\wt F(s),\wt g(s)\|_\infty\lesssim \mathcal K_1(\tau)E_s^2,\\
 \|\ind_{\{D\le N\}}\wh G(t,s)\wt J_g(s)\|_{\AN}
 &\lesssim \mathcal K_0(\tau)\|\wt g(s)\|_\infty\lesssim \mathcal K_0(\tau)E_s^2.
 \end{aligned}
\]
If $D>N$, then~\eqref{embed}--\eqref{mxcomposition}, \eqref{mxrefined}, and Lemma~\ref{bandlemma} yield
\[
 \begin{aligned}
 \|f_{\rm c}(s),J_g(s)\|_{\AN}
 &\lesssim\|F(s),g(s)\|_{H^4}
 \lesssim E_s\|Z(s)\|_{H^4}\lesssim\mu^{-2}E_s^2,\\
 \left\|\ind_{\{D>N\}}\wh G(t,s)\right\|_{L^\infty_\xi}
 &\lesssim e^{-d\tau},\qquad
 \mu^{-2}e^{-d\tau}\le \tau^2 e^{-d\tau}\lesssim \mathcal K_1(\tau)\le \mathcal K_0(\tau).
 \end{aligned}
\]
\step{Step 2. The long-time integral.}
Since $\tau=t-s\le t$, the definition of $\mathcal K_1$ gives
\[
 \mathcal K_1(\tau)=\mu^{-5/8}\tau^{-7/8}\sqrt{\log(2+\tau/\mu)}
 \le\mu^{-5/8}\tau^{-7/8}\sqrt{\log(2+t/\mu)} .
\]
Taking $H(u)=u^{-7/8}$ and $j=2$ in~\eqref{mxcv}, we obtain
\[
 \begin{aligned}
 \frac{\|I_{\rm far}(t)\|_{\AN}}{B(t)}
 &\lesssim\frac{\alpha^2}{B(t)}\int_0^{\sigma_t} \mathcal K_1(t-s) B(s)^2\dd s\\
 &\lesssim\alpha^2\mu^{-5/8}\sqrt{\log(2+t/\mu)}\, B(t)
 \int_0^t u^{-7/8}\dd u\\
 &=8\alpha^2\mu^{-5/8}t^{1/8}B(t)\sqrt{\log(2+t/\mu)} .
 \end{aligned}
\]
Set $x=\mu t\ge1$. By~\eqref{mxseg},
\[
 \begin{aligned}
 \mu^{-5/8} t^{1/8} B(t)&\lesssim \mu^{-3/4}x^{1/8-1/3}
 =\mu^{-3/4}x^{-5/24},\\
 \log(2+x/\mu^2)&\le\log(2+x)+2|\log\mu|,\qquad
 \sup_{x\ge1}x^{-5/24}\sqrt{\log(2+x)}<\infty .
 \end{aligned}
\]
It follows that
\[
 \begin{aligned}
 \frac{\|I_{\rm far}(t)\|_{\AN}}{B(t)}
 &\lesssim\alpha^2\mu^{-3/4}x^{-5/24}\sqrt{\log(2+x/\mu^2)}
 \lesssim\alpha^2\mu^{-3/4}\sqrt{\mathcal L}.
 \end{aligned}
\]
\step{Step 3. The switching correction.}
Since $t-\sigma_t=\Tv=\mu^{-1}$, estimate~\eqref{mxseg} gives
\[
 \mathcal K_0(\Tv)=\mu^{1/4}\sqrt{\log(2+\mu^{-2})}\lesssim \mu^{1/4}\sqrt{\mathcal L}.
\]
\[
 \frac{B(\sigma_t)^2}{B(t)}\lesssim
 \begin{cases}
 \displaystyle\sup_{u\ge0}B(u)^2\lesssim\mu^{-1/3},
     &\Tv\le t\le2\Tv,\\[3pt]
 (\mu\sigma_t)^{-2/3}(\mu t)^{1/3}\lesssim(\mu t)^{-1/3},
     &t>2\Tv,\quad \sigma_t\ge t/2 .
 \end{cases}
\]
\[
 \frac{\|S_{\rm far}(t)\|_{\AN}}{B(t)}
 \lesssim\alpha^2 \mathcal K_0(\Tv)\frac{B(\sigma_t)^2}{B(t)}
 \lesssim\alpha^2\mu^{-1/12}\sqrt{\mathcal L}.
\]
\step{Step 4. Combining the estimates.}
Using $B(t)\lesssim1$, $\mu N^2=C_*^2$, and $\mu^{1/12}\sqrt{\mathcal L}\lesssim1$, we obtain
\[
 \begin{aligned}
 &\frac{\|\mathcal N_{\rm far}(t)\|_{\AN}}{B(t)}
 +\|\ind_{\{r_t\le N\}}\mu r_t^2\wt{\mathcal N}_{\rm far}(t)\|_{\AN}\\
 &\qquad\le (1+C_*^2B(t))\frac{\|I_{\rm far}(t)\|_{\AN}+\|S_{\rm far}(t)\|_{\AN}}{B(t)}
 \!
 \\&\qquad\lesssim\alpha^2(\mu^{-3/4}+\mu^{-1/12})\sqrt{\mathcal L}
 \lesssim\alpha^2\mu^{-5/6}.
 \end{aligned}\qedhere
\]
\end{proof}
\subsection{Proof of the main theorem}
\begin{proof}[Proof of Theorem~\ref{pure}]
In view of~\eqref{mxswitch}, the bound for $X_T$ follows by combining Propositions~\ref{mxlinear},
\ref{nearprop}, and~\ref{farprop}. For $U_T$, we use~\eqref{linest}, \eqref{mxnearU}, and~\eqref{farest}
on $r_t\le N$ and apply~\eqref{mxhighU} directly on $r_t>N$. Together with Proposition~\ref{omegabound}
this gives
\begin{equation}\label{purethree}
 \begin{aligned}
 X_T&\le C\e+C\alpha^2\mu^{-5/6},\\
 O_T&\le C\e+C\alpha\mu^{1/3}+C\alpha^2\mu^{-5/6},\\
 U_T&\le C\e+C\alpha\mu^{5/6}+C\alpha^2\mu^{-5/6}.
 \end{aligned}
\end{equation}
The constants are independent of $T$. Both the density bound~\eqref{densfromX} and Proposition~\ref{high}
follow from $X_T\le\alpha$ alone, independently of the improved estimates in~\eqref{purethree}.

\step{Choice of constants and continuation.}
The case $\e=0$ is immediate. For $\e>0$, adding the three inequalities in~\eqref{purethree} and dividing
by $\alpha=M\e$ gives
\begin{equation}\label{closurebase}
 \frac{X_T+O_T+U_T}{\alpha}
 \le \frac{C_1}{M}+C_2\mu^{1/3}+C_3 M\e\mu^{-5/6}.
\end{equation}
Since $B(0)=1$, we obtain from~\eqref{embed} and~\eqref{normsboot} that
\[
 X_0+O_0+U_0\le C_5\|Z_0\|_{H^4}\le C_5\e .
\]
First choose $M\ge1$ sufficiently large, then choose $0<\mu_0\le1$ and $c_0>0$ sufficiently small so that
\[
 M>2C_5,\qquad \frac{C_1}{M}\le\frac16,\qquad C_2\mu_0^{1/3}\le\frac16,\qquad
 c_0\le\min\left\{\frac1M,\frac1{6C_3M},\frac{\delta_\rho}{2C_4M}\right\}.
\]
Thus $X_0+O_0+U_0<\alpha/2$ and
\[
 \|a_0\|_\infty\le C_4 X_0\le C_4 M\e\le C_4 Mc_0\le\delta_\rho/2.
\]
Theorem~\ref{restart} gives a local strong solution. Denote its maximal interval of existence by
$[0,T_{\max})$. If~\eqref{boot} holds, then~\eqref{closurebase} yields
\[
 X_T+O_T+U_T\le\alpha\left(\frac{C_1}{M}+C_2\mu_0^{1/3}+C_3Mc_0\right)
 \le\alpha\left(\frac16+\frac16+\frac16\right)=\frac{\alpha}{2}.
\]
Continuity therefore precludes a first time at which $X_T+O_T+U_T$ reaches $\alpha$. For fixed $\mu>0$,
estimates~\eqref{densfromX}, \eqref{mxrefined}, and~\eqref{mxseg} give
\[
 \sup_{0\le t<T_{\max}}\|Z(t)\|_{H^4}\lesssim M\e\mu^{-13/6}<\infty,\qquad
 \sup_{0\le t<T_{\max}}\|a(t)\|_{L^\infty}\le C_4 Mc_0\mu^{2/3}\le\frac{\delta_\rho}{2}<\delta_\rho.
\]
Theorem~\ref{restart} now implies $T_{\max}=+\infty$. The asserted regularity of $\pa_t Z+y\pa_x Z$
follows from the equations.
Finally, $X_T+O_T+U_T\le M\e/2$, together with~\eqref{mxrefined} and~\eqref{embed}, gives, for every $t\ge0$,
\[
 \|Z(t)\|_p+\mu^2\|Z(t)\|_{H^4}\le C\e B(t).
\]
Retaining the bounds for $\Omega$ and $\mu\Delta Z$ yields~\eqref{fullbound}. Estimates~\eqref{mxseg} and
$\sup B\lesssim\mu^{-1/6}$ then imply~\eqref{puregrowth} and~\eqref{pureres}. Applying
Theorem~\ref{restart} on successive intervals gives uniqueness.
\end{proof}

\appendix
\section{Fourth-order energy estimates}\label{mixhigh}
We prove Proposition~\ref{high}. The assumption $X_T\le\alpha$ and estimate~\eqref{densfromX} give
$\|a\|_\infty\le\delta_\rho$. For $r_t\le N$ we use $N^4=C_*^4\mu^{-2}$, and for $N<r_t\le2R$ we
apply~\eqref{mxband}. For $r_t>2R$ we estimate density damping and velocity diffusion separately.

Set $E=\alpha\mu^{-2}$. For a constant $K_*>1$ to be chosen, we prove
\[
 Y_T\le K_* E\quad\Longrightarrow\quad Y_T\le K_*E/2 .
\]
\subsection{Projected equations and lower-order coefficient bounds}
Set $b=\log(1+a)$, $\kappa=c^2/\nu$, and $w=\dv\psi-\kappa b$, and define
\[
 Q(a)=P'(1+a)/(1+a)-c^2,\quad L(a)=(1+a)^{-1}-1,\quad
 \mathcal R=-Q(a)\nabla a+L(a)\Lm\psi .
\]
The original equations give
\[
 \begin{cases}
 \pa_t b+y\pa_x b+\psi\cdot\nabla b=-\dv\psi,\\
 \pa_t\psi+y\pa_x\psi+\psi\cdot\nabla\psi+\psi_2 e_1+c^2\nabla a=\Lm\psi+\mathcal R .
 \end{cases}
\]
Take the divergence of the velocity equation and subtract $\kappa$ times the equation for $b$. Since
$\dv(y\pa_x\psi+\psi_2e_1)=y\pa_x\dv\psi+2\pa_x\psi_2$,
\begin{align}
 \pa_t w+y\pa_x w-\nu\Delta w={}&\kappa w+\kappa^2 b-\psi\cdot\nabla w+c^2\Delta(b-a)
 -2\pa_x\psi_2 \notag\\
 &-\sum_{i,j=1}^2\pa_i\psi_j\pa_j\psi_i+\dv\mathcal R .\label{mxweq}
\end{align}
Write $f_R=P_R f$, $E_R=[y\pa_x,P_R]$, and $C_R=[\psi\cdot\nabla,P_R]$. Then
\begin{equation}\label{mxproject}
 \begin{cases}
 \pa_t b_R+y\pa_x b_R+\psi\cdot\nabla b_R+\kappa b_R=-w_R+E_R b+C_R b,\\
 \pa_t w_R+y\pa_x w_R-\nu\Delta w_R=\kappa w_R+\kappa^2 b_R+g_R,\\
 \pa_t\psi_R+y\pa_x\psi_R-\Lm\psi_R=-c^2\nabla b_R+f_R^v ,
 \end{cases}
\end{equation}
where $g_R$ is the projection of all but the first two terms on the right of~\eqref{mxweq}, plus $E_Rw$, and
\[
 f_R^v=-(\psi_R)_2 e_1+E_R\psi+P_R[-\psi\cdot\nabla\psi+c^2\nabla(b-a)+\mathcal R].
\]

Set $A_j=\||q|^j\wh Z(q)\|_1$, $H_j=\|Z\|_{H^j}$, and $V_5=\|\psi\|_{H^5}$.
If $A_0>0$, choose $L=(H_4/A_0)^{1/3}$. For $j=1,2$, splitting the integral into $|q|\le L$ and $|q|>L$ gives
\[
 A_j\le L^j A_0+C\left(\int_L^\infty r^{2j-7}\dd r\right)^{1/2} H_4
 \lesssim A_0^{1-j/3}H_4^{j/3}.
\]
The case $A_0=0$ is immediate. Since $A_0\ll1$, power series expansions and convolution estimates give, for $0\le j\le4$,
\[
 \|\wh{L(a)}\|_1\lesssim A_0,\qquad \||q|\wh b\|_1\lesssim A_1,\qquad
 \|b\|_{H^j}+\|L(a)\|_{H^j}\lesssim H_j .
\]
Using $X_T\le\alpha$, $Y_T\le K_{\ast} E$, and interpolation in $H^j$, we obtain
\[
 H_j(s)\lesssim_{K_{\ast}} E_s\mu^{-j/2}\ (0\le j\le4),\qquad
 A_j(s)\lesssim_{K_{\ast}} E_s\mu^{-2j/3}\ (j=1,2).
\]

\subsection{Estimates on the finite frequency band}
On $N<r_t\le2R$, set $\tau=t-s$. By~\eqref{mxtame}, \eqref{mxcomposition}, and Lemma~\ref{bandlemma},
\[
 \begin{aligned}
 \|F,g\|_{H^3}&\lesssim_{K_*}E_s^2\mu^{-3/2},\qquad \mu r_t\lesssim_\Lambda 1,\\
 r_t^4(r_s+\mu r_s^2)\|\wh G(t,s)\|
 &\lesssim_\Lambda r_t^2r_s^3(1+\tau)^2 e^{-d_\Lambda\mu\tau r_t^2}
 \lesssim_\Lambda r_t^2 r_s^3 e^{-d'\mu\tau r_t^2}.
 \end{aligned}
\]
Here Lemma~\ref{pathbounds} gives $r_t\le(1+\tau)r_s$, and $\mu r_t^2>C_*^2$. Take $t_0=0$
in~\eqref{duh}. Apply~\eqref{mxband} to the initial term and~\eqref{mxcv} and~\eqref{mxlogmass} to the
integral. Using $\|g\|_{H^4}\lesssim E_t H_4(t)$ and the bound on $X_T$ for $r_t\le N$, we find
\begin{equation}\label{mxDfour}
 \|\ind_{r_t\le2R}\la r_t\ra^4\widetilde Z(t)\|_2
 \le C E_t\mu^{-2}+C_{\Lambda,K_{\ast}}E_t^2\mu^{-5/2}\mathcal L.
\end{equation}
Since $E_*\mu^{-1/2}\mathcal L\lesssim\mu^{1/6}\mathcal L\ll1$, the right-hand side is $O(E_t\mu^{-2})$.

\subsection{Commutators and source terms}
In the variables $q=(k,h)$, the symbol of $E_R$ is $-kh\chi'(|q|/R)/(R|q|)$. It is uniformly bounded and
supported in $R\le |q|\le2R$. For $p_R(q)=\chi(|q|/R)$,
\[
 |\eta|\,|p_R(\eta+\zeta)-p_R(\eta)|
 \le C\min\{|\eta|,|\zeta|\}.
\]
When $|\zeta|\ge|\eta|/2$, use $\|p_R\|_\infty\le1$. Otherwise, a nonzero difference implies
$|\eta|\le4R$, and the mean value theorem applies. Distributing the fourth-order weight according to the
relative sizes of the two input frequencies gives $\|C_R b\|_{H^4}\lesssim A_1 H_4$. This term may
contain low frequencies and occurs only in the transport equation.

Apply $J_4=(1-\Delta)^2$ to the first equation of~\eqref{mxproject}. The inequality
\[
 |\la\eta+\zeta\ra^4-\la\eta\ra^4|\,|\eta|
 \le C\big(|\zeta|\la\eta\ra^4+\la\zeta\ra^4|\eta|\big),
\]
gives $\|[J_4,\psi\cdot\nabla]b_R\|_2\le CA_1 H_4$. The background commutator $[J_4,y\pa_x]$ is of fourth
order. Integration by parts in the transport term costs only $\|\dv\psi\|_\infty\lesssim A_1$. Since
$\|E_R b\|_{H^4}\lesssim H_4$, we obtain
\begin{equation}\label{mxtr}
 \frac{d}{dt}\|b_R\|_{H^4}+\kappa\|b_R\|_{H^4}
 \le \|w_R\|_{H^4}+C(1+A_1)H_4 .
\end{equation}
At a zero of the norm, regularize it by $(\|b_R\|_{H^4}^2+\epsilon^2)^{1/2}$ and let
$\epsilon\downarrow0$. See Appendix~\ref{local} for the mollification argument for the transport term.

For the other two equations we have
\begin{equation}\label{mxsrc}
 \|g_R\|_{H^2}+\|f_R^v\|_{H^3}
 \le C\big[(\nu+A_0)H_4+(A_1+\nu A_2)H_3+\nu A_0 V_5\big].
\end{equation}
For $E_Rw$ and the linear shear terms, use $R^{-1}+\kappa R^{-2}\lesssim\nu$. By~\eqref{mxtame},
\[
 \begin{aligned}
 \|P_R(\psi\cdot\nabla w)\|_{H^2}
 &\lesssim R^{-1}\{A_0(V_5+\kappa H_4)+(A_2+\kappa A_1)H_3\},\\
 \|\psi\cdot\nabla\psi\|_{H^3}&\lesssim A_0H_4+A_1H_3,\\
 \|\pa_i\psi_j\pa_j\psi_i\|_{H^2}&\lesssim A_1H_3,\\
 \|L(a)\Lm\psi\|_{H^3}&\lesssim \mu(A_0 V_5+A_2H_3).
 \end{aligned}
\]
The first estimate uses $\|\nabla w\|_{H^3}\lesssim V_5+\kappa H_4$. Write the pressure term as
$\nabla\int_0^aQ(z)\dd z$ and estimate it together with $b-a$ by~\eqref{mxcomposition}.
Also, by~\eqref{mxDfour},
\[
 V_5(s)\le\|\psi_R(s)\|_{H^5}+C_\Lambda\nu^{-1}E B(s).
\]
The preceding bounds for $A_j,H_j$ yield
\[
 (A_1+\nu A_2)H_3\lesssim_{K_{\ast}}
 E_s^2(\mu^{-2/3}+\mu^{-1/3})\mu^{-3/2}
 \lesssim_{K_{\ast}} E_*\mu^{-1/6} E B(s).
\]
Choose $\theta=C_{K_{\ast}}(\mu+E_*\mu^{-1/6})$ so that $\nu+A_0+\nu A_1+\nu^2 A_2\le\theta$. Then~\eqref{mxsrc} gives
\begin{equation}\label{mxsrc2}
 \|g_R\|_{H^2}+\|f_R^v\|_{H^3}
 \le C_\Lambda\theta(H_4+E B(s))+C\nu A_0\|\psi_R\|_{H^5}.
\end{equation}

\subsection{Time integration for the high-frequency parabolic equations}
Fix $t\le T$ and set $\omega=c^2/2$, $\tau=v-u$, and $\|z\|_{j,t}=\|e^{-\omega(t-v)/(2\nu)}z(v)\|_{L^2(0,t;H^j)}$.
The homogeneous propagators for the heat and Lam\'e equations are bounded by $e^{-\lambda I(v,u)}$ with
$\lambda=\nu,\mu$, respectively. For the latter, this follows from
$\pa_v|z|^2=-2\mu r_v^2|z|^2-2\ell|q_v\cdot z|^2$.

Suppose that $r_u,r_v\ge R$. By~\eqref{mxI}, if $\Lambda^2/(8\beta)\ge6\nu+\omega/2$, then for $0\le m\le6$,
\[
 \left(\frac{\la q_v\ra}{\la q_u\ra}\right)^m e^{\omega\tau/(2\nu)-\lambda I(v,u)}
 \le(1+\tau)^m e^{\omega\tau/(2\nu)-\lambda I(v,u)}\le e^{-\lambda I(v,u)/2}.
\]
The initial data, sources, and outputs of the last two equations in~\eqref{mxproject} satisfy the
endpoint support conditions. Between the endpoints the path may pass through the low-frequency region.

Fix $\xi$. Both the row and column integrals of the kernel $e^{-\lambda I/2}$ are bounded by
$C/(\lambda R^2)$. For the kernel $r_v^2e^{-\lambda I/2}$ we use $I(v,u)\ge(v-u)r_v^2/4$ for the rows and
$\pa_v I=r_v^2$ for the columns, obtaining the bound $C/\lambda$ for both. Apply Schur's test in time and
then integrate in frequency. To gain one derivative, apply the Cauchy--Schwarz inequality to the source
and use
\[
 \int_0^v r_u^2e^{-\lambda I(v,u)}\dd u\le\lambda^{-1},\qquad
 \int_0^t r_v^2e^{-\lambda I(v,0)}\dd v\le\lambda^{-1}.
\]
It follows from~\eqref{mxproject} that
\begin{gather}
 \|w_R\|_{4,t}
 \le C\nu^{-1/2} e^{-\omega t/(2\nu)}\|w_R(0)\|_{H^3}
 +\frac{C}{\nu R^2}\|\kappa w_R+\kappa^2 b_R\|_{4,t}
 +\frac C\nu\|g_R\|_{2,t},\label{mxheat}\\
 \|\psi_R(t)\|_{H^4}+\sqrt\mu\|\psi_R\|_{5,t}
 \le C e^{-\omega t/(2\nu)}\|\psi_R(0)\|_{H^4}
 +C\mu^{-1/2}\|-c^2\nabla b_R+f_R^v\|_{3,t}.\label{mxlame}
\end{gather}
In~\eqref{mxheat} we estimate $\kappa w_R+\kappa^2 b_R$ at the same derivative order and gain two
derivatives on $g_R$. The two terms on the left of~\eqref{mxlame} gain one and two derivatives,
respectively. The leading constants are uniform for sufficiently large $\Lambda$. Moreover,
\[
 \|w_R(0)\|_{H^3}\lesssim\|\psi_0\|_{H^4}+(\kappa/R)\|b_0\|_{H^4}\lesssim\e .
\]
\subsection{Absorption and the continuity argument}
With $U=Y_T+E$, define the following four quantities by taking the supremum componentwise
\[
 (\bB,\bV,\bZ,\bD)=\sup_{0\le t\le T}
 \frac1{B(t)}\left(\|b_R(t)\|_{H^4},\ \|\psi_R(t)\|_{H^4},\
 \sqrt{\nu}\|w_R\|_{4,t},\ \sqrt{\mu}\|\psi_R\|_{5,t}\right).
\]
The local regularity gives $w\in C H^3\cap L^2 H^4$, so all four quantities are finite.
Combining~\eqref{mxtr} and~\eqref{mxmom} with
\[
 \int_0^t e^{-\kappa(t-s)}\|w_R(s)\|_{H^4}\dd s\le C\sqrt{\nu}\|w_R\|_{4,t},
\]
and substituting~\eqref{mxsrc2} into~\eqref{mxheat} and~\eqref{mxlame}, we obtain
\begin{equation}\label{mxjoint}
 \begin{aligned}
 \bB&\le C_0(\e+\bZ)+C_\Lambda\theta U,\\
 \bZ&\le C_0\e+\frac{C_0}{\Lambda^2}(c^2\bZ+c^4\bB)
          +C_\Lambda\theta(U+\bD),\\
 \bV+\bD&\le C_0(\e+\bB)+C_\Lambda\theta(U+\bD).
 \end{aligned}
\end{equation}
Here $\|w_R\|_{4,t}\le B(t)\bZ/\sqrt\nu$ and $\|b_R\|_{4,t}\lesssim\sqrt\nu B(t)\bB$. In the second
inequality we used $\kappa/(\nu R^2)=c^2/\Lambda^2$ and $\kappa^2/R^2=c^4/\Lambda^2$. In the last two
inequalities the coefficients of $\bD$ are bounded by $C\sqrt{\nu/\mu}\sup A_0$ and $C(\nu/\mu)\sup A_0$,
respectively.

Substitute the first inequality into the second and choose $(C_0c^2+C_0^2c^4)/\Lambda^2\le1/2$. Absorb
the term involving $\bZ$ and substitute back. Using~\eqref{mxDfour} and
$\|P_R(a-b)\|_{H^4}\lesssim E_tH_4(t)$ then gives
\[
 \begin{aligned}
 \bB+\bZ+\bV+\bD&\le C_0'\e+C_\Lambda\theta(Y_T+E+\bD),\\
 Y_T&\le C(\bB+\bV)+C_\Lambda E+C\theta Y_T .
 \end{aligned}
\]
Fix $\Lambda$. For sufficiently small $\theta$, we obtain $Y_T\le C'_\Lambda E$ with $C'_\Lambda$
independent of $K_*$. Choose $K_*>2C'_\Lambda$ and then decrease $\mu_0$. A continuity argument removes
the provisional bound. Substituting the estimate for $Y_T$ back into the first inequality
gives~\eqref{mxrefined}.
 
\section{Local existence and continuation}\label{local}
\begin{proof}[Proof of Theorem~\ref{restart}]
Assume $\|Z(t_0)\|_{H^4}\le K_0$ and $\|a(t_0)\|_\infty\le\delta_\rho$.
\step{Relative sheared coordinates.}
Set $\tau=t-t_0$ and $(X,Y)=(x-\tau y,y)$. Let $(A,U)$ denote $(a,\psi)$ in these coordinates and set
\[
 D_\tau=(\pa_X,\pa_Y-\tau\pa_X),\quad \dv_\tau U=D_\tau\cdot U,\quad
 L_\tau=\mu D_\tau\cdot D_\tau+\ell D_\tau\dv_\tau .
\]
Writing $\rho=1+A$, $b_1(\rho)=1/\rho$, and $g_1(\rho)=P'(\rho)/\rho$, we obtain
\begin{equation}\label{localP}
 \begin{cases}
 A_\tau+U\cdot D_\tau A+(1+A)\dv_\tau U=0,\\
 U_\tau+U\cdot D_\tau U+U_2e_1-b_1(\rho)L_\tau U=-g_1(\rho)D_\tau A .
 \end{cases}
\end{equation}
The initial data are $(A,U)|_{\tau=0}=Z(t_0)$. On $0\le\tau\le T_0\le1$ we have $\|D_\tau f\|_2\asymp\|\nabla f\|_2$.

\step{Transport equation with prescribed velocity.}
In the first equation take $U=V\in C H^4\cap L^2H^5$. Along the flow $\Phi$ of the Lipschitz vector field
$(V_1-\tau V_2,V_2)$,
\[
 \rho(\tau,\Phi(\tau,z))=\rho(0,z)
  \exp\left[-\int_0^\tau\dv_s V(s,\Phi(s,z))\dd s\right].
\]
Since $\|A(0)\|_\infty\le\delta_\rho$ and $\|\dv_s V\|_\infty\le C\|V\|_{H^4}$, the bound
$\sup_{s\le T_0}\|V(s)\|_{H^4}\le K_V$ implies
\[
 \sup_{\tau\le T_0}\|A(\tau)\|_\infty
 \le\delta_\rho+(1+\delta_\rho)(e^{CK_V T_0}-1)\le4\delta_\rho
 \quad\text{if}\quad CK_V T_0\le\log\frac{1+4\delta_\rho}{1+\delta_\rho}.
\]
\noindent Thus $\rho\in J_\rho$ and $\rho\ge1-4\delta_\rho\ge1/2$. Taking spatial derivatives of the
transport equation up to order four gives
\begin{equation}\label{densloc}
 1+\|A(\tau)\|_{H^4}\le (1+\|A(0)\|_{H^4})
 \exp\left[C\int_0^\tau(\|V\|_{H^4}+\|V\|_{H^5})\dd s\right].
\end{equation}
In the commutator, estimate $\pa^4V\cdot D_\tau A$ in $L^2\cdot L^\infty$ and use
$H^4\hookrightarrow W^{2,\infty}$ for the intermediate terms. The only term of fifth order is
$(1+A)\dv_\tau\pa^4 V$. After mollifying the initial data and the velocity, the $H^3$ estimate for
differences is controlled by the $H^4$ norm of the velocity difference and the uniform $H^4$ bounds. The
approximations therefore converge in $C H^3$.

\step{Velocity equation with prescribed coefficients.}
Fix $A,V$ with $\|A\|_{C H^4}\le K_A$ and $\|V\|_{C H^4}\le K_V$. In the second equation use $V$ as the
transport velocity and denote the unknown velocity by $W$. Project the right-hand side with
$P_n=\ind_{\{|\xi|\le n\}}(D)$ and take the initial data $P_n U(0)$. On $\operatorname{Ran} P_n$ the
operator coefficients are bounded and continuous in time, so Picard iteration gives a solution. The
identities $P_n^*=P_n$ and $[P_n,\pa^\gamma]=0$ give the following estimate uniformly in $n$
\begin{equation}\label{veloc}
 \frac{d}{d\tau}\|W\|_{H^4}^2+c_J\mu\|D_\tau W\|_{H^4}^2
 \le C_K\|W\|_{H^4}^2+C_K\mu^{-1}\|A\|_{H^4}^2 .
\end{equation}
Since $b_1(\rho)\ge(1+4\delta_\rho)^{-1}$, integration by parts gives
\[
 \sum_{|\gamma|\le4}\int_{\R^2}b_1(\rho)
 \big(\mu|D_\tau\pa^\gamma W|^2+\ell|\dv_\tau\pa^\gamma W|^2\big)
 \ge \frac{\mu}{1+4\delta_\rho}\sum_{|\gamma|\le4}\|D_\tau\pa^\gamma W\|_2^2.
\]
Young's inequality absorbs products of first derivatives of the coefficient and fifth derivatives of the
velocity. For coefficient derivatives of orders two through four, use $L^\infty\cdot L^2$,
$L^4\cdot L^4$, and $L^2\cdot L^\infty$, respectively. Treat the transport term as in~\eqref{densloc}.
For the pressure term, use
\[
 P\in C^4(J_\rho)\ \Longrightarrow\ g_1\in C^3(J_\rho),\qquad
 \|g_1(\rho)D_\tau A\|_{H^3}\le C_K\|A\|_{H^4}
\]
together with the pairing between $H^3$ and $H^5$ and Young's inequality. Here $C_K$ depends only on
$K_A,K_V,\mu,\ell,\delta_\rho,P$.

By~\eqref{veloc} and the equation, $W$ is uniformly bounded in $L^\infty H^4\cap L^2H^5$ and $\pa_\tau W$
in $L^2H^3$. Weak compactness and the convergence $P_n\to I$ on test functions give a solution with the
prescribed initial data. Applying the homogeneous estimate to the difference of two solutions gives
uniqueness.

\step{Uniform existence time and contraction of the iteration.}
Start with $U^0=e^{\mu\tau\Delta}U(0)$. Keeping the initial data fixed, take $V=U^n$ and solve
successively for $A^{n+1},U^{n+1}$. Define
\[
 \|V\|_{\mathcal V}^2=\sup_{\tau\le T_0}\|V(\tau)\|_{H^4}^2+
 \mu\int_0^{T_0}\|V\|_{H^5}^2\dd\tau .
\]
Set $K_A=2(1+K_0)$. If $\|U^n\|_{\mathcal V}\le K_V$, then~\eqref{densloc} gives
\[
 1+\|A^{n+1}\|_{C H^4}\le (1+K_0)e^{CK_V(T_0+\sqrt{T_0/\mu})}.
\]
By the Fourier representation of the heat kernel and~\eqref{veloc}, if $T_0\le1$ and $\|A^{n+1}\|_{C H^4}\le K_A$, then
\[
 \|U^0\|_{\mathcal V}^2\le C_0K_0^2,\qquad
 \|U^{n+1}\|_{\mathcal V}^2\le C_0 e^{C_K T_0}\big(K_0^2+C_K\mu^{-1}T_0K_A^2\big).
\]
Here $C_0$ is independent of $K_V,T_0$. The lower-order part of the fifth-order norm is controlled by
$T_0\sup_\tau\|U^{n+1}\|_{H^4}^2$. Choose $K_V^2\ge4C_0(1+K_0^2)$ first and then take $T_0$ to satisfy
the density condition above and
\[
 CK_V(T_0+\sqrt{T_0/\mu})\le\log 2,\qquad C_KT_0\le\log2,\qquad C_K\mu^{-1}T_0 K_A^2\le1.
\]
Thus $\|U^{n+1}\|_{\mathcal V}\le K_V$, $\|A^{n+1}\|_{C H^4}\le K_A$, and $\|A^{n+1}\|_{C L^\infty}\le4\delta_\rho$.

For $n\ge1$, set $a^{n+1}=A^{n+1}-A^n$ and $u^n=U^n-U^{n-1}$. The density difference is transported by $U^n$ with source
\[
 -a^{n+1}\dv_\tau U^n-u^n\cdot D_\tau A^n-(1+A^n)\dv_\tau u^n .
\]
The third-order transport estimate and the Cauchy--Schwarz inequality give
\[
 \|a^{n+1}\|_{C H^3}^2\le CT_0\int_0^{T_0}\|u^n\|_{H^4}^2\dd s .
\]
In the equation for the velocity difference, retain transport by $U^n$ and the principal operator
$b_1(1+A^{n+1})L_\tau$ on the left. The source is
\[
 -u^n\cdot D_\tau U^n+
 [b_1(1+A^{n+1})-b_1(1+A^n)]L_\tau U^n
 -[g_1(1+A^{n+1})D_\tau A^{n+1}-g_1(1+A^n)D_\tau A^n].
\]
For $h=b_1,g_1$, the regularity $h\in C^3(J_\rho)$ and the $H^2$ product estimate give
\[
 \|h(1+A^{n+1})-h(1+A^n)\|_{H^2}
 =\Big\|a^{n+1}\!\int_0^1 h'(1+A^n+\theta a^{n+1})\dd\theta\Big\|_{H^2}
 \le C_K\|a^{n+1}\|_{H^2}.
\]
Thus the $H^2$ norm of the source is bounded by $C_K(\|u^n\|_{H^3}+\|a^{n+1}\|_{H^3})$. Applying the
third-order version of~\eqref{veloc} to the velocity difference and pairing $H^2$ with $H^4$ gives
\[
 d_n^2:=\|u^n\|_{C H^3}^2+\mu\int_0^{T_0}\|u^n\|_{H^4}^2\dd s,\qquad
 d_{n+1}^2\le C_\mu T_0(1+CT_0/\mu)d_n^2 .
\]
Decrease $T_0$ so that $d_{n+1}\le d_n/2$. Then $U^n\to U$ in $C H^3\cap L^2 H^4$ and $A^n\to A$ in
$C H^3$. The uniform bounds yield $(A,U)\in L^\infty H^4$ and $U\in L^2H^5$. Passing to the limit term by
term gives~\eqref{localP}. For two solutions with the same initial data, take a sufficiently short
interval so that their velocity difference satisfies $d^2\le d^2/4$. The estimate for the density
difference then gives uniqueness on this interval, and iteration gives uniqueness throughout.

\step{Strong continuity in the fourth-order Sobolev space.}
Since $(A,U)\in C H^3\cap L^\infty H^4$ and functions with compact Fourier support are dense, $(A,U)$ is
weakly continuous in $H^4$. As $U_\tau\in L^2H^3$, we first integrate the energy identity for $P_nU$ and
then use $P_nU\to U$ in $L^2H^5$ to obtain
\[
 \|U(t)\|_{H^4}^2-\|U(s)\|_{H^4}^2
 =2\operatorname{Re}\int_s^t\la U_\tau,U\ra_{H^3,H^5;H^4}\dd\tau .
\]
Thus $\|U(\cdot)\|_{H^4}$ is continuous. Together with weak continuity this gives $U\in C H^4$.

Let $f=\pa^\gamma A$ with $|\gamma|=4$, and set $V_*=(U_1-\tau U_2,U_2)$. The derivative estimates used
in~\eqref{densloc} give
\[
 f_\tau+V_*\cdot\nabla f=G,\quad
 G=-[\pa^\gamma,V_*\cdot\nabla]A-\pa^\gamma((1+A)\dv_\tau U)\in L^1 L^2 .
\]
Integrating along the flow of $V_*$ yields a solution in $C L^2$. Both the Jacobian determinant of the
flow and its reciprocal are bounded by $\exp(\int_0^{T_0}\|\dv V_*\|_\infty\dd s)$. A density argument
therefore gives strong continuity of the pullback. For a spatial mollifier $J_h$,
\[
 \|[V_*\cdot\nabla,J_h]f\|_2
 \le C\|\nabla V_*\|_\infty\|f\|_2,\qquad
 [V_*\cdot\nabla,J_h]f\to0\quad\text{in }L^1L^2 .
\]
The first estimate follows by differentiating the convolution kernel and using the Lipschitz bound.
Smooth approximation gives the second. The mollified $L^2$ estimate for the difference with zero initial
data identifies the distributional solution with the flow representation. Hence $A\in C H^4$,
and~\eqref{localP} gives $A_\tau\in C H^3$. The shear transformation is an isometry on $L^\infty$ and is
uniformly bounded on $H^4,H^5$, so
\[
 Z\in C([t_0,t_0+T_0];H^4),\quad
 \psi\in L^2(t_0,t_0+T_0;H^5),\quad
 \sup_{t_0\le t\le t_0+T_0}\|a(t)\|_\infty\le4\delta_\rho .
\]
By~\eqref{localP}, $\pa_t Z+y\pa_x Z\in L^2(t_0,t_0+T_0;H^3)$. All estimates involve only the relative
time $\tau$. Thus the existence time $T_0=T_0(K_0,\mu,\ell,\delta_\rho,P)>0$ is independent of the
starting time $t_0$.

\step{Continuation criterion.}
Suppose that $T_{\max}<\infty$ and
\[
 K_0:=1+\sup_{0\le t<T_{\max}}\|Z(t)\|_{H^4}<\infty,\qquad
 \sup_{0\le t<T_{\max}}\|a(t)\|_\infty\le\delta_\rho.
\]
Choose $\max\{0,T_{\max}-T_0\}<t_0<T_{\max}$. By uniqueness, the local solution with data $Z(t_0)$ agrees
with the original solution on $[t_0,T_{\max})$. Since $t_0+T_0>T_{\max}$, this contradicts maximality.
Thus $T_{\max}=+\infty$.
\end{proof}

\end{document}